\documentclass[11pt,a4paper]{amsart}
\usepackage[margin=25mm]{geometry}
\usepackage{amsmath,amssymb,amsthm,mathtools}
\usepackage{bm}
\usepackage[all]{xy}
\usepackage{tikz}
\usetikzlibrary{arrows.meta,calc,positioning,bending}
\usepackage{hyperref}

\theoremstyle{plain}
\newtheorem{theorem}{Theorem}[section]
\newtheorem{proposition}[theorem]{Proposition}
\newtheorem{lemma}[theorem]{Lemma}
\newtheorem{corollary}[theorem]{Corollary}

\theoremstyle{definition}
\newtheorem{definition}[theorem]{Definition}
\newtheorem{construction}[theorem]{Construction}
\newtheorem{example}[theorem]{Example}

\theoremstyle{remark}
\newtheorem{remark}[theorem]{Remark}

\newcommand{\Tree}{\mathrm{Tree}}
\newcommand{\Perf}{\mathrm{Perf}}
\newcommand{\Barc}{\mathrm{Bar}}
\newcommand{\colim}{\operatorname*{colim}}
\newcommand{\Mbar}{\overline{\mathcal{M}}}
\newcommand{\Mopen}{\mathcal{M}}

\newcommand{\PP}{\mathbb{P}}
\newcommand{\AAf}{\mathbb{A}}
\newcommand{\OO}{\mathcal{O}}
\newcommand{\LL}{\mathbb{L}}
\newcommand{\CC}{\mathcal{C}}
\newcommand{\ARN}{\mathcal{A}_{\mathrm{Arn}}}
\newcommand{\Arn}{\mathrm{Arn}}
\newcommand{\Conf}{\mathrm{Conf}}
\newcommand{\Fin}{\mathrm{Fin}_*}
\newcommand{\Env}{\mathrm{Env}}
\newcommand{\Mul}{\mathrm{Mul}}
\newcommand{\Mtilde}{\widetilde{\Mbar}}
\newcommand{\GG}{\mathcal{G}}
\newcommand{\Mfrak}{\overline{\mathfrak{M}}}
\newcommand{\Dfrak}{\mathfrak{D}}
\newcommand{\Catperf}{\mathrm{Cat}_\infty^{\mathrm{perf}}}
\newcommand{\Mloc}{\mathcal{M}_{\mathrm{loc}}}
\newcommand{\Uloc}{\mathcal{U}_{\mathrm{loc}}}
\title{The Arnold spectrum and higher polylogarithms}
\author{Yuki Kato}
\thanks{The author was supported by Grants-in-Aid for Scientific Research No.~23K03080, Japan Society for the Promotion of Science.}

\address{National Institute of Technology, Kurume College,
	      1-1-1, Komorino, Kurume, Fukuoka, 830-8555 JAPAN}
\email{kato\_051@kurume-nct.ac.jp}
\begin{document}

\begin{abstract}
We construct the Arnold spectrum of the moduli space $\overline{\mathcal{M}}_{0,n}$ of $n$-pointed stable rational curves as a relative colimit over the poset of stable rooted trees in any presentable stable symmetric monoidal $\infty$-category. We prove that it is $\mathfrak{S}_{n-1}$-equivariantly equivalent to the operadic bar construction and admits an internal-edge filtration governed in low dimension by arity-$3$ data. In any $\infty$-category with a genus-zero moduli datum, excisive localization identifies this tree invariant with the boundary cofiber of $\overline{\mathcal{M}}_{0,n}$ prior to $\mathbb{A}^1$-localization. Goodwillie's excisive approximation on augmented algebras decomposes cotangent thickenings over $\mathbb{Z}$ and recovers the algebra of global logarithmic forms in Hochschild and periodic cyclic homology. Computations at $n = 4, 5, 6$ establish the $5$-term relation over $\mathbb{Z}$ together with its Rogers and Bloch--Wigner dilogarithm realizations via boundary stabilization and degeneration, the $5$-simplex resolution of quadratic Arnold relations at $n = 6$, and the $22$-term trilogarithm relation through the Lie coalgebra.
\end{abstract}

\maketitle

\section{Introduction}

\subsection{Logarithmic forms and moduli of stable curves}

Polylogarithms and their functional equations, such as the $5$-term
relation for the dilogarithm and Goncharov's $22$-term relation for the
trilogarithm, lie at the intersection of number theory, algebraic
geometry, and algebraic topology. Geometrically, these functions arise
as iterated integrals of differential forms on the moduli spaces
$\Mbar_{0,n}$ of $n$-pointed stable rational curves \cite{Knu83,Kee92}
with logarithmic poles along the boundary divisor $D = \Mbar_{0,n}
\setminus \Mopen_{0,n}$. Building on Arnold's presentation of the
cohomology of configuration spaces \cite{Arn69,Bri73,OS80} and the
boundary stratification by Kontsevich and Manin \cite{KM94}, the works
of Goncharov \cite{Gon95,Gon01,Gon05}, Brown \cite{Bro09},
Gangl--Goncharov--Levin \cite{GGL09}, and Dupont \cite{Dup14}
demonstrate that global logarithmic forms $H^0(\Mbar_{0,n},
\Omega^\bullet(\log D))$ and their iterated integrals are organized
along stable rooted trees via iterated residues.

Cohomology, periods, and mixed Tate motives associated with $\Mopen_{0,n}$
are studied via $\AAf^1$-homotopy theory. Working over $\mathbb{Z}$ prior
to $\AAf^1$-localization retains two additional structures. On the algebraic side, the
Arnold algebra $\Arn_{n-1}$ is the quotient of an exterior algebra by
the Arnold ideal; replacing this quotient with a relative colimit over
the poset of boundary trees lifts the stratification of $D$ to the
operadic bar construction in a stable symmetric monoidal
$\infty$-category. On the geometric side, similar to
non-$\AAf^1$-invariant and logarithmic motivic theories
\cite{AI22,BPO22}, delaying $\AAf^1$-localization preserves first-order
data, such as the cotangent thickening $\OO_{\Mbar_{0,n}} \oplus
\Omega^1_{\Mbar_{0,n}} \simeq \OO_{\Mbar_{0,n}} \oplus
\LL_{\Mbar_{0,n}}$ over $\mathbb{Z}$, where $1$-forms multiply to zero;
once $\AAf^1$-invariance is imposed, scaling $\omega \mapsto t\omega$
along the affine-line parameter $t$ contracts this thickening to
$\OO_{\Mbar_{0,n}}$ at $t = 0$.

The moduli space $\Mbar_{0,n}$ exhibits a contrast between covariant
boundary inclusions and contravariant projections. Labeling the $n$
markings by $n-1$ leaves $\{1,\dots,n-1\}$ and a distinguished root $n$
corresponding to $\infty \in \PP^1$, covariant vertex substitution of
stable rooted trees indexes the closed immersions $\iota_T \colon D_T =
\prod_{v \in V(T)} \Mbar_{0,|v|+1} \hookrightarrow \Mbar_{0,n}$ of
boundary strata. Since these pushforwards have positive codimension,
they do not operadically generate the fundamental class of $\Mbar_{0,n}$
for $n \ge 5$. In the contravariant direction, deleting external flags
and stabilizing induces the forgetful projections $\pi_I \colon
\Mbar_{0,n} \to \Mbar_{0,I}$ for subsets $I \subseteq \{1,\dots,n\}$
with $|I| \ge 3$. The product of all $4$-point forgetful morphisms
embeds $\Mbar_{0,n}$ as a closed subscheme of $\prod_{|I|=4} \Mbar_{0,I}
\cong (\PP^1_{\mathbb{Z}})^{\binom{n}{4}}$, cut out over $\mathbb{Z}$
for $n \ge 5$ by $5$-point cross-ratio ideals, thus extending the
characterization of Gerritzen--Herrlich--van der Put
\cite[Section~2]{GHvdP88}. Hence, both the cotangent complex
$\LL_{\Mbar_{0,n}}$ and the algebra of global logarithmic forms on
$\Mbar_{0,n}$ are determined by the $n=4$ factor together with $5$-point
relations.

This paper builds on the polygon and tree models of multiple
polylogarithms developed by Gangl \cite{Gan03,Gan16}, Gangl, Goncharov,
and Levin \cite[Sections~3--5]{GGL09}, Duhr, Gangl, and Rhodes
\cite[Section~3]{DGR12}, and Charlton, Gangl, and Radchenko
\cite{CGR23}. Specifically, Gangl, Goncharov, and Levin constructed
differential graded algebras, bar constructions, and Hopf algebras from
decorated convex polygons and their dual planar rooted trees, mapping
them into the Bloch--Kriz cycle Hopf algebra and linking tree coproducts
to motivic coproducts. Duhr, Gangl, and
Rhodes developed a polygon dissection calculus for symbols of iterated
integrals, and Charlton, Gangl, and Radchenko established families of
polygonal functional equations in higher weights. While these works operate over fields of characteristic $0$
using planar trees, rational Hopf or Lie coalgebras, and
$\AAf^1$-invariant motivic structures, the present paper develops a
homotopical lift in three directions. First, we transition from planar
trees and rational differential graded algebras to a colored
$\infty$-operad $\Tree^\otimes$, its stabilized extension
$\mathbf{STree}^\otimes$ incorporating forgetful morphisms, and the
relative tree colimit $\ARN^{\Tree}(F;n)$ defined in a stable symmetric
monoidal $\infty$-category, realized over $\mathbb{Z}$ prior to
$\AAf^1$-localization, thus recovering the planar combinatorics of
\cite{GGL09} upon restriction to planar trees. Second, we axiomatize
moduli of pointed stable rational curves within a distributive
$\infty$-category and apply excisive approximations from Goodwillie
calculus, namely excisive localization $P_1^{\mathrm{exc}}$ and
Goodwillie's linearization $P_1$ on augmented algebras, to prove a
comparison equivalence between the tree bar construction and the
boundary cofiber of $\Mbar_{0,n}$. Third, we use the boundary homology
of $\Tree^\circ(n)$, single-leaf stabilizations, and degeneration at
binary trees to derive Arnold relations and dilogarithm functional
equations from trees over $\mathbb{Z}$.

Over $\mathbb{Z}$, we transport the cotangent thickening $U_n =
\OO_{\Mbar_{0,n}} \oplus \Omega^1_{\Mbar_{0,n}}$ into localizing
noncommutative motives via boundary correspondences, applying
$\AAf^1$-localization or characteristic-$0$ cyclic and Hochschild
realizations only in the final stage. Once realized in cohomology over a
field of characteristic $0$, the resulting cooperadic residue
decompositions correspond to the tree, symbol, and Lie coalgebra models
of \cite{GGL09,DGR12,KRS26,Aok26}, recovering the algebra of global
logarithmic forms, the gravity cooperad, the $5$-term relation, and the
$22$-term relation.

\subsection{Main results}
Let $\CC^\otimes$ be a presentable stable closed symmetric monoidal
$\infty$-category, referred to as an \emph{admissible $\infty$-category}
in Section~\ref{sec:categorical}. We encode the combinatorics of
$\Mbar_{0,n}$ via a colored $\infty$-operad $\Tree^\otimes$ whose colors
$\{\underline{k}\}_{k \ge 2}$ represent $(k+1)$-pointed corollas
$\tau_{k+1}$, with multi-morphisms given by stable rooted trees composed
by vertex substitution. Slice categories in the symmetric monoidal
envelope $\Env(\Tree^\otimes)$ recover the edge-contraction posets
$\Tree(n)$; adjoining leaf-deletion stabilizations $\mathrm{st}_I$
extends $\Env(\Tree^\otimes)$ to a symmetric monoidal
$\infty$-category $\mathbf{STree}^\otimes$ that incorporates boundary
gluings, symmetric group actions, marked sections, and forgetful
projections.

Given an $\infty$-operad map $F \colon \Tree^\otimes \to \CC^\otimes$
with the underlying reduced $\infty$-operad $E = \{E(k)\}_{k \ge 2}$
defined by $E(k) = F(\underline{k})$, the restriction to the boundary
subposet $\Tree^\circ(n) = \Tree(n) \setminus \{\tau_n\}$ induces a
morphism
\[
\alpha_n \colon \colim_{T \in \Tree^\circ(n)} \bigotimes_{v \in V(T)} E(|v|) \longrightarrow E(n-1).
\]
We define the \emph{tree Arnold spectrum} of $F$ in Section~\ref{sec:abstract} by $\ARN^{\Tree}(F;n) = \Sigma\operatorname{cofib}(\alpha_n)$.

To compare this combinatorial invariant with moduli geometry prior to
$\AAf^1$-localization, let $(\GG, \mathbf{S},
\mathcal{Q}_{\mathrm{cl}})$ be a distributive $\infty$-category equipped
with universal line bundle data~\cite[Section~2.1]{KatoMGL}, defining
the projective line object $\PP^1_\GG$ and a product-stable class
$\mathcal{Q}_{\mathrm{cl}}$ of closed-cover squares as described in
Section~\ref{sec:moduli-comparison}. A \emph{genus-zero moduli datum} is
a symmetric monoidal functor $\Mfrak_{0,\bullet+1} \colon
\mathbf{STree}^\otimes \to \GG^\times$ normalized by $\Mfrak_{0,3}
\simeq *$ and $\Mfrak_{0,4} \simeq \PP^1_\GG$, together with a boundary
morphism $i_{\partial,n} \colon \partial\Mfrak_{0,n} \to \Mfrak_{0,n}$
covered via $\mathcal{Q}_{\mathrm{cl}}$ by codimension-$1$ strata
$\Dfrak_T = \prod_{v \in V(T)} \Mfrak_{0,|v|+1}$ intersecting along
$\Tree^\circ(n)$ as in a simple normal crossings boundary. For any
symmetric monoidal functor $\mathcal{E} \colon \GG^\times \to
\CC^\otimes$, boundary factorization induces a comparison morphism
\[
\Psi_n^{\mathcal{E}} \colon \ARN^{\Tree}(\mathcal{E};n) \longrightarrow \ARN^{\mathrm{mod}}(\mathcal{E};n) = \Sigma\operatorname{cofib}\bigl(\mathcal{E}(\partial\Mfrak_{0,n}) \to \mathcal{E}(\Mfrak_{0,n})\bigr).
\]
Passing from the symmetric monoidal Yoneda embedding $j_\CC \colon
\GG^\times \to \mathrm{PSh}_\CC(\GG)^{\circledast}$ to its Bousfield
localization $P_1^{\mathrm{exc}} \colon
\mathrm{PSh}_\CC(\GG)^{\circledast} \to
\mathrm{Exc}^1_\emptyset(\GG^{\mathrm{op}},
\CC)^{\circledast_{\mathrm{exc}}}$ onto reduced
$\mathcal{Q}_{\mathrm{cl}}$-excisive presheaves, we set
$M_1^{\mathrm{exc}} = P_1^{\mathrm{exc}} \circ j_\CC$. Call a covariant functor $\mathcal{E} \colon \GG \to \CC$ reduced and
$\mathcal{Q}_{\mathrm{cl}}$-excisive if $\mathcal{E}(\emptyset_\GG)
\simeq 0$, $\mathcal{E}$ preserves finite coproducts, and
$\mathcal{E}$ sends each square in $\mathcal{Q}_{\mathrm{cl}}$ to a
pushout square in $\CC$. We define reduced
$\mathcal{Q}_{\mathrm{cl}}$-excisive presheaves $E \colon
\GG^{\mathrm{op}} \to \CC$ dually using products and pullback
squares. Converting closed covers into colimits over intersections while
sending empty overlapping intersections to $0$, the closed-cover excisive
condition collapses the boundary intersection poset onto $\Tree^\circ(n)$ and
identifies the tree and moduli Arnold spectra.

\begin{theorem}\label{thm:main-excisive}
Let $\Mfrak_{0,\bullet+1} \colon \mathbf{STree}^\otimes \to \GG^\times$
be a genus-zero moduli datum on $(\GG, \mathbf{S},
\mathcal{Q}_{\mathrm{cl}})$, and let $\CC^\otimes$ be an admissible
$\infty$-category.
\begin{enumerate}
\item For any symmetric monoidal functor $\mathcal{E} \colon \GG^\times
      \to \CC^\otimes$ that is reduced and
      $\mathcal{Q}_{\mathrm{cl}}$-excisive, the comparison morphism
\[
\Psi_n^{\mathcal{E}} \colon \ARN^{\Tree}(\mathcal{E};n) \longrightarrow \ARN^{\mathrm{mod}}(\mathcal{E};n)
\]
is an equivalence for each $n \ge 3$.
\item Dually, for any reduced $\mathcal{Q}_{\mathrm{cl}}$-excisive
      presheaf $E \colon \GG^{\mathrm{op}} \to \CC$, boundary
      restriction induces an equivalence
\[
\operatorname{fib}\bigl(E(\Mfrak_{0,n}) \to E(\partial\Mfrak_{0,n})\bigr) \longrightarrow \operatorname{fib}\Bigl(E(\Mfrak_{0,n}) \longrightarrow \lim_{T \in (\Tree^\circ(n))^{\mathrm{op}}} E(\Dfrak_T)\Bigr)
\]
for each $n \ge 3$.
\end{enumerate}
\end{theorem}

In particular, Theorem~\ref{thm:main-excisive} applies to the excisive
approximation of any oriented cohomology theory on
$\mathrm{Span}_{\mathbf{S}}(\GG)$ in the sense
of~\cite[Section~3.1]{KatoMGL}, such as $\mathrm{MGL}_\GG$, and holds
before localization whenever the underlying presheaf lies in
$\mathrm{Exc}^1_\emptyset(\GG^{\mathrm{op}}, \mathrm{Sp})$.

On the operadic side, the tree Arnold spectrum is identified with the
operadic bar construction $\Barc(E)$ of Ching~\cite[Section~4.1]{Chi05}
and Lurie~\cite[Section~5.2]{HA}, which for $E = \mathrm{Com}$ in
$\mathrm{Sp}$ is Spanier--Whitehead dual to the Goodwillie derivatives
$\partial_*\mathrm{Id}$ of the identity functor on pointed spaces
\cite[Theorem~1.1]{Chi05}, and admits an internal-edge filtration
determined in codimensions $n-3$ and $n-4$ by arity-$3$ data.

\begin{theorem}\label{thm:main-bar}
Let $\CC^\otimes$ be an admissible $\infty$-category and let $n \ge
3$. For any $\infty$-operad map $F \colon \Tree^\otimes \to \CC^\otimes$
with underlying reduced $\infty$-operad $E = \{E(k)\}_{k \ge 2}$, there
is an $\mathfrak{S}_{n-1}$-equivariant equivalence
\[
\ARN^{\Tree}(F;n) = \Sigma\operatorname{cofib}\Bigl(\colim_{T \in \Tree^\circ(n)} \bigotimes_{v \in V(T)} E(|v|) \longrightarrow E(n-1)\Bigr) \longrightarrow \Barc(E)(n-1).
\]
For $n \ge 4$, if $E(2) \simeq \mathbf{1}_\CC$, then the strata of
$\Tree(n)$ of codimension $n-3$ and $n-4$ evaluate to $\mathbf{1}_\CC$
and $E(3)$, and $\ARN^{\Tree}(F;n)$ is generated under colimits by
tensor powers of $E(3)$ whenever $E$ is operadically generated in
arities at most $3$.
\end{theorem}

Finally, we realize this construction over $\mathbb{Z}$ prior to
$\AAf^1$-localization. For the split square-zero extension $U_n =
\OO_{\Mbar_{0,n}} \oplus \Omega^1_{\Mbar_{0,n}} \simeq \OO_{\Mbar_{0,n}}
\oplus \LL_{\Mbar_{0,n}}$, we form in Section~\ref{sec:cotangent} the
first-order cotangent thickening $\Mtilde_{0,n} =
\mathrm{Spec}_{\Mbar_{0,n}}(U_n)$. Using boundary correspondences, we
construct $\infty$-operad maps $F_{\mathrm{cot}}, F_{\mathrm{base}}
\colon \Tree^\otimes \to \CC_{\mathrm{nc}}^\otimes =
\Mloc(\mathbb{Z})^\otimes$ into $\mathbb{Z}$-linear localizing
noncommutative motives~\cite[Section~8]{BGT13}, \cite[Section~5]{BGT14},
\cite[Section~5.1]{HSS17}, sending $\underline{k}$ to
$\Uloc(\Perf(U_{k+1}))$ and $\Uloc(\Perf(\Mbar_{0,k+1}))$,
respectively. Let $\ARN^{\mathrm{cot}}(n)$ and $\ARN^{\mathrm{base}}(n)$
denote the resulting tree Arnold spectra, let $\sigma_n \colon
\ARN^{\mathrm{cot}}(n) \to \ARN^{\mathrm{base}}(n)$ be the morphism
induced by the zero sections $\Mbar_{0,m} \hookrightarrow
\Mtilde_{0,m}$, and let $L_{\AAf^1}$ be the $\AAf^1$-localization
functor on $\CC_{\mathrm{nc}}$.

\begin{theorem}\label{thm:main-realization}
For each $n \ge 4$, the product of $4$-point forgetful morphisms $\Phi_n
\colon \Mbar_{0,n} \to \prod_{|I|=4} \Mbar_{0,I}$ is a regular closed
immersion over $\mathrm{Spec}\,\mathbb{Z}$, which is cut out for $n \ge
5$ by $5$-point cross-ratio ideals $\mathcal{I}_J$, thus inducing a right-exact
presentation of $\Omega^1_{\Mbar_{0,n}} \simeq \mathcal{H}^0(\LL_{\Mbar_{0,n}})$
from $\pi_I^*\Omega^1_{\Mbar_{0,I}}$ and $\pi_J^*(\mathcal{I}_J/\mathcal{I}_J^2)$, along
with a closed immersion $\Mtilde_{0,n} \to \prod_{|I|=4}
\Mtilde_{0,I}$. In $\CC_{\mathrm{nc}}^\otimes =
\Mloc(\mathbb{Z})^\otimes$, the morphism $L_{\AAf^1}(\sigma_n) \colon
L_{\AAf^1}(\ARN^{\mathrm{cot}}(n)) \to
L_{\AAf^1}(\ARN^{\mathrm{base}}(n))$ is an equivalence for each $n \ge
3$. Over any field $k$ of characteristic $0$, let $\sigma_{n,k} \colon
\ARN^{\mathrm{cot},k}(n) \to \ARN^{\mathrm{base},k}(n)$ denote the
base-changed morphism over $\mathrm{Spec}\,k$; periodic cyclic homology
$\mathrm{HP}_k$ sends $\sigma_{n,k}$ to an equivalence
\[
\mathrm{HP}_k\bigl(\ARN^{\mathrm{cot},k}(n)\bigr) \longrightarrow \mathrm{HP}_k\bigl(\ARN^{\mathrm{base},k}(n)\bigr),
\]
and as $\mathfrak{S}_{n-1}$-modules, Hochschild homology $\mathrm{HH}_k$ satisfies
\[
\pi_{p+1}\mathrm{HH}_k\bigl(\ARN^{\mathrm{base},k}(n)\bigr) \cong H^p(\Mopen_{0,n}; k) \cong H^0\bigl(\Mbar_{0,n,k}, \Omega^p_{\Mbar_{0,n,k}}(\log D)\bigr) \cong \bigl(\Arn_{n-1} \otimes_\mathbb{Z} k / (\omega_{12})\bigr)^p
\]
for all $p \ge 0$.
\end{theorem}

In Section~\ref{sec:computations}, we evaluate these constructions at $n = 4, 5,
6$ and extract polylogarithmic functional equations from boundary tree
combinatorics. At $n = 4$, Proposition~\ref{prop:deg4-kronecker}
identifies $\Perf(U_4^{\log})$ with a $12$-dimensional square-zero
extension $B_4 \simeq k[Q_2] \ltimes J_4$ of the Kronecker quiver
algebra, while Lemma~\ref{lem:n4-steinberg} extracts the Steinberg
element $\kappa_4 \in \Lambda^2 M_4 \cong \mathbb{Z}$. At $n = 5$,
Proposition~\ref{prop:deg5-petersen} identifies $|\Tree^\circ(5)|$ with
the subdivided Petersen graph, giving $H^2(\Mopen_{0,5}; \mathbb{Z})
\cong H_1(|\Tree^\circ(5)|; \mathbb{Z}) \cong \mathbb{Z}^6$ and a
rank-$4$ relation module $\mathcal{S}_5 = \ker(\mu_5)$;
Theorem~\ref{thm:five-term} and Corollary~\ref{cor:5term} then derive
the $5$-term relation $\sum_{i=1}^5 (-1)^i \mathrm{ft}_i^*(\kappa_4) =
0$ in $\Lambda^2 M_5$, together with the $5$-term relation for the
Rogers dilogarithm on the chamber $K_4$ via degeneration at $T_0 =
D_{12} \cap D_{45}$ and for the Bloch--Wigner dilogarithm. At $n = 6$,
Proposition~\ref{prop:deg6-bypass} decomposes $\ARN^{\mathrm{cot},k}(6)$
over $\Tree^\circ(6)$ into arities at most $4$ and resolves the relation
module $\mathcal{S}_6^{(2)} = \ker(\mu_6)$ over $\mathbb{Z}$ by the
$5$-simplex chain complex of pulled-back $5$-term relations. Finally,
Proposition~\ref{prop:gravity-lie} and Corollary~\ref{cor:22term}
realize the top-degree cooperadic residue splittings on the Lie
coalgebra $(\mathcal{L}^{\mathrm{cyc}}(F), \delta_{\mathrm{cyc}})$ of
cyclic corollas, surjecting onto $G(F) \otimes_{\mathbb{Q}} k$ and
recovering the $22$-term relation in weight $3$.

\subsection{Strategy and organization of the paper}

Throughout this paper, excisive approximations, rather than
$\AAf^1$-homotopy invariance, identify the operadic tree structure on
moduli of stable rational curves, induce comparison morphisms, and
reduce higher-arity invariants to degrees $n = 3, 4, 5$. Without
localization, the boundary divisor $D_n = \bigcup_{T \in \mathcal{B}_1(n)}
D_T$ is not the colimit over $\Tree^\circ(n)$ in Zariski or Nisnevich sheaves,
whereas on cotangent thickenings $U_n = \OO_{\Mbar_{0,n}} \oplus
\Omega^1_{\Mbar_{0,n}}$, external tensor products over product strata
acquire quadratic cross-terms $\Omega^1_{X_1} \boxtimes \Omega^1_{X_2}$
as pushout-products of the unit inclusions. Three ingredients resolve
these two obstructions prior to $\AAf^1$-localization. First, already in
$\GG$ before any localization, iterated fiber products of
codimension-$1$ boundary strata $\Dfrak_T$ agree with $\Dfrak_{T_S}$ for
nested or disjoint leaf splits $T_S \in \Tree^\circ(n)$ and equal
$\emptyset_\GG$ on overlapping splits; for $\Mbar_{0,n}$ in
$\mathrm{Sch}^{\mathrm{ft}}_{\mathbb{Z}}$ and
$\mathrm{dSch}_{\mathbb{Z}}^{\mathrm{fp}}$, this holds without excess
Tor since local boundary coordinates form $\mathbb{Z}$-flat regular
sequences in Example~\ref{ex:moduli-instantiations}. Second, applying
the closed-cover excisive localization $P_1^{\mathrm{exc}}$ rewrites
$\partial\Mfrak_{0,n}$ as the colimit over all intersections of
codimension-$1$ strata and converts product boundaries into
pushout-products; since reduced functors send $\emptyset_\GG$ to $0$,
left Kan extension collapses the full intersection poset onto the
upward-closed subposet $\Tree^\circ(n)$, equating $\ARN^{\Tree}$ with
$\ARN^{\mathrm{mod}}$ in Theorem~\ref{thm:main-excisive}. Third, since
tensor products are finite coproducts of augmented algebras,
Goodwillie's excisive approximation $P_1$ in
Proposition~\ref{prop:goodwillie-cotangent-split} converts them into
direct sums, and the boundary correspondences of
Theorem~\ref{thm:geom-operad} eliminate the quadratic cross-terms
$\Omega^1_{X_1} \boxtimes \Omega^1_{X_2}$ without $\AAf^1$-invariance,
keeping $U_n$ and $U_n^{\log} = \OO_{\Mbar_{0,n}} \oplus
\Omega^1_{\Mbar_{0,n}}(\log D_n)$ nontrivial in $\CC_{\mathrm{nc}} =
\Mloc(\mathbb{Z})$ until Hochschild and periodic cyclic homology recover
global logarithmic forms in Theorem~\ref{thm:main-realization}.

Covariantly along $\Tree^\circ(n)$, boundary strata decompose into
smaller arities terminating at $n = 3$ and $n = 4$ by
Proposition~\ref{prop:koszul-atomic}(2). Contravariantly along
$\mathbf{STree}^\otimes$, $4$-point projections and $5$-point
cross-ratio ideals reconstruct $\Mbar_{0,n}$ as a limit
in $\mathrm{Sch}^{\mathrm{ft}}_{\mathbb{Z}}$ and present
$\LL_{\Mbar_{0,n}}$ and $U_n$ in Theorem~\ref{thm:cotangent-n4}, while
in $\mathrm{dSch}_{\mathbb{Z}}^{\mathrm{fp}}$ sequential derived
blow-ups along regular codimension-$2$ centers \cite[Section~1]{Kee92},
\cite[Theorem~4.1.5]{KR19} construct $\{\Mbar_{0,n}\}_{n \ge 3}$
inductively from $\PP^1_{\mathbb{Z}}$ without excess Tor in
Proposition~\ref{prop:moduli-constructions}(3).

At the level of polylogarithmic functional equations, three mechanisms
connect the boundary tree posets $\Tree^\circ(n)$ to functional
equations. First, single-leaf stabilizations
$\mathrm{st}_{[n]\setminus\{i\}} \colon \Tree(n) \to \Tree(n-1)$
propagate the $\mathfrak{S}_4$-sign character on $\kappa_4$ to higher
$n$: at $n = 5$, $\mathfrak{S}_5$-equivariance forces the alternating
sum of pullbacks to vanish in the torsion-free module $\Lambda^2 M_5$
without coordinate cancellation, while at $n = 6$ the $5$-simplex
boundary differential splits $\mathbb{Z}^{15}$ over $\mathbb{Z}$ onto
the $10$ quadratic Arnold generators. Second, since forgetting a single
marking contracts at most one internal edge, any composite of $n - 4$
stabilizations sends binary trees $\mathcal{B}_{n-3}(n)$ into
$\mathcal{B}_1(4) = \{0, 1, \infty\}$; at $n = 5$, specializing to $T_0
= D_{12} \cap D_{45}$ sends all five cross-ratios to $0$ and determines
the integration constant for the Rogers dilogarithm from $L(0) =
0$. Third, after passing to characteristic $0$, the cooperadic bar
structure on $\{\ARN^{\mathrm{base},k}(n)\}_{n \ge 3}$ realizes the
gravity cooperad \cite[Theorem~4.5]{Get95}, and pairing its top-degree
residue splittings with planar $F$-leaf decorations relates to the
polygon-tree and symbol dissection models of \cite[Sections~3
and~5]{GGL09} and \cite[Section~3]{DGR12} and the spanning-tree
presentations of the Goncharov Lie coalgebra $G(F)$ due to
Kupers--Rudenko--Sierra \cite[Theorem~C.a]{KRS26} and Aoki
\cite[Main~Theorem]{Aok26}, recovering the $22$-term relation
\cite[Section~1.9, Theorem~1.14]{Gon95}.

The remainder of the paper is organized as
follows. Section~\ref{sec:arnold-review} reviews the Arnold
algebra, its $4$-point generation, and Keel's divisor relations on
$\Mbar_{0,n}$. Section~\ref{sec:categorical} constructs the colored
$\infty$-operad $\Tree^\otimes$ and its stabilization
$\mathbf{STree}^\otimes$. Section~\ref{sec:abstract} constructs the Arnold
spectrum and proves
Theorem~\ref{thm:main-bar}. Section~\ref{sec:moduli-comparison}
establishes the excisive comparison theorem,
Theorem~\ref{thm:main-excisive}, the derived blow-up construction, and
the Goodwillie decomposition of cotangent thickenings along boundary
trees. Section~\ref{sec:cotangent} carries out the cotangent thickening
over $\mathbb{Z}$ and the noncommutative motivic realization of
Theorem~\ref{thm:main-realization}. Finally,
Section~\ref{sec:computations} carries out the computations at $n = 4,
5, 6$, derives the $5$-term relation for the Rogers and Bloch--Wigner
dilogarithms, constructs the $5$-simplex resolution of quadratic Arnold
relations at $n = 6$, and establishes the comparison with the Goncharov
Lie coalgebra and the $22$-term relation.
\section{Review of the Arnold algebra}\label{sec:arnold-review}

This section collects background results on the cohomology and global
logarithmic differential forms of $\Conf_{n-1}(\mathbb{C})$,
$\Mopen_{0,n}$, and $\Mbar_{0,n}$. Sections~\ref{subsec:arnold-algebra}
and~\ref{subsec:arnold-M0n} recall the Arnold algebra $\Arn_m$, its
isomorphism with $H^*(\Conf_m(\mathbb{C}); \mathbb{Z})$, and the
identification of $H^*(\Mopen_{0,n}; \mathbb{Z})$ with
$\Arn_{n-1}/(\omega_{12})$. Section~\ref{subsec:log-forms} identifies
global logarithmic forms on $\Mbar_{0,n}$ with $H^*(\Mopen_{0,n};
\mathbb{C})$, proves their generation from $\Mopen_{0,4}$ modulo
$5$-point cross-ratio relations in Proposition~\ref{prop:arnold-n4-gen},
and records the boundary divisor presentation of $H^{2*}(\Mbar_{0,n};
\mathbb{Z})$. Section~\ref{subsec:arnold-koszul} reviews Koszul duality
over $\mathbb{Q}$ between $\Arn_m \otimes_{\mathbb{Z}} \mathbb{Q}$ and
$U(\mathfrak{t}_m)$.

\subsection{Configuration spaces and the Arnold algebra}\label{subsec:arnold-algebra}
For $m \ge 1$, write $\Conf_m(\mathbb{C})$ for the ordered configuration
space $\{(z_1,\dots,z_m) \in \mathbb{C}^m \mid z_i \neq z_j \text{ for }
i \neq j\}$ of $m$ points in $\mathbb{C}$. It is the complement of the
braid arrangement $\{z_i = z_j\}_{i < j}$ and is a $K(\pi,1)$ for the
pure braid group $P_m$. For $i \neq j$, consider the logarithmic
$1$-forms $\omega_{ij} = d\log(z_i - z_j) = (dz_i - dz_j)/(z_i - z_j)$
in $\Omega^1(\Conf_m(\mathbb{C}))$, which satisfy $\omega_{ij} =
\omega_{ji}$.

\begin{definition}\label{def:arnold-algebra}
For $m \ge 1$, the \emph{Arnold algebra} $\Arn_m$ is the
graded-commutative $\mathbb{Z}$-algebra generated by degree-$1$ classes
$\omega_{ij}$ for $1 \le i \neq j \le m$, subject to the relations
\begin{enumerate}
    \item[(A0)] the symmetry and square-zero relations $\omega_{ij} = \omega_{ji}$ and $\omega_{ij}^2 = 0$;
    \item[(A1)] the \emph{Arnold relation}
    \[
        \omega_{ij}\omega_{jk} + \omega_{jk}\omega_{ki} + \omega_{ki}\omega_{ij} = 0
    \]
    for any pairwise distinct indices $i, j, k$.
\end{enumerate}
Equivalently, $\Arn_m = \Lambda_{\mathbb{Z}}[\omega_{ij} \mid i <
j]/I_m$, where $I_m$ is the ideal generated by the relations (A1). The
degree grading is the \emph{weight} grading, and $\Arn_m$ is a quadratic
algebra.
\end{definition}

\begin{theorem}[\cite{Arn69} Theorem~1 and Corollary~2, \cite{Bri73} Lemme~5, \cite{OS80} Theorem~5.2]\label{thm:arnold}
Let $m \ge 1$.
\begin{enumerate}
    \item Sending $\omega_{ij}$ to $\bigl[\tfrac{1}{2\pi i}\,d\log(z_i - z_j)\bigr]$ induces an isomorphism of graded rings
    \[
        \Arn_m \longrightarrow H^*(\Conf_m(\mathbb{C}); \mathbb{Z}).
    \]
    \item The ring $\Arn_m$ is free abelian with basis the monomials $\omega_{i_1 j_1}\cdots\omega_{i_k j_k}$ satisfying $i_s < j_s$ for all $s$ and $j_1 < \dots < j_k$. Hence, its Poincar\'e polynomial is
    \[
        \sum_{k \ge 0} \operatorname{rk}\Arn_m^k\, t^k = \prod_{k=1}^{m-1}(1 + kt).
    \]
\end{enumerate}
\qed
\end{theorem}

The Arnold relation $\omega_{ij}\wedge\omega_{jk} +
\omega_{jk}\wedge\omega_{ki} + \omega_{ki}\wedge\omega_{ij} = 0$ already
holds at the level of differential forms on $\Conf_m(\mathbb{C})$ prior
to passing to cohomology \cite[Lemma~1]{Arn69}.

\subsection{From \texorpdfstring{$\Conf_{n-1}(\mathbb{C})$}{Conf} to \texorpdfstring{$\Mopen_{0,n}$}{M0n}}\label{subsec:arnold-M0n}
Let $n \ge 3$ and let $\Mopen_{0,n}$ denote the moduli space of $n$
distinct ordered points on $\mathbb{P}^1$ modulo
$\mathrm{PGL}_2$. Throughout this paper, for any commutative ring $R$,
we write $H^*(\Mopen_{0,n}; R)$ and $H^*(\Mbar_{0,n}; R)$ for the
singular cohomology of the complex manifolds $\Mopen_{0,n}(\mathbb{C})$
and $\Mbar_{0,n}(\mathbb{C})$. Sending $(z_1,\dots,z_{n-1})$ to
$(z_1,\dots,z_{n-1},\infty)$ identifies $\Mopen_{0,n}$ with
$\Conf_{n-1}(\mathbb{C})/\mathrm{Aff}(1)$ for the free action of
$\mathrm{Aff}(1) = \mathbb{C} \rtimes \mathbb{C}^\times$, matching the
tree convention below with leaves $z_1,\dots,z_{n-1}$ and root
$\infty$. Normalizing $z_1 = 0$ and $z_2 = 1$ via the isomorphism
$\Conf_{n-1}(\mathbb{C}) \to \mathbb{C} \times \mathbb{C}^\times \times
\Mopen_{0,n}$, $(z_1,\dots,z_{n-1}) \mapsto \bigl(z_1,\, z_2 - z_1,\,
\tfrac{z_i - z_1}{z_2 - z_1}\bigr)_{i \ge 3}$, with inverse $(z_1, u,
w_i) \mapsto (z_1, z_1 + u, z_1 + u w_i)$, identifies $\omega_{12} =
d\log u$ with the generator of $H^1(\mathbb{C}^\times; \mathbb{Z})$ and
gives the affine model
\[
    \Mopen_{0,n} \simeq \{(w_3,\dots,w_{n-1}) \in (\mathbb{C} \setminus \{0,1\})^{n-3} \mid w_i \neq w_j\}.
\]
Applying the K\"unneth theorem to this splitting together with
Theorem~\ref{thm:arnold} gives the cohomology ring of $\Mopen_{0,n}$.

\begin{proposition}[\cite{Arn69} Corollary~2, \cite{Coh76} Part~III, Section~1]\label{prop:arnold-M0n}
For $n \ge 3$, there are graded ring isomorphisms
\[
    H^*(\Conf_{n-1}(\mathbb{C}); \mathbb{Z}) \cong H^*(\Mopen_{0,n}; \mathbb{Z}) \otimes \Lambda[\omega_{12}],
    \qquad
    H^*(\Mopen_{0,n}; \mathbb{Z}) \cong \Arn_{n-1}/(\omega_{12}),
\]
and the Poincar\'e polynomial of $\Mopen_{0,n}$ is $\prod_{k=2}^{n-2}(1 + kt)$. \qed
\end{proposition}

\subsection{Logarithmic forms on \texorpdfstring{$\Mbar_{0,n}$}{M0n-bar} and boundary strata}\label{subsec:log-forms}
The compactification $\Mbar_{0,n}$ is a smooth projective variety whose
boundary $D = \Mbar_{0,n} \setminus \Mopen_{0,n}$ is a simple normal
crossings divisor, cut out in local analytic coordinates $(t_1, \dots,
t_{n-3})$ as a union of coordinate hyperplanes $D = \{t_1 \cdots t_r =
0\}$ \cite[Sections~1--2]{Kee92}. Its codimension-$k$ strata are indexed
by stable $n$-marked trees $T$ with $k$ internal edges; each open
stratum is isomorphic to $\prod_{v \in V(T)}
\Mopen_{0,\operatorname{val}(v)}$ with $\operatorname{val}(v) \ge 3$
\cite[Section~2]{Kee92}, \cite[Section~3]{KM94}, and closure relations
correspond to the edge contractions $T \to T/e$ defining $\Tree(n)$ in
Section~\ref{sec:categorical}.

Let $j \colon \Mopen_{0,n} \hookrightarrow \Mbar_{0,n}$ be the open
inclusion, and let $\Omega^\bullet_{\Mbar_{0,n}}(\log D) \subset
j_*\Omega^\bullet_{\Mopen_{0,n}}$ be the complex of logarithmic
differential forms along $D$, consisting of differential forms on
$\Mopen_{0,n}$ that are locally generated over
$\mathcal{O}_{\Mbar_{0,n}}$ as an exterior algebra by $dt_1/t_1, \dots,
dt_r/t_r$ and $dt_{r+1}, \dots, dt_{n-3}$ where $D = \{t_1 \cdots t_r =
0\}$~\cite[Section~3.1]{Del71}. By Deligne's mixed Hodge theory
\cite[Section~3.2, Corollaire~3.2.13]{Del71}, the Hodge--de~Rham
spectral sequence
\[
E_1^{p,q} = H^q\bigl(\Mbar_{0,n}, \Omega^p_{\Mbar_{0,n}}(\log D)\bigr) \Longrightarrow H^{p+q}(\Mopen_{0,n}; \mathbb{C})
\]
degenerates at $E_1$. Since $H^*(\Mopen_{0,n}; \mathbb{C})$ is generated by the classes of $\omega_{ij}$ of Hodge type $(1,1)$, each $H^k(\Mopen_{0,n}; \mathbb{C})$ is pure of type $(k,k)$, so $\mathrm{Gr}_F^p H^k(\Mopen_{0,n}; \mathbb{C}) = 0$ for $p \neq k$. This gives the following identification.

\begin{proposition}[\cite{Del71} Corollaire~3.2.13(ii), \cite{Bro09} Section~3.2, \cite{Dup14} Theorem~1.2]\label{prop:log-arnold}
For $n \ge 3$, global logarithmic forms on $\Mbar_{0,n}$ are closed, and
inclusion into the de Rham complex of $\Mopen_{0,n}$ induces an
isomorphism of graded $\mathbb{C}$-algebras
\[
    H^0\bigl(\Mbar_{0,n}, \Omega^\bullet(\log D)\bigr) \longrightarrow H^*(\Mopen_{0,n}; \mathbb{C}) \cong \Arn_{n-1} \otimes \mathbb{C} \big/ (\omega_{12}).
\]
The algebra $H^0(\Mbar_{0,n}, \Omega^\bullet(\log D))$ of global
logarithmic forms is generated by $d\log w_i$, $d\log(w_i - 1)$, and
$d\log(w_i - w_j)$ in the model of Section~\ref{subsec:arnold-M0n},
subject to (A0) and (A1). \qed
\end{proposition}

For $n \ge 4$, let $\mathcal{Q}_n = \{I \subseteq \{1,\dots,n\} \mid |I|
= 4\}$ index the forgetful morphisms $\pi_I \colon \Mbar_{0,n} \to
\Mbar_{0,I} \cong \PP^1$ \cite[Theorem~2.4]{Knu83}, which restrict on
the open locus to $\pi_I \colon \Mopen_{0,n} \to \Mopen_{0,I} \cong
\PP^1 \setminus \{0,1,\infty\}$.

\begin{proposition}\label{prop:arnold-n4-gen}
For $n \ge 4$, the graded ring $H^*(\Mopen_{0,n}; \mathbb{Z})$ and the
algebra $H^0(\Mbar_{0,n}, \Omega^\bullet(\log D))$ of global logarithmic
forms are generated in degree $1$ by the pullbacks $\pi_I^*
H^1(\Mopen_{0,I}; \mathbb{Z})$ for $I \in \mathcal{Q}_n$. Linear
dependencies among these pulled-back $1$-forms are generated by
$5$-point multiplicative cross-ratio identities, while each quadratic
Arnold relation is the pullback along $\pi_{\{i,j,k,n\}}$ of $d\log(w -
1) \wedge d\log w = 0$ in $H^2(\Mopen_{0,4}; \mathbb{Z}) = 0$.
\end{proposition}
\begin{proof}
In the normalized coordinates $(z_1, z_2, z_3, \dots, z_{n-1}, z_n) =
(0, 1, w_3, \dots, w_{n-1}, \infty)$ of Section~\ref{subsec:arnold-M0n},
we have $\omega_{12} = 0$. For $3 \le i \le n - 1$, the morphism
$\pi_{\{1,2,i,n\}}$ projects to $w_i \in \Mopen_{0,4}$, pulling back
$d\log w$ and $d\log(w - 1)$ to $\omega_{1i} = d\log w_i$ and
$\omega_{2i} = d\log(w_i - 1)$. For $3 \le i < j \le n - 1$, the
morphism $\pi_{\{1,i,j,n\}}$ computes $w_j/w_i$, so
$\pi_{\{1,i,j,n\}}^*(d\log(w - 1)) = d\log(w_j - w_i) - d\log w_i =
\omega_{ij} - \omega_{1i}$; hence, $\omega_{ij} = \omega_{1i} +
(\omega_{ij} - \omega_{1i})$ lies in $\sum_{I \in \mathcal{Q}_n} \pi_I^*
H^1(\Mopen_{0,I}; \mathbb{Z})$. For any distinct $i, j, k \in
\{1,\dots,n-1\}$, normalizing $(z_k, z_i, z_j, \infty) \mapsto (0, 1, w,
\infty)$ with $w = (z_j - z_k)/(z_i - z_k)$ gives
$\pi_{\{i,j,k,n\}}^*(d\log w) = \omega_{jk} - \omega_{ik}$ and
$\pi_{\{i,j,k,n\}}^*(d\log(w - 1)) = \omega_{ij} - \omega_{ik}$, whence
\[
    \pi_{\{i,j,k,n\}}^*\bigl(d\log(w - 1) \wedge d\log w\bigr)
    = (\omega_{ij} - \omega_{ik}) \wedge (\omega_{jk} - \omega_{ik})
    = \omega_{ij}\wedge\omega_{jk} + \omega_{jk}\wedge\omega_{ki} + \omega_{ki}\wedge\omega_{ij} = 0,
\]
recovering each generator of the Arnold ideal (A1). For an arbitrary
quartet $\{a,b,c,d\} \in \mathcal{Q}_n$, the cross-ratio $r(z_a, z_b,
z_c, z_d) = \frac{(z_a - z_c)(z_b - z_d)}{(z_a - z_d)(z_b - z_c)}$ pulls
back $d\log r = \omega_{ac} + \omega_{bd} - \omega_{ad} -
\omega_{bc}$. Modulo the $5$-point cocycle identities
$r(z_p,z_q,z_r,z_s)\,r(z_p,z_q,z_s,z_t) = r(z_p,z_q,z_r,z_t)$, any
$d\log r(z_a,z_b,z_c,z_d)$ reduces via $\{a,b,c,d,n\}$ to quartets
containing $n$, then via $\{1,a,b,c,n\}$ to quartets containing
$\{1,n\}$, and for $3 \le i < j \le n - 1$ the identity
$r(z_1,z_n,z_j,z_i) = r(z_1,z_n,z_j,z_2)\,r(z_1,z_n,z_2,z_i)$ reduces
$d\log r(z_1,z_n,z_j,z_i)$ to $\pi_{\{1,2,i,n\}}^* d\log w$ and
$\pi_{\{1,2,j,n\}}^* d\log w$. Hence, the quotient of $\bigoplus_{I \in
\mathcal{Q}_n} H^1(\Mopen_{0,I}; \mathbb{Z})$ by the $5$-point
identities is spanned by the $\binom{n-1}{2} - 1$ generators
$\{\pi_{\{1,2,i,n\}}^* d\log w,\, \pi_{\{1,2,i,n\}}^* d\log(w - 1)\}_{3
\le i \le n-1}$ and $\{\pi_{\{1,i,j,n\}}^* d\log(w - 1)\}_{3 \le i < j
\le n-1}$, which map bijectively onto the $\mathbb{Z}$-basis
$\{\omega_{1i}, \omega_{2i}, \omega_{ij}\}$ of $H^1(\Mopen_{0,n};
\mathbb{Z})$; thus the $5$-point identities generate all linear
dependencies.
\end{proof}

\begin{theorem}[\cite{Kee92} Theorem~1]\label{thm:keel-chow}
For $n \ge 4$, the Chow ring $A^*(\Mbar_{0,n})$ and the cohomology ring
$H^{2*}(\Mbar_{0,n}; \mathbb{Z})$ are generated by the boundary divisor
classes $[D_S]$ for partitions $S \sqcup S^c = \{1,\dots,n\}$ with $|S|,
|S^c| \ge 2$. All linear relations among $[D_S]$ are pulled back along
the forgetful morphisms $\pi_I \colon \Mbar_{0,n} \to \Mbar_{0,I} \cong
\PP^1$ for $4$-element subsets $I \subseteq \{1,\dots,n\}$ from the
linear equivalences
\[
    [D_{\{a,b\}|\{c,d\}}] = [D_{\{a,c\}|\{b,d\}}] = [D_{\{a,d\}|\{b,c\}}]
\]
on $\Mbar_{0,4} \cong \PP^1$, all multiplicative relations are generated
by $[D_S]\cdot[D_{S'}] = 0$ for incompatible splits, and
$H_2(\Mbar_{0,n}; \mathbb{Z})$ is spanned by the $1$-dimensional
boundary strata $\Mbar_{0,4} \hookrightarrow \Mbar_{0,n}$. \qed
\end{theorem}

\begin{remark}\label{rem:residue-tree}
Along a boundary divisor $D_S \simeq \Mbar_{0,|S|+1} \times
\Mbar_{0,|S^c|+1}$ with $S \subset \{1,\dots,n-1\}$ and $|S| \ge 2$, the
logarithmic residue of a logarithmic form is a logarithmic form on
$\Mopen_{0,|S|+1} \times \Mopen_{0,|S^c|+1}$. In the affine coordinates
of $\Conf_{n-1}(\mathbb{C})$, the form $\omega_{ij}$ with $i, j \in S$
has residue $1$ along the collision locus of $S$, whereas $\omega_{ij}$
has no pole there if at most one of $i, j$ lies in $S$. Iterating
residues along nested divisors decomposes the logarithmic complex along
trees \cite[Section~3]{Bro09}, \cite[Section~2]{Gon01},
\cite[Section~2]{Gon05}; in Section~\ref{sec:abstract}, we lift this
stratification to a colimit over $\Tree(n)$.
\end{remark}

\subsection{Koszul duality and the operadic viewpoint}\label{subsec:arnold-koszul}
\begin{theorem}[\cite{Koh85} Th\'eor\`eme~1, \cite{Dru91} Section~2, \cite{SY97} Theorem~4.6]\label{thm:arnold-koszul}
Over $\mathbb{Q}$, the algebra $\Arn_m$ is quadratic Koszul. Its Koszul
dual is the universal enveloping algebra of the Drinfeld--Kohno Lie
algebra $\mathfrak{t}_m$, generated by $t_{ij} = t_{ji}$ for $i \neq j$
with relations
\[
    [t_{ij}, t_{kl}] = 0 \quad (\{i,j\} \cap \{k,l\} = \emptyset),
    \qquad
    [t_{ij}, t_{ik} + t_{jk}] = 0.
\]
In particular, $P_{\Arn_m}(-t) \cdot P_{U(\mathfrak{t}_m)}(t) = 1$, where $P_{U(\mathfrak{t}_m)}(t) = \prod_{k=1}^{m-1}(1 - kt)^{-1}$. \qed
\end{theorem}

Varying $m$, the homology groups $H_*(\Conf_m(\mathbb{C}))$ form the
Gerstenhaber operad $H_*(E_2)$ of Cohen \cite[Part~III,
Section~1]{Coh76}, and the cohomology rings $\Arn_m \cong
H^*(\Conf_m(\mathbb{C}))$ form the dual cooperad in which the Arnold
relation (A1) dualizes the Jacobi identity
\cite[Section~5]{GJ94}. Likewise, the homology of $\Mopen_{0,n+1}$ forms
Getzler's gravity operad \cite[Sections~3--4]{Get95}, and the homology
of $\Mbar_{0,n+1}$ forms the hypercommutative operad, paralleling the
shifted Lie operad of Goodwillie derivatives of the identity functor
\cite[Theorem~1.1]{Chi05}.

\section{Admissible \texorpdfstring{$\infty$}{infinity}-categories and the tree \texorpdfstring{$\infty$}{infinity}-operad}\label{sec:categorical}

This section defines admissible target $\infty$-categories and
constructs the tree categories indexing boundary strata and forgetful
morphisms of stable rational curves. After introducing admissible
$\infty$-categories in Definition~\ref{def:ambient},
Section~\ref{subsec:polylog-trees} defines stable rooted trees, planar
decorations, and the edge-contraction categories $\Tree(n)$ and
$\Tree^\circ(n)$, identifying $\Tree(I)$ with the poset of proper
laminar families on $I$ in
Lemma~\ref{lem:tree-poset}. Section~\ref{subsec:tree-operad} constructs
the colored $\infty$-operad $\Tree^\otimes$, identifies the slice
categories of its symmetric monoidal envelope with
$\mathrm{N}(\Tree(n))$ in Proposition~\ref{prop:tree-envelope}, and
adjoins leaf-deletion stabilizations to form the symmetric monoidal
$\infty$-category $\mathbf{STree}^\otimes$.

\begin{definition}\label{def:ambient}
An $\infty$-category $\CC$ is an \emph{admissible $\infty$-category} if
$\CC$ is presentable and stable, and is equipped with a symmetric
monoidal structure $\CC^\otimes$ whose tensor product $\otimes$
preserves small colimits in each variable.
\end{definition}

\subsection{Stable trees, planar \texorpdfstring{$R$}{R}-decorations, and contractions}\label{subsec:polylog-trees}
Following Kontsevich--Manin \cite[Section~3]{KM94}, Getzler--Kapranov
\cite[Section~2]{GK95}, and Borisov--Manin \cite[Section~1]{BM08}, we
represent trees via half-edges; compare Gangl--Goncharov--Levin
\cite[Section~3]{GGL09} for planar $R$-decorated trees.

\begin{definition}\label{def:stable-tree}
Let $I$ be a finite set with $|I| \ge 2$. An \emph{$I$-labeled stable
rooted tree} is a tuple $T = (V(T), H(T), \partial_T, \iota_T, r_T,
\lambda_T)$ consisting of:
\begin{enumerate}
    \item a nonempty finite set $V(T)$ of \emph{vertices} and a finite set $H(T)$ of \emph{half-edges} or \emph{flags};
    \item an incidence map $\partial_T \colon H(T) \to V(T)$ and an
	  involution $\iota_T \colon H(T) \to H(T)$ with $\iota_T^2 =
	  \mathrm{id}_{H(T)}$;
    \item a distinguished fixed point $r_T \in L_{\mathrm{ext}}(T) = \{h
	  \in H(T) \mid \iota_T(h) = h\}$, called the \emph{root},
	  together with a bijection $\lambda_T \colon I \to L(T) =
	  L_{\mathrm{ext}}(T) \setminus \{r_T\}$ labeling the
	  \emph{leaves},
\end{enumerate}
subject to the following conditions:
\begin{itemize}
    \item Let $E_{\mathrm{int}}(T)$ denote the set of $2$-element orbits
	  $e = \{h, \iota_T(h)\}$ of $\iota_T$, called \emph{internal
	  edges}. The graph with vertex set $V(T)$ and edge set
	  $E_{\mathrm{int}}(T)$, where $e = \{h, \iota_T(h)\}$ joins
	  $\partial_T(h)$ and $\partial_T(\iota_T(h))$, is connected and
	  acyclic; in particular, $|V(T)| - |E_{\mathrm{int}}(T)| = 1$
	  and $\partial_T(h) \neq \partial_T(\iota_T(h))$ for each
	  internal edge.
    \item For each vertex $v \in V(T)$, set $H(v) =
	  \partial_T^{-1}(v)$. Since $T$ is a tree, there is a unique
	  simple path from $v$ to $\partial_T(r_T)$, whose initial
	  half-edge, or $r_T$ itself if $v = \partial_T(r_T)$, defines
	  the \emph{outgoing half-edge} $\mathrm{out}(v) \in H(v)$. The
	  complement $\mathrm{in}(v) = H(v) \setminus
	  \{\mathrm{out}(v)\}$ is the set of \emph{incoming half-edges}
	  at $v$, with \emph{arity} $|v| = |\mathrm{in}(v)|$ and
	  \emph{valence} $\operatorname{val}(v) = |H(v)| = |v| + 1$. We
	  require $|v| \ge 2$, equivalently $\operatorname{val}(v) \ge
	  3$, for each $v \in V(T)$.
\end{itemize}
An isomorphism $\psi \colon T \to T'$ of $I$-labeled stable rooted trees
is a pair of bijections $\psi_V \colon V(T) \to V(T')$ and $\psi_H
\colon H(T) \to H(T')$ compatible with $\partial$, $\iota$, $r$, and
$\lambda$.
\end{definition}

For an integer $n \ge 3$, setting $I = \underline{n-1} = \{1, \dots,
n-1\}$ gives an \emph{$n$-pointed stable rooted tree} with $n - 1$
leaves and the root, matching the normalization of
Section~\ref{subsec:arnold-M0n}. Counting incoming half-edges gives
\[
    \sum_{v \in V(T)} |v| = |I| + |E_{\mathrm{int}}(T)| \ge 2|V(T)| = 2\bigl(|E_{\mathrm{int}}(T)| + 1\bigr),
\]
so any $n$-pointed stable rooted tree satisfies $0 \le
|E_{\mathrm{int}}(T)| \le n - 3$. The unique tree with
$E_{\mathrm{int}}(T) = \emptyset$ is the \emph{corolla} $\tau_I$,
written $\tau_n$ for $I = \underline{n-1}$, whose single vertex has
incoming arity $n - 1$ and valence $n$. Trees attaining
$|E_{\mathrm{int}}(T)| = n - 3$ are the \emph{binary} trees,
characterized by $|v| = 2$, equivalently $\operatorname{val}(v) = 3$,
for all $v \in V(T)$.

Following Gangl--Goncharov--Levin \cite[Section~3.1]{GGL09}, we also
record planar orderings and external parameter decorations on stable
rooted trees.

\begin{definition}\label{def:planar-rdeco}
A \emph{planar} stable rooted tree is a stable rooted tree $T$ equipped
with a linear ordering of $\mathrm{in}(v)$ for each $v \in V(T)$,
inducing a linear ordering on $L(T)$. For a set of parameters $R$, an
\emph{$R$-decorated} tree is a planar stable rooted tree $T$ equipped
with a map $\delta \colon L_{\mathrm{ext}}(T) \to R$ assigning
parameters to the external half-edges.
\end{definition}

\begin{remark}\label{rem:polygon-ggl}
An $n$-pointed planar stable rooted tree is dual to a dissection of a
convex $n$-gon with a distinguished base side by non-crossing diagonals:
each vertex $v$ corresponds to a $(|v|+1)$-gon cell, each internal edge
$e$ to a diagonal, and binary planar trees to triangulations, so
$n$-pointed planar trees index the face poset of the Stasheff
associahedron $K_{n-1}$ tessellating $\Mbar_{0,n}(\mathbb{R})$
\cite[Sections~3--5]{GGL09}. Passing from planar trees to the non-planar
labeled trees of Definition~\ref{def:stable-tree} retains the
$\mathfrak{S}_{n-1}$-symmetry, and the $\mathfrak{S}_n$-symmetry upon
forgetting the root \cite[Section~2]{GK95}, indexing all boundary strata
of $\Mbar_{0,n}$ over $\mathrm{Spec}\,\mathbb{Z}$.
\end{remark}

\begin{definition}\label{def:edge-contraction}
Let $T$ be an $I$-labeled stable rooted tree and let $e = \{h, h'\} \in
E_{\mathrm{int}}(T)$ be an internal edge joining distinct vertices $u =
\partial_T(h)$ and $w = \partial_T(h')$. The \emph{contraction} $T/e$ is
the $I$-labeled stable rooted tree with $V(T/e) = \bigl(V(T) \setminus
\{u, w\}\bigr) \sqcup \{u \star_e w\}$ and $H(T/e) = H(T) \setminus \{h,
h'\}$, with incidence map $\partial_{T/e}$ obtained by composing
$\partial_T|_{H(T/e)}$ with the quotient map $V(T) \to V(T/e)$
identifying $u$ and $w$ with $u \star_e w$, and with $\iota_{T/e},
r_{T/e}, \lambda_{T/e}$ induced by restriction. The merged vertex has
incoming arity $|u \star_e w| = |u| + |w| - 1 \ge 3$, so stability is
preserved.

Let $\Tree(I)$ denote the category whose objects are $I$-labeled stable
rooted trees and whose morphisms are generated by label-preserving
isomorphisms and elementary edge contractions $\pi_e \colon T \to T/e$,
subject to compatibility with isomorphisms and commutativity of
contracting distinct internal edges. For $n \ge 3$, we write $\Tree(n) =
\Tree(\underline{n-1})$ and denote by $\Tree^\circ(n) = \Tree(n)
\setminus \{\tau_n\}$ the full subcategory spanned by trees with at
least one internal edge.
\end{definition}

\begin{lemma}\label{lem:tree-poset}
Let $I$ be a finite set with $|I| \ge 2$.
\begin{enumerate}
    \item Each $T \in \Tree(I)$ has trivial automorphism group in
	  $\Tree(I)$.
    \item Call a collection $\mathcal{N}$ of subsets of $I$ a
	  \emph{proper laminar family} if $2 \le |A| < |I|$ for all $A
	  \in \mathcal{N}$ and any two $A, B \in \mathcal{N}$ satisfy $A
	  \cap B = \emptyset$, $A \subseteq B$, or $B \subseteq
	  A$. Assigning to each $T \in \Tree(I)$ the family
	  $\mathcal{N}(T) = \{A_e \mid e \in E_{\mathrm{int}}(T)\}$,
	  where $A_e \subsetneq I$ is the set of leaves in the connected
	  component of $T \setminus \{e\}$ not containing the root
	  $r_T$, induces an equivalence of categories between $\Tree(I)$
	  and the finite poset of proper laminar families on $I$ ordered
	  by reverse inclusion $\mathcal{N} \supseteq \mathcal{N}'$.
    \item Under this equivalence, an edge contraction $\pi_e \colon T \to T/e$ corresponds to removing $A_e$ from $\mathcal{N}(T)$. In particular, the corolla $\tau_I$ with $\mathcal{N}(\tau_I) = \emptyset$ is the terminal object of $\Tree(I)$, and the minimal objects are the binary trees.
\end{enumerate}
\end{lemma}
\begin{proof}
Since $T$ is a tree, removing an internal edge $e$ separates $T$ into
two connected components; stability ensures $2 \le |A_e| < |I|$, and
acyclicity forces any two $A_e, A_{e'}$ to be disjoint or
nested. Conversely, augmenting a proper laminar family $\mathcal{N}$ by
$I$ and the singletons $\{\{i\} \mid i \in I\}$ produces a finite poset
$\overline{\mathcal{N}}$ under inclusion whose Hasse diagram
reconstructs $T$, with vertices given by $\mathcal{N} \cup \{I\}$ and
leaves by singletons. Since the leaf labels $\lambda_T \colon I \to
L(T)$ fix each singleton and therefore fix each element of
$\overline{\mathcal{N}}$, any automorphism of $T$ in $\Tree(I)$ is the
identity. Contracting $e$ deletes $A_e$ from $\overline{\mathcal{N}}$.
\end{proof}

For $n \ge 3$, each tree $T \in \Tree(n)$ indexes a closed boundary stratum
\[
    D_T \cong \prod_{v \in V(T)} \Mbar_{0,\operatorname{val}(v)} = \prod_{v \in V(T)} \Mbar_{0,|v|+1} \hookrightarrow \Mbar_{0,n}
\]
of codimension $|E_{\mathrm{int}}(T)| = |V(T)| - 1$
\cite[Section~2]{Kee92}, \cite[Section~3]{KM94}. Edge contractions
$\pi_e \colon T \to T/e$ correspond to the closed immersions $D_T
\hookrightarrow D_{T/e}$. The terminal corolla $\tau_n$ corresponds to
$\Mbar_{0,n}$, while the punctured category $\Tree^\circ(n)$ indexes the
stratification of the boundary divisor $D = \Mbar_{0,n} \setminus
\Mopen_{0,n}$.

\subsection{The colored \texorpdfstring{$\infty$}{infinity}-operad \texorpdfstring{$\Tree^\otimes$}{Tree} and stabilized tree category \texorpdfstring{$\mathbf{STree}^\otimes$}{STree}}\label{subsec:tree-operad}
As in Borisov--Manin \cite[Section~1]{BM08} and Kaufmann--Ward
\cite[Section~1.5]{KW17}, the categories $\Tree(I)$ form the operations
of a colored $\infty$-operad $\Tree^\otimes$ in the sense of Lurie
\cite[Section~2.1.1]{HA}.

\begin{definition}\label{def:grafting}
Given $T \in \Tree(I)$ and a family of stable rooted trees $S_v \in
\Tree(\mathrm{in}(v))$ indexed by $v \in V(T)$, the \emph{vertex
substitution} $T \circ \{S_v\}_{v \in V(T)} \in \Tree(I)$ has vertex set
$V(T \circ \{S_v\}) = \bigsqcup_{v \in V(T)} V(S_v)$, half-edge set $H(T
\circ \{S_v\}) = \bigsqcup_{v \in V(T)} H(S_v)$, incidence map
$\bigsqcup_v \partial_{S_v}$, root $r_{S_{v_0}}$ for $v_0 =
\partial_T(r_T)$, and involution $\iota$ extending each $\iota_{S_v}$ by
pairing $r_{S_u}$ with $\lambda_{S_w}(h')$ for each internal edge $e =
\{\mathrm{out}(u), h'\} \in E_{\mathrm{int}}(T)$ with $h' \in
\mathrm{in}(w)$, with leaves labeled by $I$ via
$\lambda_{S_v}(\lambda_T(i))$ for $\lambda_T(i) \in \mathrm{in}(v)$.
\end{definition}

As in \cite[Section~3]{KM94} and \cite[Section~1]{BM08}, vertex
substitution is associative and unital with units
$\tau_{\mathrm{in}(v)}$, and contracting all internal edges inside the
inserted subtrees $S_v$ recovers $T$. We pass from colored operads to
$\infty$-operads via the operadic nerve $\mathrm{N}^\otimes$
\cite[Construction~2.1.1.7]{HA}.

\begin{definition}\label{def:tree-operad}
Let $\mathbf{Tree}$ denote the small symmetric colored operad defined as
follows:
\begin{itemize}
    \item The set of colors is $\{\underline{k} \mid k \ge 2\}$, where
	  $\underline{k} = \{1, \dots, k\}$ represents the isomorphism
	  class of the $(k+1)$-pointed corolla $\tau_{k+1}$.
    \item For $r \ge 1$ and colors $\underline{k}_1, \dots,
	  \underline{k}_r, \underline{k}$, the operation set
	  $\Mul_{\mathbf{Tree}}(\underline{k}_1, \dots, \underline{k}_r;
	  \underline{k})$ consists of isomorphism classes of triples
	  $\bigl(T, \alpha, \{\beta_a\}_{a=1}^r\bigr)$ formed by a tree
	  $T \in \Tree(\underline{k})$, a bijection $\alpha \colon \{1,
	  \dots, r\} \to V(T)$, and bijections $\beta_a \colon
	  \underline{k}_a \to \mathrm{in}(\alpha(a))$ for $1 \le a \le
	  r$, where an isomorphism of triples is an isomorphism $\psi
	  \colon T \to T'$ in $\Tree(\underline{k})$ intertwining
	  $\alpha$ and $\{\beta_a\}$. For $r = 0$, we set
	  $\Mul_{\mathbf{Tree}}(\emptyset; \underline{k}) = \emptyset$.
    \item Operadic composition is given by vertex substitution in
	  Definition~\ref{def:grafting}, transporting leaf labels along
	  the bijections $\beta_a$ and concatenating vertex orderings
	  lexicographically. The identity $1$-ary operation on
	  $\underline{k}$ is $(\tau_{\underline{k}}, \mathrm{id},
	  \mathrm{id}_{\underline{k}})$, and $\mathfrak{S}_r$ acts by
	  permuting $\alpha$.
\end{itemize}
Applying the operadic nerve $\mathrm{N}^\otimes$ to $\mathbf{Tree}$ defines the \emph{colored $\infty$-operad of stable rooted trees}
\[
    p \colon \Tree^\otimes = \mathrm{N}^\otimes(\mathbf{Tree}) \longrightarrow \mathrm{N}(\Fin).
\]
\end{definition}

An object of $\Tree^\otimes$ over $\langle r \rangle \in \Fin$ is an
$r$-tuple of colors $(\underline{k}_1, \dots, \underline{k}_r)$, and a
morphism $(\underline{k}_1, \dots, \underline{k}_r) \to
(\underline{\ell}_1, \dots, \underline{\ell}_s)$ covering $\varphi
\colon \langle r \rangle \to \langle s \rangle$ is a forest of $s$
stable rooted trees $T_b \in
\Mul_{\mathbf{Tree}}\bigl((\underline{k}_a)_{a \in \varphi^{-1}(b)};
\underline{\ell}_b\bigr)$ for $1 \le b \le s$. Active morphisms over
$\langle r \rangle \to \langle 1 \rangle$ correspond to $r$-vertex trees
in $\Tree(\underline{k})$, while inert morphisms project onto subsets of
vertices.

Let $\Env(\Tree^\otimes) \to \mathrm{N}(\Fin)$ denote the symmetric
monoidal envelope of $\Tree^\otimes$ \cite[Construction~2.2.4.1]{HA},
with underlying symmetric monoidal $\infty$-category $\Env(\Tree) =
\Env(\Tree^\otimes)_{\langle 1 \rangle}$, characterized by the universal
property of \cite[Proposition~2.2.4.9]{HA} for maps of $\infty$-operads
into symmetric monoidal $\infty$-categories.

\begin{proposition}\label{prop:tree-envelope}
\begin{enumerate}
    \item For each $n = k + 1 \ge 3$, forgetting vertex and
	  incoming-leaf orderings defines an equivalence of
	  $\infty$-categories $\Env(\Tree)_{/\underline{k}} \to
	  \mathrm{N}(\Tree(n))$, with inverse equivalence
    \[
        \mathrm{N}(\Tree(n)) \longrightarrow \Env(\Tree)_{/\underline{k}}.
    \]
    \item Let $\CC^\otimes$ be an admissible $\infty$-category. Any
	  $\infty$-operad map $F \colon \Tree^\otimes \to \CC^\otimes$,
	  with underlying reduced $\infty$-operad $E = \{E(k)\}_{k \ge
	  0}$ defined by $E(0) = 0$, $E(1) = \mathbf{1}_{\CC}$, and
	  $E(k) = F(\underline{k})$ for $k \ge 2$, extends uniquely up
	  to contractible choice to a symmetric monoidal functor
	  $\widetilde{F} \colon \Env(\Tree^\otimes) \to
	  \CC^\otimes$. Composing with the equivalence of~(1) gives, for
	  each $n \ge 3$, a covariant diagram
    \[
        F_n \colon \mathrm{N}(\Tree(n)) \longrightarrow \Env(\Tree)_{/\underline{n-1}} \longrightarrow \Env(\Tree) \xrightarrow{\ \widetilde{F}_{\langle 1 \rangle}\ } \CC
    \]
    evaluating on any tree $T \in \Tree(n)$ to the tensor product
    \[
        F_n(T) \simeq \bigotimes_{v \in V(T)} E(|v|),
    \]
    and sending each internal edge contraction $\pi_e \colon T \to T/e$
	  to the corresponding operadic composition morphism in $\CC$.
\end{enumerate}
\end{proposition}
\begin{proof}
By \cite[Section~2.2.4]{HA}, $\Env(\Tree)$ is the nerve of the category
whose objects are finite tuples $(\underline{k}_1, \dots,
\underline{k}_r)$ and whose morphisms are active morphisms in
$\Tree^\otimes$, that is, forests $(S_1, \dots, S_s)$ covering active
maps $\varphi \colon \langle r \rangle \to \langle s \rangle$ in
$\Fin$. An object of $\Env(\Tree)_{/\underline{k}}$ is therefore an
active operation $(T, \alpha, \{\beta_a\}) \in
\Mul_{\mathbf{Tree}}(\underline{k}_1, \dots, \underline{k}_r;
\underline{k})$ with $r \ge 1$. Sending $(T, \alpha, \{\beta_a\})$ to $T
\in \Tree(\underline{k}) = \Tree(n)$ is essentially surjective.

A morphism from $(T, \alpha, \{\beta_a\})$ to $(T', \alpha',
\{\beta'_b\})$ in $\Env(\Tree)_{/\underline{k}}$ consists of an active
map $\varphi \colon \langle r \rangle \to \langle s \rangle$ and a
forest $\{S_b\}_{b=1}^s$ such that $T' \circ \{S_b\} \cong T$ in
$\Tree(\underline{k})$. By Lemma~\ref{lem:tree-poset}(1), $T$ has
trivial automorphism group in $\Tree(\underline{k})$, so two
representatives of $T$ are connected by a unique isomorphism in
$\Env(\Tree)_{/\underline{k}}$. More generally, a factorization $T \cong
T' \circ \{S_b\}$ exists if and only if $T'$ is obtained from $T$ by
contracting the disjoint union of $E_{\mathrm{int}}(S_b)$, in which case
the surjection $\varphi \colon V(T) \to V(T')$ and $\{S_b\}$ are
uniquely determined by $T \to T'$. Thus $\Env(\Tree)_{/\underline{k}}
\to \mathrm{N}(\Tree(n))$ is an equivalence.

For~(2), \cite[Proposition~2.2.4.9]{HA} gives the equivalence between
$\infty$-operad maps $\Tree^\otimes \to \CC^\otimes$ and symmetric
monoidal functors $\Env(\Tree^\otimes) \to \CC^\otimes$. Since
$\widetilde{F}_{\langle 1 \rangle}$ is symmetric monoidal, it sends
$(\underline{k}_1, \dots, \underline{k}_r)$ underlying $(T, \alpha,
\{\beta_a\})$ to $\bigotimes_{a=1}^r F(\underline{k}_a) \simeq
\bigotimes_{v \in V(T)} E(|v|)$, and sends each elementary contraction
$\pi_e \colon T \to T/e$ to the induced operadic composition morphism.
\end{proof}

To incorporate leaf-deletion stabilizations alongside boundary gluings,
we extend $\Env(\Tree^\otimes)$ by applying the operadic nerve
construction for symmetric monoidal categories
\cite[Example~2.1.2.21]{HA}.

\begin{definition}\label{def:stree}
For $m \ge 3$, set $[m] = \{1, \dots, m\}$. Any rooted tree $T \in
\Tree(\underline{k})$ for $k \ge 2$ is equivalently an unrooted
$[k+1]$-labeled stable tree with $L_{\mathrm{ext}}(T) = [k+1]$ by
identifying the root $r_T$ with $k + 1$, so $\operatorname{val}(v) =
|H_T(v)| \ge 3$ for all $v \in V(T)$.
\begin{enumerate}
    \item Given an $[m]$-labeled stable tree $T$ and a subset $K
	  \subseteq [m] = L_{\mathrm{ext}}(T)$ with $|K| \ge 3$, let
	  $H_T^K(v) \subseteq H_T(v)$ denote the subset of half-edges
	  $h$ at $v$ for which the connected component of $T \setminus
	  \{v\}$ in direction $h$ meets $K$. The \emph{stabilization}
	  $\mathrm{st}_K(T)$ of $T$ with respect to $K$ is defined by
    \[
        V\bigl(\mathrm{st}_K(T)\bigr) = \bigl\{v \in V(T) \;\big|\; |H_T^K(v)| \ge 3\bigr\},
        \qquad
        H\bigl(\mathrm{st}_K(T)\bigr) = \bigsqcup_{v \in V(\mathrm{st}_K(T))} H_T^K(v) \subseteq H(T),
    \]
    with incidence map $\partial_{\mathrm{st}_K(T)}(h) = v$ for $h \in H_T^K(v)$, and involution $\iota_{\mathrm{st}_K(T)}$ pairing $h \in H_T^K(u)$ with $h' \in H_T^K(w)$ whenever the unique simple path in $T$ between $u$ and $w$ starts with $h$, ends with $h'$, and traverses only vertices $z$ with $|H_T^K(z)| = 2$, while fixing $h$ whenever that branch meets no other vertex of $V(\mathrm{st}_K(T))$, in which case it contains a unique external flag $x_h \in K$ giving a bijection $K \to L_{\mathrm{ext}}(\mathrm{st}_K(T))$.
    \item Let $\mathbf{STree}$ be the small symmetric monoidal category
	  whose objects are finite tuples of colors $(\underline{k}_1,
	  \dots, \underline{k}_r)$ with $r \ge 0$ and $k_a \ge 2$, with
	  monoidal product given by tuple concatenation and unit the
	  empty tuple $()$. A morphism $(\underline{k}_1, \dots,
	  \underline{k}_r) \to (\underline{\ell}_1, \dots,
	  \underline{\ell}_s)$ consists of pairwise disjoint nonempty
	  active subsets $S_1, \dots, S_s \subseteq \{1, \dots, r\}$
	  and, for each $1 \le b \le s$, an isomorphism class of triples
	  $\bigl(T_b, \alpha_b, \{\iota_{b,a}\}_{a \in S_b}\bigr)$,
	  where $T_b$ is an $[\ell_b + 1]$-labeled stable tree,
	  $\alpha_b \colon S_b \to V(T_b)$ is a bijection, and
	  $\iota_{b,a} \colon H_{T_b}(\alpha_b(a)) \hookrightarrow [k_a
	  + 1]$ is an injection of flag sets. Given such a morphism $g$
	  and a single-target morphism $f = (S', T', \{\iota'_b\}_{b \in
	  S'}) \colon (\underline{\ell}_1, \dots, \underline{\ell}_s)
	  \to \underline{m}$, set $K_b = \mathrm{im}(\iota'_b) \subseteq
	  [\ell_b + 1] = L_{\mathrm{ext}}(T_b)$ for each $b \in
	  S'$. Substituting $\mathrm{st}_{K_b}(T_b)$ into $\alpha'(b)
	  \in V(T')$ along the induced bijection $H_{T'}(\alpha'(b)) \to
	  K_b \to L_{\mathrm{ext}}(\mathrm{st}_{K_b}(T_b))$ produces an
	  $[m+1]$-labeled stable tree $T''$ with vertex set $S'' =
	  \bigsqcup_{b \in S'} \alpha_b^{-1}(V(\mathrm{st}_{K_b}(T_b)))
	  \subseteq \{1, \dots, r\}$ and restricted flag injections
	  $H_{T''}(v) = H_{T_b}^{K_b}(v) \hookrightarrow H_{T_b}(v)
	  \xhookrightarrow{\iota_{b,a}} [k_a + 1]$; multi-target
	  composition is defined componentwise. Passing to the operadic
	  nerve defines the symmetric monoidal $\infty$-category
	  $\mathbf{STree}^\otimes = \mathrm{N}^\otimes(\mathbf{STree})
	  \to \mathrm{N}(\Fin)$.
\end{enumerate}
\end{definition}

\begin{lemma}\label{lem:stree-props}
\begin{enumerate}
    \item Composition in $\mathbf{STree}$ is strictly associative and
	  unital with terminal monoidal unit $()$. Extending each
	  $\beta_a \colon \underline{k}_a \to \mathrm{in}(\alpha(a))$ by
	  $k_a + 1 \mapsto \mathrm{out}(\alpha(a))$ and taking inverses
	  defines a faithful, wide symmetric monoidal inclusion
	  $\iota_{\mathrm{st}} \colon \Env(\Tree^\otimes)
	  \hookrightarrow \mathbf{STree}^\otimes$. Its image consists of
	  the morphisms whose active subsets partition $\{1, \dots, r\}$
	  and whose flag maps $\iota_{b,a}$ are root-preserving
	  bijections.
    \item Each subset $I \subseteq [n]$ with $|I| \ge 3$, ordered as
	  $i_1 < \dots < i_{|I|}$, defines a $1$-vertex \emph{forgetful
	  morphism} $\mathrm{st}_I \colon \underline{n-1} \to
	  \underline{|I|-1}$ in $\mathbf{STree}$ via $T = \tau_{|I|}$
	  and the inclusion $\iota_I \colon [|I|] \hookrightarrow [n]$
	  with image $I$, satisfying $\mathrm{st}_J \circ \mathrm{st}_I
	  = \mathrm{st}_J$ for $J \subseteq I \subseteq [n]$. Grafting
	  $\tau_3$ at $i \in [n]$ defines the morphism
	  $\sigma_i^{\mathrm{tr}} \colon (\underline{n-1},
	  \underline{2}) \to \underline{n}$ attaching $[3] = \{i, n+1,
	  \mathrm{node}\}$ at flag $i$, which satisfies
	  $\mathrm{st}_{[n]} \circ \sigma_i^{\mathrm{tr}} =
	  \mathrm{pr}_1 \colon (\underline{n-1}, \underline{2}) \to
	  \underline{n-1}$. Writing $\iota_T^{\mathrm{tr}} =
	  \iota_{\mathrm{st}}(T) \colon (\underline{|v|})_{v \in V(T)}
	  \to \underline{n-1}$ for the stratum morphism of $T \in
	  \Tree(n)$, composition in $\mathbf{STree}$ satisfies
    \[
        \mathrm{st}_I \circ \iota_T^{\mathrm{tr}} = \iota_{\mathrm{st}_I(T)}^{\mathrm{tr}} \circ \Bigl(\prod_{v \in V(\mathrm{st}_I(T))} \mathrm{st}_{H_T^I(v)}\Bigr) \circ \mathrm{pr}_{V(\mathrm{st}_I(T))}.
    \]
\end{enumerate}
\end{lemma}
\begin{proof}
For~(1), given two composable steps of substitutions and flag
selections, forming the unpruned composite tree $\widehat{T}$ prior to
deleting flags demonstrates that for any vertex $v$ inside $T_b$, a
branch at $v$ in $\widehat{T}$ meets the final retained flag set $C$ if
and only if its exit flag in $T_b$ belongs to $K_b$, thus
$H_{\widehat{T}}^C(v) = H_{T_b}^{K_b}(v)$ as subsets of $H_{T_b}(v)$;
hence, both parenthesizations compute $\mathrm{st}_C(\widehat{T})$ with
identical restricted injections. When all $\iota_{b,a}$ and $\iota'_b$
are root-preserving bijections, $K_b = L_{\mathrm{ext}}(T_b)$ and
$\mathrm{st}_{K_b}(T_b) = T_b$ recover vertex substitution in
$\Env(\Tree)$. For~(2), in $\mathrm{st}_{[n]} \circ
\sigma_i^{\mathrm{tr}}$, the $\underline{n-1}$-vertex retains all $n$
branches meeting $[n]$ since flag $i$ lies across the internal edge,
whereas the $\underline{2}$-vertex retains only $\{i\}$ and the internal
edge, dropping out and leaving $\mathrm{pr}_1$. Composing
$\iota_T^{\mathrm{tr}}$ with the $1$-vertex morphism $\mathrm{st}_I$ in
Definition~\ref{def:stree}(2) substitutes $\mathrm{st}_I(T)$ into
$\tau_{|I|}$, drops vertices outside $V(\mathrm{st}_I(T))$, and
restricts each remaining vertex flag bijection to $H_T^I(v)
\hookrightarrow H_T(v)$, thereby giving the stated factorization.
\end{proof}

\begin{remark}\label{rem:dendroidal-feynman}
The colored operad $\mathbf{Tree}$ presents the operad for reduced
symmetric operads. In the language of Borisov--Manin
\cite[Section~1]{BM08} and Kaufmann--Ward \cite[Section~1.5]{KW17},
$\Env(\Tree)$ is the underlying symmetric monoidal category of the
Feynman category $\mathfrak{O}$ for symmetric operads, while
$\mathbf{STree}$ incorporates the cyclic $\mathfrak{S}_{k+1}$-symmetries
of Getzler--Kapranov \cite[Section~2]{GK95} and the forgetful tail
contractions corresponding to Moerdijk--Weiss's closed dendroidal
category $\overline{\Omega}$ \cite[Section~3]{MW07},
\cite[Chapter~3]{HM22}. The category $\Tree(n)$ embeds into the
dendroidal category $\Omega$, where internal edge contractions reverse
inner face maps $\partial_e$, and the equivalence between Lurie's
$\infty$-operads and dendroidal Segal spaces \cite[Theorem~1.1]{CHH18}
ensures that the constructions of Section~\ref{sec:abstract} are
model-independent. Replacing $\mathbf{Tree}$ with its non-symmetric
planar variant $\mathbf{Tree}^{\mathrm{pl}}$, where each
$\mathrm{in}(v)$ carries a linear ordering, recovers the planar tree
combinatorics of Gangl--Goncharov--Levin \cite[Section~3]{GGL09} and the
$A_\infty$-associahedral hierarchy.
\end{remark}

\section{The construction of the Arnold spectrum}\label{sec:abstract}

This section defines the Arnold spectrum attached to an $\infty$-operad
map $F \colon \Tree^\otimes \to \CC^\otimes$ and proves
Theorem~\ref{thm:main-bar}. Section~\ref{subsec:abstract-def} defines
$\ARN^{\CC}(n)$ in Construction~\ref{const:arnold-spectrum} as the
suspended cofiber of the boundary colimit morphism $\alpha_n \colon
\colim_{T \in \Tree^\circ(n)} F_n(T) \to
F_n(\tau_n)$. Section~\ref{subsec:bar-equiv} establishes an
$\mathfrak{S}_{n-1}$-equivariant equivalence $\ARN^{\CC}(n) \to
\Barc(E)(n-1)$ and constructs the internal-edge filtration in
Theorem~\ref{thm:bar-equiv}. Section~\ref{subsec:koszul-atomic} deduces
the induced cooperad structure, the specialization to $E = \mathrm{Com}$
in $\mathrm{Sp}$, and low-arity generation in
Proposition~\ref{prop:koszul-atomic}.

\subsection{Goodwillie derivatives and the relative tree colimit}\label{subsec:abstract-def}
By Ching's theorem \cite[Theorem~1.1]{Chi05}, the operadic bar
construction $\Barc(\mathrm{Com})$ of the commutative operad in spectra
forms a cooperad indexed by rooted trees, whose Spanier--Whitehead dual
is equivalent to the operad of Goodwillie derivatives $\partial_*
\mathrm{Id}$ of the identity functor on pointed spaces, thus giving the
spectral shifted Lie operad.

By Lemma~\ref{lem:tree-poset}(3), the corolla $\tau_n$ is terminal in
$\Tree(n)$; hence, the colimit of $F_n$ over all of $\Tree(n)$ collapses
to $F_n(\tau_n) \simeq E(n-1)$. We therefore form the relative colimit
along the punctured subcategory $\Tree^\circ(n) = \Tree(n) \setminus
\{\tau_n\}$.

\begin{construction}\label{const:arnold-spectrum}
Let $\CC^\otimes$ be an admissible $\infty$-category as in
Definition~\ref{def:ambient}, and let $F \colon \Tree^\otimes \to
\CC^\otimes$ be a map of $\infty$-operads with underlying reduced
$\infty$-operad $E = \{E(k)\}_{k \ge 2}$, where $E(k) = F(\underline{k})
\in \CC$. For each $n \ge 3$, let $F_n \colon \mathrm{N}(\Tree(n)) \to
\CC$, $T \mapsto \bigotimes_{v \in V(T)} E(|v|)$, be the covariant
edge-contraction diagram of
Proposition~\ref{prop:tree-envelope}(2). Since $\tau_n$ is terminal in
$\Tree(n)$, restriction to $\Tree^\circ(n) = \Tree(n) \setminus
\{\tau_n\}$ induces a morphism
\[
    \alpha_n \colon \colim_{T \in \Tree^\circ(n)} F_n(T) \longrightarrow F_n(\tau_n) \simeq E(n-1).
\]
The \emph{Arnold spectrum} in degree $n$, also written $\ARN^{\Tree}(F; n)$ when emphasizing $F$, is the suspended cofiber
\[
    \ARN^{\CC}(n) = \Sigma\,\operatorname{cofib}(\alpha_n)
    = \Sigma\,\operatorname{cofib}\!\Bigl(\colim_{T \in \Tree^\circ(n)} F_n(T) \longrightarrow F_n(\tau_n)\Bigr).
\]
Equivalently, forming the pushout category $\Tree_+(n) = \Tree(n)
\sqcup_{\Tree^\circ(n)} (\Tree^\circ(n))^\triangleright$ by adjoining a
cone vertex $*$ receiving maps from $\Tree^\circ(n)$, and extending
$F_n$ to $\widetilde{F}_n \colon \mathrm{N}(\Tree_+(n)) \to \CC$ by
setting $\widetilde{F}_n(*) = 0$, one has $\ARN^{\CC}(n) \simeq \Sigma
\colim_{T \in \Tree_+(n)} \widetilde{F}_n(T)$.
\end{construction}

In low degrees, this formula takes the following form:
\begin{itemize}
    \item For $n = 3$, the subcategory $\Tree^\circ(3)$ is empty, so $\ARN^{\CC}(3) \simeq \Sigma F_3(\tau_3) \simeq \Sigma E(2)$.
    \item For $n = 4$, the subcategory $\Tree^\circ(4)$ is the discrete category of the three binary trees $T_{12}, T_{13}, T_{23}$ corresponding to $\{0,1,\infty\} \subset \Mbar_{0,4}$, so
    \[
        \ARN^{\CC}(4) \;\simeq\; \Sigma\,\operatorname{cofib}\!\Bigl(E(2)^{\otimes 2} \oplus E(2)^{\otimes 2} \oplus E(2)^{\otimes 2} \longrightarrow E(3)\Bigr),
    \]
    where the map is induced by the three binary operadic compositions $\gamma_{T_{ab}}$.
\end{itemize}

\subsection{The operadic bar equivalence and the internal-edge filtration}\label{subsec:bar-equiv}
Let $|K| \in \mathcal{S}$ denote the geometric realization of a small
$\infty$-category $K$, and write $|K|^\diamond =
\operatorname{cofib}(|K|_+ \to S^0) \in \mathcal{S}_*$ for its unreduced
suspension, with $\emptyset^\diamond = S^0$.

\begin{lemma}\label{lem:minimal-attach}
Let $P$ be a finite poset, let $P_0 \subset P$ be an upward-closed
subset, and suppose $x \in P \setminus P_0$ is a minimal element such
that $P = P_0 \cup \{x\}$. Set $K = P_{> x} = \{y \in P_0 \mid x <
y\}$. For any diagram $X \colon \mathrm{N}(P) \to \CC$ in a presentable
stable $\infty$-category $\CC$, there is a pushout square
\[
    \xymatrix{
        X(x) \otimes \Sigma^\infty_+ |K| \ar[r] \ar[d] & \colim_{P_0} X \ar[d] \\
        X(x) \ar[r] & \colim_{P} X
    }
\]
and, hence, an equivalence
\[
    X(x) \otimes \Sigma^\infty\bigl(|K|^\diamond\bigr)
    \longrightarrow
    \operatorname{cofib}\!\Bigl(\colim_{P_0} X \longrightarrow \colim_{P} X\Bigr).
\]
\end{lemma}
\begin{proof}
Since $x$ is minimal and $P_{> x} = K \subset P_0$, any chain in $P$
containing $x$ begins at $x$ with all remaining vertices in $K$. Hence,
the nerve decomposes as a pushout of simplicial sets $\mathrm{N}(P) =
\mathrm{N}(P_0) \sqcup_{\mathrm{N}(K)} \mathrm{N}(K^\triangleleft)$,
where $K^\triangleleft = K \cup \{x\}$ is the left cone with initial
vertex $x$. Applying \cite[Proposition~4.4.2.2]{HT} to this pushout
along monomorphisms gives a pushout square
\[
    \colim_{P} X \;\simeq\; \colim_{P_0} X \sqcup_{\colim_{K} X} \colim_{K^\triangleleft} X.
\]
The left cone $\mathrm{N}(K^\triangleleft) = \Delta^0 \star
\mathrm{N}(K)$ is weakly equivalent in the Joyal model structure to $(\Delta^1 \times
\mathrm{N}(K)) \sqcup_{\{0\} \times \mathrm{N}(K)} \{x\}$
\cite[Proposition~4.2.1.2]{HT}; since $\{1\} \times \mathrm{N}(K)
\hookrightarrow \Delta^1 \times \mathrm{N}(K)$ is cofinal, applying
\cite[Proposition~4.4.2.2]{HT} again induces a pushout square
\[
    \colim_{K^\triangleleft} X \;\simeq\; X(x) \sqcup_{\,X(x) \otimes \Sigma^\infty_+ |K|} \colim_{K} X,
\]
where the left vertical map $X(x) \otimes \Sigma^\infty_+ |K| \to X(x)$
is induced by $|K| \to \mathrm{pt}$. Pasting these two pushout squares
gives the stated square, and taking vertical cofibers gives the
equivalence $X(x) \otimes \Sigma^\infty(|K|^\diamond) \to
\operatorname{cofib}(\colim_{P_0} X \to \colim_P X)$.
\end{proof}

For a reduced $\infty$-operad $E$ in $\CC^\otimes$, let $\Barc(E)$
denote its operadic bar construction in the sense of Ching
\cite[Definition~4.1]{Chi05} and Lurie \cite[Section~5.2]{HA}.

\begin{theorem}\label{thm:bar-equiv}
Let $\CC^\otimes$ be an admissible $\infty$-category and let $F \colon
\Tree^\otimes \to \CC^\otimes$ be a map of $\infty$-operads with
underlying reduced $\infty$-operad $E = \{E(k)\}_{k \ge 2}$. For each $n
\ge 3$:
\begin{enumerate}
    \item Let $W_n \colon \mathrm{N}(\Tree(n))^{\mathrm{op}} \to
	  \mathrm{Sp}$ be the contravariant weight functor supported on
	  the terminal corolla $\tau_n$, with $W_n(\tau_n) \simeq
	  \Sigma\mathbb{S}$ and $W_n(T) \simeq 0$ for all $T \in
	  \Tree^\circ(n)$. There are $\mathfrak{S}_{n-1}$-equivariant
	  equivalences
    \[
        \ARN^{\CC}(n) \longrightarrow W_n \otimes_{\mathrm{N}(\Tree(n))} F_n \longrightarrow \Barc(E)(n-1),
    \]
    identifying $\ARN^{\CC}(n)$ with the arity-$(n-1)$ component of $\Barc(E)$.
    \item Filtering $\Tree^\circ(n)$ by the upward-closed subposets
	  $\Tree^\circ_{\le p}(n) = \{T \in \Tree^\circ(n) \mid 1 \le
	  |E_{\mathrm{int}}(T)| \le p\}$ for $0 \le p \le n - 3$, with
	  $\Tree^\circ_{\le 0}(n) = \emptyset$, induces a finite
	  filtration
    \[
        \mathrm{Fil}_0 \ARN^{\CC}(n) \longrightarrow \mathrm{Fil}_1 \ARN^{\CC}(n) \longrightarrow \dots \longrightarrow \mathrm{Fil}_{n-3} \ARN^{\CC}(n) = \ARN^{\CC}(n)
    \]
    whose $p$-th associated graded piece for $0 \le p \le n - 3$ is given by
    \[
        \operatorname{gr}_p \ARN^{\CC}(n) \;\simeq\; \bigoplus_{\substack{T \in \Tree(n) \\ |E_{\mathrm{int}}(T)| = p}} \Sigma^{p+1} \bigotimes_{v \in V(T)} E(|v|),
    \]
    where $\Sigma^{p+1}$ carries the orientation twist of $E_{\mathrm{int}}(T)$.
\end{enumerate}
\end{theorem}
\begin{proof}
For~(1), let $i \colon \mathrm{N}(\Tree^\circ(n))^{\mathrm{op}}
\hookrightarrow \mathrm{N}(\Tree(n))^{\mathrm{op}}$ denote the
inclusion. Since $\tau_n$ is initial in $\Tree(n)^{\mathrm{op}}$, the
slice $i_{/\tau_n}$ is empty, while $i$ is fully faithful on
$\Tree^\circ(n)^{\mathrm{op}}$. Hence, the left Kan extension $i_!
\underline{\mathbb{S}} \colon \mathrm{N}(\Tree(n))^{\mathrm{op}} \to
\mathrm{Sp}$ of the constant functor $\underline{\mathbb{S}}$ takes
value $\mathbb{S}$ on each $T \in \Tree^\circ(n)$ and $0$ on $\tau_n$,
resulting in a cofiber sequence $i_! \underline{\mathbb{S}} \to
\underline{\mathbb{S}} \to \Sigma^{-1} W_n$ in
$\mathrm{Fun}(\mathrm{N}(\Tree(n))^{\mathrm{op}},
\mathrm{Sp})$. Applying the coend $-\otimes_{\mathrm{N}(\Tree(n))} F_n$,
which preserves colimits in the first variable, gives a cofiber sequence
in $\CC$:
\[
    (i_! \underline{\mathbb{S}}) \otimes_{\mathrm{N}(\Tree(n))} F_n
    \longrightarrow
    \underline{\mathbb{S}} \otimes_{\mathrm{N}(\Tree(n))} F_n
    \longrightarrow
    \Sigma^{-1} W_n \otimes_{\mathrm{N}(\Tree(n))} F_n.
\]
By adjunction for left Kan extensions, the first term identifies with
\[
    (i_! \underline{\mathbb{S}}) \otimes_{\mathrm{N}(\Tree(n))} F_n
    \;\simeq\;
    \underline{\mathbb{S}} \otimes_{\mathrm{N}(\Tree^\circ(n))} (i^* F_n)
    \;\simeq\;
    \colim_{T \in \Tree^\circ(n)} F_n(T).
\]
Since $\tau_n$ is terminal in $\Tree(n)$, the middle term simplifies to
$\colim_{T \in \Tree(n)} F_n(T) \simeq F_n(\tau_n)$. Suspending the
cofiber sequence gives $\ARN^{\CC}(n) \simeq W_n
\otimes_{\mathrm{N}(\Tree(n))} F_n$.

To identify this coend with $\Barc(E)(n-1)$ in an admissible
$\infty$-category $\CC^\otimes$, consider the monoidal $\infty$-category
$\mathrm{SymSeq}(\CC)$ of symmetric sequences in $\CC$ under the
composition product $\circ$. Since $E$ is reduced with $E(0) = 0$ and
$E(1) = \mathbf{1}_{\CC}$, its operadic bar construction is the
geometric realization $\Barc(E) = |\mathrm{Bar}_\bullet(\mathbf{1}, E,
\mathbf{1})|$ of the two-sided simplicial bar resolution with respect to
the augmentation $E \to \mathbf{1}$ \cite[Sections~4.2 and~5.2]{HA}. In
simplicial degree $q \ge 0$, the arity-$(n-1)$ term
$\mathrm{Bar}_q(\mathbf{1}, E, \mathbf{1})(n-1) = E^{\circ q}(n-1)$
decomposes as the coproduct over $q$-leveled $n$-pointed rooted trees,
allowing unary vertices carrying $E(1) = \mathbf{1}_{\CC}$ in
$\bigotimes_{v} E(|v|)$. Grouping $q$-leveled trees by their underlying
reduced tree $T \in \Tree(n)$ obtained by contracting unary vertices
expresses $\mathrm{Bar}_\bullet(\mathbf{1}, E, \mathbf{1})(n-1)$ as the
levelwise coend $\int^{T \in \Tree(n)} \Sigma^\infty
\overline{\mathrm{Lvl}}_\bullet(T) \otimes F_n(T)$ using the
$\mathrm{Sp}$-tensoring of $\CC$, where $\overline{\mathrm{Lvl}}_q(T)$
is the pointed set of non-decreasing levelings $V(T) \to
\{0,1,\dots,q+1\}$ modulo maps sending any vertex to $\{0,q+1\}$. Since
$\otimes$ preserves small colimits in each variable, passing to
geometric realization commutes with the coend and gives $\Barc(E)(n-1)
\simeq \bigl(\Sigma^\infty |\overline{\mathrm{Lvl}}_\bullet(-)|\bigr)
\otimes_{\mathrm{N}(\Tree(n))} F_n$. By Ching
\cite[Sections~4.1--4.2]{Chi05}, $|\overline{\mathrm{Lvl}}_\bullet(T)|$
is homeomorphic to the pointed space $\bar{w}(T)$ of equal-length metric
trees modulo outer-boundary collapse: on $\tau_n$ we have
$\bar{w}(\tau_n) \cong [0,1]/\{0,1\} \cong S^1$, while for each $T \in
\Tree^\circ(n)$, the polytope $w(T)$ collapses a contractible outer face
to the basepoint, so $\bar{w}(T) \simeq *$. Thus, $\Sigma^\infty
|\overline{\mathrm{Lvl}}_\bullet(-)| \simeq \Sigma^\infty \bar{w} \simeq
W_n$ in $\mathrm{Fun}(\mathrm{N}(\Tree(n))^{\mathrm{op}}, \mathrm{Sp})$,
giving $\Barc(E)(n-1) \simeq W_n \otimes_{\mathrm{N}(\Tree(n))} F_n
\simeq \ARN^{\CC}(n)$.

For~(2), define the filtration stages for $0 \le p \le n - 3$ by
\[
    \mathrm{Fil}_p \ARN^{\CC}(n) = \Sigma\,\operatorname{cofib}\!\Bigl(\colim_{T \in \Tree^\circ_{\le p}(n)} F_n(T) \longrightarrow F_n(\tau_n)\Bigr).
\]
For $p = 0$, we have $\Tree^\circ_{\le 0}(n) = \emptyset$, so
$\operatorname{gr}_0 \ARN^{\CC}(n) = \mathrm{Fil}_0 \ARN^{\CC}(n) \simeq
\Sigma F_n(\tau_n) \simeq \Sigma E(n-1)$. For $1 \le p \le n - 3$, the
complement $\Tree^\circ_{\le p}(n) \setminus \Tree^\circ_{\le p-1}(n)$
is the antichain of trees $T$ with $|E_{\mathrm{int}}(T)| = p$, all of
which are minimal in $\Tree^\circ_{\le p}(n)$. For each such $T$,
Lemma~\ref{lem:tree-poset}(2)--(3) identifies $K_T = \Tree^\circ_{\le
p}(n)_{> T} = \Tree^\circ(n)_{> T}$ with the poset of nonempty proper
subsets of $E_{\mathrm{int}}(T)$ ordered by reverse inclusion. Its
geometric realization $|K_T|$ is homeomorphic to the barycentric
subdivision of $\partial \Delta^{p-1} \cong S^{p-2}$, empty for $p = 1$;
hence, $|K_T|^\diamond \simeq S^{p-1}$ twisted by the orientation of
$E_{\mathrm{int}}(T)$. Applying Lemma~\ref{lem:minimal-attach} to the
minimal antichain at level $p$ gives
\[
    \operatorname{cofib}\!\Bigl(\colim_{\Tree^\circ_{\le p-1}(n)} F_n \longrightarrow \colim_{\Tree^\circ_{\le p}(n)} F_n\Bigr)
    \;\simeq\;
    \bigoplus_{\substack{T \in \Tree(n) \\ |E_{\mathrm{int}}(T)| = p}} \Sigma^{p-1} F_n(T).
\]
By the octahedral axiom in $\CC$, the cofiber of $\mathrm{Fil}_{p-1}
\ARN^{\CC}(n) \to \mathrm{Fil}_p \ARN^{\CC}(n)$ is the double suspension
of this boundary cofiber, one suspension from the cofiber sequence
defining $\operatorname{cofib}(\alpha_n)$ and one from the outer
$\Sigma$, giving
\[
    \operatorname{gr}_p \ARN^{\CC}(n)
    \;\simeq\;
    \Sigma^2 \bigoplus_{\substack{T \in \Tree(n) \\ |E_{\mathrm{int}}(T)| = p}} \Sigma^{p-1} F_n(T)
    \;\simeq\;
    \bigoplus_{\substack{T \in \Tree(n) \\ |E_{\mathrm{int}}(T)| = p}} \Sigma^{p+1} \bigotimes_{v \in V(T)} E(|v|). \qedhere
\]
\end{proof}

\subsection{Koszul duality, Goodwillie specialization, and low-arity generation}\label{subsec:koszul-atomic}
Recall that Ching \cite[Theorem~1.1]{Chi05} identifies the
Spanier--Whitehead dual of $\Barc(\mathrm{Com})(n-1)$ in $\mathrm{Sp}$
with the $(n-1)$-st Goodwillie derivative $\partial_{n-1}\mathrm{Id}$ of
the identity functor on pointed spaces. Since operadic Koszul duality
between $\mathrm{Com}$ and $\mathrm{Lie}$ \cite[Section~2.1]{GK94},
\cite[Section~8]{Chi05} dualizes tree-splitting cooperadic operations to
the commutative shuffle product.

\begin{proposition}\label{prop:koszul-atomic}
Let $\CC^\otimes$ be an admissible $\infty$-category and let $F \colon
\Tree^\otimes \to \CC^\otimes$ be an $\infty$-operad map with underlying
reduced $\infty$-operad $E = \{E(k)\}_{k \ge 2}$.
\begin{enumerate}
    \item The sequence $\{\ARN^{\CC}(n)\}_{n \ge 3}$ inherits the
	  cooperad structure of $\Barc(E)$, whose cooperadic
	  decompositions split trees along internal edges. When $\CC =
	  \mathrm{Sp}$ and $E = \mathrm{Com}$ with $E(k) = \mathbb{S}$
	  and identity contraction maps, one has
    \[
        \ARN^{\mathrm{Sp}}(n) \;\simeq\; \Sigma \widetilde{\Sigma}^\infty\bigl(|\Tree^\circ(n)|^\diamond\bigr) \;\simeq\; \Barc(\mathrm{Com})(n-1) \;\simeq\; \Sigma^{n-2}\mathbb{S}^{\oplus (n-2)!},
    \]
    whose Spanier--Whitehead dual is $\partial_{n-1}\mathrm{Id}$, and
	  Koszul duality between $\mathrm{Com}$ and $\mathrm{Lie}$
	  identifies the dual of the tree-splitting cooperad structure
	  with the commutative shuffle product.
    \item For each $n \ge 4$, each tree $T \in \Tree^\circ(n)$ has
	  vertex arities bounded by $|v| \le n - 2$, so $\colim_{T \in
	  \Tree^\circ(n)} F_n(T)$ depends only on $\{E(k)\}_{2 \le k \le
	  n-2}$. If $E(2) \simeq \mathbf{1}_{\CC}$, then each binary
	  tree $T \in \Tree(n)$ with $|E_{\mathrm{int}}(T)| = n - 3$
	  evaluates to $F_n(T) \simeq \mathbf{1}_{\CC}$, and each tree
	  $T \in \Tree(n)$ with $|E_{\mathrm{int}}(T)| = n - 4$
	  evaluates to $E(3) = F(\underline{3})$. Hence, whenever $E$ is
	  operadically generated in arities at most $3$, the objects
	  $\ARN^{\CC}(n)$ are generated under colimits by tensor powers
	  of $E(3)$ glued along $4$-point contractions.
\end{enumerate}
\end{proposition}
\begin{proof}
For~(1), the bar construction $\Barc(E)$ carries a cooperad structure
dualizing the operadic compositions of $E$ \cite[Section~4.3]{Chi05},
\cite[Section~5.2]{HA}. When $\CC = \mathrm{Sp}$ and $E = \mathrm{Com}$,
the diagram $F_n$ is constant with value $\mathbb{S}$, so $\colim_{T \in
\Tree^\circ(n)} F_n(T) \simeq \Sigma^\infty_+ |\Tree^\circ(n)|$ and
$\alpha_n$ is the collapse map to $\mathbb{S}$, whose cofiber is
$\widetilde{\Sigma}^\infty(|\Tree^\circ(n)|^\diamond)$. By
\cite[Section~8]{Chi05}, $|\Tree^\circ(n)|$ is homotopy equivalent to
the order complex of the proper partition poset $\Pi_{n-1}$, which has
the homotopy type of a wedge of $(n-2)!$ spheres of dimension $n - 4$,
empty for $n = 3$; hence, $|\Tree^\circ(n)|^\diamond \simeq
\bigvee^{(n-2)!} S^{n-3}$ and $\ARN^{\mathrm{Sp}}(n) \simeq
\Sigma^{n-2}\mathbb{S}^{\oplus (n-2)!}$, of rank $(n-2)! = \dim
H^{n-3}(\Mopen_{0,n})$ by Proposition~\ref{prop:arnold-M0n}. Taking
Spanier--Whitehead duals recovers $\partial_{n-1}\mathrm{Id}$ by
\cite[Theorem~1.1]{Chi05}, and Koszul duality between $\mathrm{Com}$ and
$\mathrm{Lie}$ \cite[Section~2.1]{GK94}, \cite[Section~8]{Chi05}
converts the Lie cooperadic splittings into the dual commutative
product.

For~(2), if $T \in \Tree^\circ(n)$ has at least one internal edge, then
$|V(T)| \ge 2$ and $|v| \ge 2$ for each $v \in V(T)$; since $\sum_{v \in
V(T)} (|v| - 1) = n - 2$, each vertex satisfies $|v| - 1 \le n - 3$, so
$|v| \le n - 2$. When $E(2) \simeq \mathbf{1}_{\CC}$, vertices of arity
$2$ drop out of $F_n(T) \simeq \bigotimes_{v \in V(T)} E(|v|)$. A tree
with $|E_{\mathrm{int}}(T)| = n - 3$ has $|v| = 2$ at each vertex,
giving $F_n(T) \simeq \mathbf{1}_{\CC}$; a tree with
$|E_{\mathrm{int}}(T)| = n - 4$ satisfies $\sum_{v \in V(T)} (|v| - 2) =
1$, so it has a unique vertex of arity $3$ and all other vertices of
arity $2$, giving $F_n(T) \simeq E(3)$. The final assertion follows by
induction on $n$ via Theorem~\ref{thm:bar-equiv}(2). Together with
Theorem~\ref{thm:bar-equiv}(1), this proves Theorem~\ref{thm:main-bar}.
\end{proof}

\begin{remark}\label{rem:covariant-vs-contravariant}
Examples of operads generated in arities at most $3$ in
Proposition~\ref{prop:koszul-atomic}(2) include $\mathrm{Com}$ and the
real-locus homology operad $\{H_*(\Mbar_{0,k+1}(\mathbb{R});
\mathbb{Q})\}_{k \ge 2}$, which forms the $2$-Gerstenhaber operad
generated in arities $2$ and $3$ \cite[Section~2]{EHKR10}. By contrast,
the moduli operads $F_{\mathrm{base}}$ and $F_{\mathrm{cot}}$ of
Section~\ref{sec:cotangent} realize the hypercommutative operad
$\{H_*(\Mbar_{0,k+1}(\mathbb{C}))\}_{k \ge 2}$ \cite[Section~3]{KM94},
\cite[Section~3]{Get95}, whose covariant boundary pushforwards have
positive codimension and whose determination from $n = 4$ holds
contravariantly via the forgetful morphisms $\pi_I$ in
Theorem~\ref{thm:cotangent-n4}.
\end{remark}

\section{Genus-zero moduli data in \texorpdfstring{$\infty$}{infinity}-categories}\label{sec:moduli-comparison}

This section axiomatizes genus-zero moduli data in an $\infty$-category and proves
Theorem~\ref{thm:main-excisive}. Section~\ref{subsec:moduli-datum}
introduces genus-zero moduli data $\Mfrak_{0,\bullet+1} \colon
\mathbf{STree}^\otimes \to \GG^\times$ with closed-cover squares
$\mathcal{Q}_{\mathrm{cl}}$, verifies the axioms for $\{\Mbar_{0,n}\}_{n
\ge 3}$ in $\mathrm{Sch}_{\mathbb{Z}}^{\mathrm{ft}}$ and
$\mathrm{dSch}_{\mathbb{Z}}^{\mathrm{fp}}$, and establishes the
cotangent presentation and sequential derived blow-up tower in
Proposition~\ref{prop:moduli-constructions}. Section~\ref{subsec:raw-obstruction}
defines the comparison morphism $\Psi_n^{\mathcal{E}} \colon
\ARN^{\Tree}(\mathcal{E}; n) \to \ARN^{\mathrm{mod}}(\mathcal{E}; n)$
and identifies its cofiber in
Lemma~\ref{lem:comparison-obstruction}. Section~\ref{subsec:p1-comparison}
constructs the symmetric monoidal localization $P_1^{\mathrm{exc}}$,
proves the excisive comparison equivalence in
Theorem~\ref{thm:moduli-tree-p1}, and establishes the additive
decomposition of split square-zero thickenings along boundary strata
under $P_1$ in Proposition~\ref{prop:goodwillie-cotangent-split}.

\subsection{Universal line bundle data and genus-zero moduli}\label{subsec:moduli-datum}
Let $\GG$ be an essentially small $\infty$-category admitting finite limits, finite coproducts with initial object $\emptyset_{\GG}$ and terminal object $*$, and the Zariski gluing pushouts of Definition~\ref{def:ulbd}. We assume $\GG$ is \emph{distributive}: for any $Y \in \GG$, the product functor $Y \times (-) \colon \GG \to \GG$ preserves $\emptyset_{\GG}$ and finite coproducts. Write $\GG^\times$ for the cartesian symmetric monoidal structure on $\GG$. Following \cite[Sections~2.1--2.2 and~4]{KatoMGL}, we recall universal line bundle data on $\GG$ and the associated two-factor universal projective bundle $\PP(\mathfrak{L}^2) = (\mathfrak{L}^2)^\circ / \mathbb{G}_{m,\GG} \to \mathbf{BG}_m \times \mathbf{BG}_m$ of \cite[Section~4.2]{KatoMGL}.

\begin{definition}[\cite{KatoMGL} Sections~2.1 and~4.2]\label{def:ulbd}
A \emph{universal line bundle datum with admissible class} on $\GG$ consists of a classifying object $\mathbf{BG}_m$ with basepoint $x \colon * \to \mathbf{BG}_m$, a universal line bundle $\pi \colon \mathfrak{L} \to \mathbf{BG}_m$ with zero section $z$ and punctured complement $\mathfrak{L}^\circ$ forming a principal $\mathbb{G}_{m,\GG}$-torsor for $\AAf^1_{\GG} = x^*\mathfrak{L}$ and $\mathbb{G}_{m,\GG} = x^*\mathfrak{L}^\circ$, and a class $\mathbf{S} \subset \mathrm{Mor}(\GG)$ closed under composition, finite coproducts, and homotopy pullbacks and containing equivalences, initial maps, codiagonals, $\pi$, $z$, and $\AAf^1_{\GG} \to *$ without inverting $\AAf^1_{\GG}$. Pulling back the universal projective bundle $\PP(\mathfrak{L}^2) \to \mathbf{BG}_m \times \mathbf{BG}_m$ along $(x,x)$ defines the \emph{projective line object} $\PP^1_{\GG} \simeq \AAf^1_{\GG} \amalg_{\mathbb{G}_{m,\GG}} \AAf^1_{\GG}$ equipped with three pairwise disjoint points $0, 1, \infty \colon * \to \PP^1_{\GG}$.
\end{definition}

Generalizing Voevodsky's lower cd-structure \cite[Section~2]{Voe10}, we consider a product-stable collection $\mathcal{Q}_{\mathrm{cl}}$ of commutative squares in $\GG$, called \emph{closed-cover squares}.

\begin{definition}\label{def:moduli-datum}
Let $(\GG, \mathbf{S})$ be a distributive $\infty$-category equipped with a universal line bundle datum as in Definition~\ref{def:ulbd} and a product-stable collection $\mathcal{Q}_{\mathrm{cl}}$ of closed-cover squares in $\GG$. A \emph{genus-zero moduli datum} on $(\GG, \mathbf{S}, \mathcal{Q}_{\mathrm{cl}})$ consists of a symmetric monoidal functor
\[
    \Mfrak_{0,\bullet+1} \colon \mathbf{STree}^\otimes \longrightarrow \GG^\times,
    \qquad
    \underline{k} \longmapsto \Mfrak_{0,k+1} \in \GG \quad (k \ge 2),
\]
on the category $\mathbf{STree}^\otimes$ of Definition~\ref{def:stree}, together with boundary morphisms $i_{\partial,n} \colon \partial\Mfrak_{0,n} \to \Mfrak_{0,n}$ for $n \ge 3$. By Lemma~\ref{lem:stree-props}, $\Mfrak_{0,\bullet+1}$ induces via $\iota_{\mathrm{st}}$ an $\infty$-operad map $\Mfrak_{0,\bullet+1}^{\mathrm{op}} \colon \Tree^\otimes \to \GG^\times$, forgetful morphisms $\pi_I = \Mfrak_{0,\bullet+1}(\mathrm{st}_I) \colon \Mfrak_{0,n} \to \Mfrak_{0,|I|}$ for $I \subseteq [n]$ with $|I| \ge 3$ and $\pi_{n+1} = \pi_{[n]}$, and marked sections $\sigma_i \colon \Mfrak_{0,n} \to \Mfrak_{0,n} \times \Mfrak_{0,3} \to \Mfrak_{0,n+1}$ induced by $\sigma_i^{\mathrm{tr}}$ and $\Mfrak_{0,3} \simeq *$ for $1 \le i \le n$. We require:
\begin{enumerate}
    \item The low-arity objects satisfy $\Mfrak_{0,3} \simeq *$ with $\partial\Mfrak_{0,3} \simeq \emptyset_{\GG}$ and $\Mfrak_{0,4} \simeq \PP^1_{\GG}$ with $\partial\Mfrak_{0,4} \simeq * \amalg * \amalg *$, such that the three boundary operations $* \simeq \Mfrak_{0,3} \times \Mfrak_{0,3} \to \Mfrak_{0,4}$ indexed by $\Tree^\circ(4) = \{T_{12}, T_{13}, T_{23}\}$ coincide with the three disjoint points $0, 1, \infty \colon * \to \PP^1_{\GG}$ and belong to $\mathbf{S}$.
    \item For each $n \ge 3$, each $T \in \Tree(n)$, and each $I \subseteq [n]$ with $|I| \ge 3$, the induced stratum morphism $\iota_T \colon \Dfrak_T = \prod_{v \in V(T)} \Mfrak_{0,|v|+1} \to \Mfrak_{0,n}$, each contraction transition $\iota_{\pi_e} \colon \Dfrak_T \to \Dfrak_{T/e}$, and each stabilization morphism $\pi_I$ belong to $\mathbf{S}$, and therefore so do each section $\sigma_i$ and the $4$-point product morphism $\Phi_n = (\pi_I)_{|I|=4} \colon \Mfrak_{0,n} \to (\PP^1_{\GG})^{\binom{n}{4}}$. For each $T \in \Tree^\circ(n)$, the morphism $\iota_T$ factors through $i_{\partial,n} \colon \partial\Mfrak_{0,n} \to \Mfrak_{0,n}$ via morphisms $\bar{\iota}_T \colon \Dfrak_T \to \partial\Mfrak_{0,n}$ compatible with contractions.
    \item Let $\mathcal{B}_1(n) = \{T \in \Tree^\circ(n) \mid |E_{\mathrm{int}}(T)| = 1\}$ denote the finite set of codimension-$1$ trees. For any nonempty subset $S \subseteq \mathcal{B}_1(n)$, set $\mathcal{N}_S = \bigcup_{T \in S} \mathcal{N}(T)$ and write $\Dfrak_S = \prod^{\times_{\Mfrak_{0,n}}}_{T \in S} \Dfrak_T$ for the iterated pullback in $\GG$ over $\Mfrak_{0,n}$. Then
    \[
        \Dfrak_S = \prod^{\times_{\Mfrak_{0,n}}}_{T \in S} \Dfrak_T
        \;\simeq\;
        \begin{cases}
            \Dfrak_{T_S} & \text{if } \mathcal{N}_S = \mathcal{N}(T_S) \text{ for } T_S \in \Tree^\circ(n), \\
            \emptyset_{\GG} & \text{otherwise,}
        \end{cases}
    \]
    compatibly with the contraction morphisms $\Dfrak_{T_S} \to \Dfrak_{T_{S'}}$ for $S \supseteq S'$.
    \item Enumerating $\mathcal{B}_1(n) = \{T_1, \dots, T_r\}$, the family $\{\bar{\iota}_T \colon \Dfrak_T \to \partial\Mfrak_{0,n}\}_{T \in \mathcal{B}_1(n)}$ forms a $\mathcal{Q}_{\mathrm{cl}}$-closed cover of $\partial\Mfrak_{0,n}$ over $\Mfrak_{0,n}$: there exists a filtration $\emptyset_{\GG} = Z_0 \to Z_1 \to \dots \to Z_r = \partial\Mfrak_{0,n}$ over $\Mfrak_{0,n}$ such that for each $1 \le a \le r$ and each subset $S' \subseteq \{T_{a+1}, \dots, T_r\}$, the base change along $\Dfrak_{S'} \to \Mfrak_{0,n}$, with $\Dfrak_\emptyset = \Mfrak_{0,n}$, of the pullback square
    \[
        \xymatrix{
            Z_{a-1} \times_{\Mfrak_{0,n}} \Dfrak_{T_a} \ar[r] \ar[d] & \Dfrak_{T_a} \ar[d] \\
            Z_{a-1} \ar[r] & Z_a
        }
    \]
    lies in $\mathcal{Q}_{\mathrm{cl}}$.
\end{enumerate}
If $(\GG, \mathbf{S})$ is further equipped with a subclass $\mathbf{S}_{\mathrm{reg}} \subseteq \mathbf{S}$ of regular or quasi-smooth closed immersions and an \'etale covering family $\mathcal{T}_{\text{\'et}}$, we say that $\Mfrak_{0,\bullet+1}$ is \emph{$4$-point regular} if for each $n \ge 4$, the morphism $\Phi_n \colon \Mfrak_{0,n} \to (\PP^1_{\GG})^{\binom{n}{4}}$ belongs to $\mathbf{S}_{\mathrm{reg}}$ and the morphisms $\Phi_T \colon \Mfrak_{0,n} \to (\PP^1_{\GG})^{n-3}$ indexed by $T \in \Tree(n)$ form a $\mathcal{T}_{\text{\'et}}$-covering family by \'etale charts pulling back the product boundary to $\partial\Mfrak_{0,n}$.
\end{definition}

\begin{example}\label{ex:moduli-instantiations}
Let $\GG$ be the essentially small category $\mathrm{Sch}_{\mathbb{Z}}^{\mathrm{ft}}$ or the essentially small $\infty$-category $\mathrm{dSch}_{\mathbb{Z}}^{\mathrm{fp}}$ of derived schemes of finite presentation over $\mathrm{Spec}\,\mathbb{Z}$. Let $\mathcal{Q}_{\mathrm{cl}}$ be the closure under products $Y \times (-)$ for $Y \in \GG$ of the closed-cover squares $Z_1 \times_X Z_2 \to Z_1, Z_2 \to Z$ inside smooth $\mathbb{Z}$-schemes $X \in \GG$, where $Z_1, Z_2, Z_1 \times_X Z_2, Z \hookrightarrow X$ are $\mathbb{Z}$-flat closed immersions meeting Tor-independently in $X$ with scheme-theoretic union $Z = Z_1 \cup Z_2$. Including the empty closed immersion $\emptyset \hookrightarrow X$ ensures that degenerate squares $\emptyset \to \emptyset, Z \xrightarrow{=} Z$ belong to $\mathcal{Q}_{\mathrm{cl}}$, and $\mathbb{Z}$-flatness ensures that base change along $Y \times X \to X$ preserves Tor-independence and the scheme-theoretic union for any $Y \in \GG$. By Knudsen \cite[Theorems~2.4 and~2.7]{Knu83} and Theorem~\ref{thm:cotangent-n4}(1)--(2), the schemes $\{\Mbar_{0,n}\}_{n \ge 3}$ with boundary divisor $D_n = \bigcup_{T \in \mathcal{B}_1(n)} D_T \hookrightarrow \Mbar_{0,n}$ define a $4$-point regular genus-zero moduli datum $\mathbf{STree}^\otimes \to \GG^\times$ over $\mathrm{Spec}\,\mathbb{Z}$. Locally on $\Mbar_{0,n}$, any partial union $Z_{a-1} = \bigcup_{b < a} D_{T_b}$ is cut out by a product of distinct coordinate functions $x_{i_1}\cdots x_{i_k} = 0$, while a distinct component $D_{T_a}$ is cut out by a separate coordinate $x_j = 0$, forming a $\mathbb{Z}$-flat regular sequence; hence, all fiber products in Definition~\ref{def:moduli-datum}(3)--(4) lie in $\mathcal{Q}_{\mathrm{cl}}$, are Tor-independent in $\mathrm{dSch}_{\mathbb{Z}}^{\mathrm{fp}}$, and agree with the scheme-theoretic intersections in $\mathrm{Sch}_{\mathbb{Z}}^{\mathrm{ft}}$. In the Zariski or Nisnevich sheaf $\infty$-topos, $D_n$ is not the colimit $\colim_{T \in \Tree^\circ(n)} D_T$, since closed covers are not Nisnevich covers; thus the excisive approximation comparison below applies to motivic and logarithmic theories without $\AAf^1$-invariance \cite{AI22,BPO22,KatoMGL,KatoAlmostdMGL}.
\end{example}

For $4$-point regular moduli data, we consider cotangent complex formalisms $X \mapsto \LL_X$ on $\GG$ satisfying transitivity and $\mathcal{T}_{\text{\'et}}$-descent as in \cite{KatoAlmostdMGL} and $\mathrm{dSch}_{\mathbb{Z}}^{\mathrm{fp}}$; in $\mathrm{dSch}_{\mathbb{Z}}^{\mathrm{fp}}$, we combine Keel's sequential blow-up tower \cite[Section~1]{Kee92} with derived blow-ups along regular codimension-$2$ centers \cite[Theorem~4.1.5]{KR19}.

\begin{proposition}\label{prop:moduli-constructions}
Let $\Mfrak_{0,\bullet+1} \colon \mathbf{STree}^\otimes \to \GG^\times$ be a genus-zero moduli datum on $(\GG, \mathbf{S}, \mathcal{Q}_{\mathrm{cl}})$.
\begin{enumerate}
    \item In $\GG$, the morphisms $\pi_I = \Mfrak_{0,\bullet+1}(\mathrm{st}_I)$ and $\sigma_i = \Mfrak_{0,\bullet+1}(\sigma_i^{\mathrm{tr}})$ satisfy $\pi_{n+1} \circ \sigma_i \simeq \mathrm{id}_{\Mfrak_{0,n}}$ for $1 \le i \le n$, $\pi_J \circ \pi_I \simeq \pi_J$ for $J \subseteq I$, and
    \[
        \pi_I \circ \iota_T \;\simeq\; \iota_{\mathrm{st}_I(T)} \circ \prod_{v \in V(\mathrm{st}_I(T))} \pi_{H_T^I(v)} \circ \mathrm{pr}_{V(\mathrm{st}_I(T))},
    \]
    where $\pi_{H_T^I(v)} \colon \Mfrak_{0,|v|+1} \to \Mfrak_{0,|H_T^I(v)|}$ denotes the stabilization morphism associated to $H_T^I(v) \subseteq H_T(v) \cong [|v|+1]$ under Definition~\ref{def:stree}.
    \item Suppose $\Mfrak_{0,\bullet+1}$ is $4$-point regular with respect to $(\mathbf{S}_{\mathrm{reg}}, \mathcal{T}_{\text{\'et}})$ and $\GG$ carries a cotangent complex formalism $X \mapsto \LL_X$ satisfying transitivity and $\mathcal{T}_{\text{\'et}}$-descent. Then for each $n \ge 4$, the cotangent complex $\LL_{\Mfrak_{0,n}}$ fits into a cofiber sequence
    \[
        \mathcal{N}^\vee_{\Phi_n} \longrightarrow \bigoplus_{I \in \mathcal{Q}_n} \mathbf{L}\pi_I^*\LL_{\PP^1_{\GG}} \longrightarrow \LL_{\Mfrak_{0,n}},
        \qquad
        \mathcal{N}^\vee_{\Phi_n} = \LL_{\Mfrak_{0,n}/(\PP^1_{\GG})^{\binom{n}{4}}}[-1],
    \]
    and splits $\mathcal{T}_{\text{\'et}}$-locally along the \'etale charts $\Phi_T$ as $\bigoplus_{a=1}^{n-3} \mathbf{L}\pi_{I_a}^*\LL_{\PP^1_{\GG}}$.
    \item In $\GG = \mathrm{Sch}_{\mathbb{Z}}^{\mathrm{ft}}$, or after $0$-truncation $\tau_{\le 0}$ in $\mathrm{dSch}_{\mathbb{Z}}^{\mathrm{fp}}$, the scheme $\Mbar_{0,n}$ for $n \ge 5$ is the limit $\lim_{|J|=5} p_J^{-1}(\Mbar_{0,J})$ over $(\PP^1_{\mathbb{Z}})^{\binom{n}{4}}$. In $\mathrm{dSch}_{\mathbb{Z}}^{\mathrm{fp}}$, the datum $\{\Mbar_{0,n}\}_{n \ge 3}$ is constructed inductively from $\Mbar_{0,3} = \mathrm{Spec}\,\mathbb{Z}$ and $\Mbar_{0,4} = \PP^1_{\mathbb{Z}}$ by the sequential blow-up tower using derived blow-ups along regular codimension-$2$ centers,
    \[
        \Mbar_{0,n+1} \;\simeq\; \mathrm{Bl}_{\{\mathcal{Z}_T\}_{T \in \mathcal{B}_1(n)}}^{\mathrm{seq}}\bigl(\Mbar_{0,n} \times \PP^1_{\mathbb{Z}}\bigr),
    \]
    blowing up the $|\mathcal{B}_1(n)| = 2^{n-1} - n - 1$ smooth codimension-$2$ strict transforms $\mathcal{Z}_T$ sequentially, starting at $n = 4$ with the blow-up of $\PP^1_{\mathbb{Z}} \times \PP^1_{\mathbb{Z}}$ at $(0,0)$, $(1,1)$, and $(\infty,\infty)$.
\end{enumerate}
\end{proposition}
\begin{proof}
Part~(1) follows by applying the symmetric monoidal functor $\Mfrak_{0,\bullet+1} \colon \mathbf{STree}^\otimes \to \GG^\times$, together with $\Mfrak_{0,3} \simeq *$ from Definition~\ref{def:moduli-datum}(1), to the identities of Lemma~\ref{lem:stree-props}(2). Part~(2) follows from the transitivity cofiber sequence of $\LL$ along $\Mfrak_{0,n} \xrightarrow{\Phi_n} (\PP^1_{\GG})^{\binom{n}{4}} \to *$ since the \'etale charts $\Phi_T$ form a $\mathcal{T}_{\text{\'et}}$-covering family. In~(3), Theorem~\ref{thm:cotangent-n4}(2) gives the limit in $\mathrm{Sch}_{\mathbb{Z}}^{\mathrm{ft}}$, while in $\mathrm{dSch}_{\mathbb{Z}}^{\mathrm{fp}}$ each center $\mathcal{Z}_T$ in Keel's sequential blow-up of $\Mbar_{0,n} \times \PP^1_{\mathbb{Z}}$ \cite[Section~1]{Kee92} has smooth codimension-$2$ strict transform at its blow-up stage, so the derived blow-up agrees with the ordinary blow-up at each step \cite[Theorem~4.1.5]{KR19}.
\end{proof}

In $\mathrm{dSch}_{\mathbb{Z}}^{\mathrm{fp}}$, the derived fiber product $\lim_{|J|=5} p_J^{-1}(\Mbar_{0,J})$ over $P_n$ is not transverse for $n \ge 6$, since at $n = 6$ the six codimension-$3$ preimages have virtual codimension $18 > 12 = \operatorname{codim}(\Mbar_{0,6}, P_6)$ and carry nonzero higher homotopy sheaves prior to $\tau_{\le 0}$, whereas the sequential blow-up tower of Proposition~\ref{prop:moduli-constructions}(3) has no excess Tor. The same sequential blow-up construction applies in any $(\GG, \mathbf{S})$ equipped with a derived blow-up calculus whenever each strict transform $\mathcal{Z}_T$ remains a regular codimension-$2$ center at its blow-up stage.

\subsection{Moduli and tree Arnold spectra and the boundary comparison cofiber}\label{subsec:raw-obstruction}
Fix a genus-zero moduli datum $\{\Mfrak_{0,n}\}_{n \ge 3}$ on $(\GG, \mathbf{S}, \mathcal{Q}_{\mathrm{cl}})$ and an admissible $\infty$-category $\CC^\otimes$.

\begin{definition}\label{def:moduli-tree-arnold}
Let $\mathcal{E} \colon \GG^\times \to \CC^\otimes$ be a symmetric monoidal functor. Composing with $\Mfrak_{0,\bullet+1}^{\mathrm{op}}$ defines an $\infty$-operad map $F_{\mathcal{E}} = \mathcal{E} \circ \Mfrak_{0,\bullet+1}^{\mathrm{op}} \colon \Tree^\otimes \to \CC^\otimes$ whose contraction diagram evaluates on $T \in \Tree(n)$ to $F_{\mathcal{E},n}(T) \simeq \bigotimes_{v \in V(T)} \mathcal{E}(\Mfrak_{0,|v|+1}) \simeq \mathcal{E}(\Dfrak_T)$. For each $n \ge 3$, we define:
\begin{enumerate}
    \item the \emph{tree Arnold spectrum} via Construction~\ref{const:arnold-spectrum} and Theorem~\ref{thm:bar-equiv}(1):
    \[
        \ARN^{\Tree}(\mathcal{E}; n) = \Sigma\,\operatorname{cofib}\!\Bigl(\colim_{T \in \Tree^\circ(n)} \mathcal{E}(\Dfrak_T) \xrightarrow{\ \alpha_n^{\mathcal{E}}\ } \mathcal{E}(\Mfrak_{0,n})\Bigr) \;\simeq\; \Barc(F_{\mathcal{E}})(n-1);
    \]
    \item the \emph{moduli Arnold spectrum}:
    \[
        \ARN^{\mathrm{mod}}(\mathcal{E}; n) = \Sigma\,\operatorname{cofib}\!\Bigl(\mathcal{E}(\partial\Mfrak_{0,n}) \xrightarrow{\ \mathcal{E}(i_{\partial,n})\ } \mathcal{E}(\Mfrak_{0,n})\Bigr).
    \]
\end{enumerate}
\end{definition}

\begin{lemma}\label{lem:comparison-obstruction}
For any symmetric monoidal functor $\mathcal{E} \colon \GG^\times \to \CC^\otimes$ and each $n \ge 3$, the induced morphism $\beta_n^{\mathcal{E}} \colon \colim_{T \in \Tree^\circ(n)} \mathcal{E}(\Dfrak_T) \to \mathcal{E}(\partial\Mfrak_{0,n})$ satisfies $\mathcal{E}(i_{\partial,n}) \circ \beta_n^{\mathcal{E}} \simeq \alpha_n^{\mathcal{E}}$ and induces a comparison morphism
\[
    \Psi_n^{\mathcal{E}} \colon \ARN^{\Tree}(\mathcal{E}; n) \longrightarrow \ARN^{\mathrm{mod}}(\mathcal{E}; n),
\]
whose cofiber is given by
\[
    \operatorname{cofib}(\Psi_n^{\mathcal{E}}) \;\simeq\; \Sigma^2\,\operatorname{cofib}\!\Bigl(\colim_{T \in \Tree^\circ(n)} \mathcal{E}(\Dfrak_T) \xrightarrow{\ \beta_n^{\mathcal{E}}\ } \mathcal{E}(\partial\Mfrak_{0,n})\Bigr).
\]
\end{lemma}
\begin{proof}
By Definition~\ref{def:moduli-datum}(2), the stratum morphisms $\iota_T \colon \Dfrak_T \to \Mfrak_{0,n}$ for $T \in \Tree^\circ(n)$ factor compatibly through $i_{\partial,n} \colon \partial\Mfrak_{0,n} \to \Mfrak_{0,n}$, inducing the morphism $\beta_n^{\mathcal{E}} \colon \colim_{T \in \Tree^\circ(n)} \mathcal{E}(\Dfrak_T) \to \mathcal{E}(\partial\Mfrak_{0,n})$ with $\mathcal{E}(i_{\partial,n}) \circ \beta_n^{\mathcal{E}} \simeq \alpha_n^{\mathcal{E}}$. Applying the octahedral axiom in $\CC$ gives the cofiber sequence
\[
    \Sigma\,\operatorname{cofib}(\beta_n^{\mathcal{E}})
    \longrightarrow \operatorname{cofib}(\alpha_n^{\mathcal{E}})
    \longrightarrow \operatorname{cofib}\bigl(\mathcal{E}(i_{\partial,n})\bigr),
\]
and suspending once gives $\operatorname{cofib}(\Psi_n^{\mathcal{E}}) \simeq \Sigma^2\,\operatorname{cofib}(\beta_n^{\mathcal{E}})$.
\end{proof}

\subsection{Excisive localization and the comparison theorem}\label{subsec:p1-comparison}
Let $\mathrm{PSh}_{\CC}(\GG) = \mathrm{Fun}(\GG^{\mathrm{op}}, \CC)$ carry the Day convolution symmetric monoidal structure $\circledast$ \cite[Section~4.8.1]{HA}, with symmetric monoidal Yoneda embedding $j_{\CC} \colon \GG^\times \to \mathrm{PSh}_{\CC}(\GG)^\circledast$ sending $X$ to $\Sigma^\infty_+\mathrm{Map}_{\GG}(-, X) \otimes \mathbf{1}_{\CC}$. Since $j_{\CC}$ does not preserve finite coproducts or closed-cover pushouts, $\beta_n^{j_{\CC}}$ fails to be an equivalence for $n \ge 4$, motivating excisive localization.

\begin{definition}\label{def:excisive-psh}
An object $E \in \mathrm{PSh}_{\CC}(\GG) = \mathrm{Fun}(\GG^{\mathrm{op}}, \CC)$ is \emph{reduced excisive} with respect to $\mathcal{Q}_{\mathrm{cl}}$ if $E(\emptyset_{\GG}) \simeq 0$, $E$ sends finite coproducts in $\GG$ to finite products in $\CC$, and $E$ sends each closed-cover square in $\mathcal{Q}_{\mathrm{cl}}$ to a pullback square in $\CC$. We denote by $\mathrm{Exc}^1_\emptyset(\GG^{\mathrm{op}}, \CC) \subset \mathrm{PSh}_{\CC}(\GG)$ the full subcategory of reduced excisive presheaves. Dually, a covariant functor $\mathcal{E} \colon \GG \to \CC$ is \emph{reduced excisive} if $\mathcal{E}(\emptyset_{\GG}) \simeq 0$, $\mathcal{E}$ preserves finite coproducts, and $\mathcal{E}$ sends each square in $\mathcal{Q}_{\mathrm{cl}}$ to a pushout square in $\CC$.
\end{definition}

\begin{proposition}\label{prop:monoidal-p1}
Let $(\GG, \mathcal{Q}_{\mathrm{cl}})$ be a distributive $\infty$-category with product-stable closed-cover squares, and let $\CC^\otimes$ be an admissible $\infty$-category.
\begin{enumerate}
    \item The inclusion $\mathrm{Exc}^1_\emptyset(\GG^{\mathrm{op}}, \CC) \hookrightarrow \mathrm{PSh}_{\CC}(\GG)$ admits a Bousfield localization
    \[
        P_1^{\mathrm{exc}} \colon \mathrm{PSh}_{\CC}(\GG)^\circledast \longrightarrow \mathrm{Exc}^1_\emptyset(\GG^{\mathrm{op}}, \CC)^{\circledast_{\mathrm{exc}}},
    \]
    which is symmetric monoidal.
    \item The composite $M_1^{\mathrm{exc}} = P_1^{\mathrm{exc}} \circ j_{\CC}$ is a reduced excisive symmetric monoidal functor from $\GG^\times$ to $\mathrm{Exc}^1_\emptyset(\GG^{\mathrm{op}}, \CC)^{\circledast_{\mathrm{exc}}}$. When $\CC = \mathrm{Sp}$ and $\mathcal{D}^\otimes$ is any admissible $\infty$-category, precomposition with $M_1^{\mathrm{exc}}$ identifies colimit-preserving symmetric monoidal functors out of $\mathrm{Exc}^1_\emptyset(\GG^{\mathrm{op}}, \mathrm{Sp})^{\circledast_{\mathrm{exc}}}$ into $\mathcal{D}^\otimes$ with reduced excisive symmetric monoidal functors $\GG^\times \to \mathcal{D}^\otimes$.
\end{enumerate}
\end{proposition}
\begin{proof}
Choose a regular cardinal $\kappa$ such that $\CC$ is generated under colimits by a small set $\mathcal{G}_\kappa$ of $\kappa$-compact objects \cite[Theorem~5.5.1.1]{HT}, and pass to a small skeleton $\GG_0 \subseteq \GG$. Let $S_{\mathrm{exc}}$ be the small set of morphisms in $\mathrm{PSh}_{\CC}(\GG)$ consisting of $0 \to j_{\CC}(\emptyset_{\GG}) \otimes C$, $\bigl(j_{\CC}(X_1) \amalg j_{\CC}(X_2)\bigr) \otimes C \to j_{\CC}(X_1 \amalg X_2) \otimes C$, and $\bigl(j_{\CC}(X_1) \amalg_{j_{\CC}(X_0)} j_{\CC}(X_2)\bigr) \otimes C \to j_{\CC}(X) \otimes C$ as $C$ ranges over $\mathcal{G}_\kappa$, $X_1, X_2$ range over $\GG_0$, and $(X_0 \to X_1, X_2 \to X)$ ranges over the squares of $\mathcal{Q}_{\mathrm{cl}}$ in $\GG_0$. By the Yoneda lemma and \cite[Proposition~5.5.4.15]{HT}, $S_{\mathrm{exc}}$-localization defines $P_1^{\mathrm{exc}}$. Since $\GG$ is distributive and $\mathcal{Q}_{\mathrm{cl}}$ is closed under $Y \times (-)$, the functor $j_{\CC}(Y) \circledast (-)$ preserves $S_{\mathrm{exc}}$-equivalences for any $Y \in \GG$, so $P_1^{\mathrm{exc}}$ is symmetric monoidal by \cite[Proposition~2.2.1.9]{HA}. For~(2) when $\CC = \mathrm{Sp}$, Day convolution satisfies the universal property of \cite[Proposition~4.8.1.10]{HA} for colimit-preserving symmetric monoidal functors out of $\mathrm{PSh}_{\mathrm{Sp}}(\GG)^\circledast$, and symmetric monoidal Bousfield localization \cite[Proposition~4.1.7.4]{HA} restricts this equivalence to functors inverting $S_{\mathrm{exc}}$, namely reduced excisive functors $\GG^\times \to \mathcal{D}^\otimes$.
\end{proof}

\begin{lemma}\label{lem:closed-cech}
Let $\mathcal{E} \colon \GG \to \CC$ be a reduced excisive functor, let $Z \to X$ be a morphism in $\GG$, and let $\{U_1, \dots, U_r \to Z\}$ be a $\mathcal{Q}_{\mathrm{cl}}$-closed cover of $Z$ over $X$: there exists a filtration $\emptyset_{\GG} = Z_0 \to Z_1 \to \dots \to Z_r = Z$ over $X$ such that for each $1 \le a \le r$ and each subset $S' \subseteq \{a+1, \dots, r\}$, the base change along $U_{S'} = \prod^{\times_X}_{b \in S'} U_b \to X$, with $U_\emptyset = X$, of the pullback square $Z_{a-1} \times_X U_a \to Z_{a-1}, U_a \to Z_a$ lies in $\mathcal{Q}_{\mathrm{cl}}$. For each nonempty subset $S \subseteq \{1, \dots, r\}$, set $U_S = \prod^{\times_X}_{a \in S} U_a$. Then the induced morphism
\[
    \colim_{S \in \mathcal{P}_{\neq\emptyset}(\{1,\dots,r\})^{\mathrm{op}}} \mathcal{E}(U_S) \longrightarrow \mathcal{E}(Z)
\]
is an equivalence in $\CC$, where $\mathcal{P}_{\neq\emptyset}(\{1,\dots,r\})^{\mathrm{op}}$ is ordered by reverse inclusion $S \supseteq S'$.
\end{lemma}
\begin{proof}
We proceed by induction on $r \ge 0$. For $r = 0$, we have $Z = \emptyset_{\GG}$ and both sides vanish since $\mathcal{E}$ is reduced. For $r = 1$, we have $Z_0 = \emptyset_{\GG}$, so applying $\mathcal{E}$ to the square $\emptyset_{\GG} \to \emptyset_{\GG}, U_1 \to Z$ in $\mathcal{Q}_{\mathrm{cl}}$ gives a pushout square whose left vertical map is $0 \to 0$, showing that $\mathcal{E}(U_1) \to \mathcal{E}(Z)$ is an equivalence. For $r \ge 2$, let $Z' = Z_{r-1}$, so that $Z' \times_X U_r \to Z', U_r \to Z$ lies in $\mathcal{Q}_{\mathrm{cl}}$, $\{U_1, \dots, U_{r-1}\}$ covers $Z'$ over $X$, and $\{U_1 \times_X U_r, \dots, U_{r-1} \times_X U_r\}$ covers $Z' \times_X U_r$ over $U_r$.

Set $\mathcal{P} = \mathcal{P}_{\neq\emptyset}(\{1,\dots,r\})^{\mathrm{op}}$, $\mathcal{P}' = \{S \in \mathcal{P} \mid r \notin S\}$, $\mathcal{P}_r = \{S \in \mathcal{P} \mid r \in S\}$, and $\mathcal{P}_r^\circ = \mathcal{P}_r \setminus \{\{r\}\}$. Define the order-preserving map $\pi \colon \mathcal{P} \to \Lambda^2_0 = \{1 \leftarrow 0 \to 2\}$ by $\pi(\mathcal{P}_r^\circ) = 0$, $\pi(\mathcal{P}') = 1$, and $\pi(\{r\}) = 2$, and consider the left Kan extension $\pi_!(\mathcal{E}(U_\bullet)) \colon \Lambda^2_0 \to \CC$ \cite[Section~4.3.3]{HT}. The slice $\pi_{/0} = \mathcal{P}_r^\circ$ is isomorphic to $\mathcal{P}'$ via $S \cup \{r\} \leftrightarrow S$, giving $(\pi_!\mathcal{E})(0) \simeq \colim_{S \in \mathcal{P}'} \mathcal{E}(U_{S \cup \{r\}})$. On $\pi_{/1} = \mathcal{P}_r^\circ \cup \mathcal{P}'$, for each $S \in \pi_{/1}$ the poset $\{T \in \mathcal{P}' \mid S \supseteq T\}$ has initial object $S \setminus \{r\}$ and is therefore weakly contractible, so the inclusion $\mathcal{P}' \hookrightarrow \pi_{/1}$ is cofinal \cite[Theorem~4.1.3.1]{HT}, giving $(\pi_!\mathcal{E})(1) \simeq \colim_{S \in \mathcal{P}'} \mathcal{E}(U_S)$. Finally, $\pi_{/2} = \mathcal{P}_r$ has terminal object $\{r\}$, giving $(\pi_!\mathcal{E})(2) \simeq \mathcal{E}(U_r)$. Since $\colim_{\mathcal{P}} \mathcal{E}(U_\bullet) \simeq \colim_{\Lambda^2_0} \pi_!(\mathcal{E}(U_\bullet))$, we obtain a pushout square in $\CC$:
\[
    \xymatrix{
        \colim_{S \in \mathcal{P}'} \mathcal{E}(U_{S \cup \{r\}}) \ar[r] \ar[d] & \mathcal{E}(U_r) \ar[d] \\
        \colim_{S \in \mathcal{P}'} \mathcal{E}(U_S) \ar[r] & \colim_{S \in \mathcal{P}} \mathcal{E}(U_S).
    }
\]
By the induction hypothesis, the top-left and bottom-left terms map equivalently to $\mathcal{E}(Z' \times_X U_r)$ and $\mathcal{E}(Z')$. Since $\mathcal{E}$ sends the square $Z' \times_X U_r \to Z', U_r \to Z$ in $\mathcal{Q}_{\mathrm{cl}}$ to a pushout square in $\CC$, the induced map $\colim_{S \in \mathcal{P}} \mathcal{E}(U_S) \to \mathcal{E}(Z)$ is an equivalence.
\end{proof}

Recall from \cite[Section~3.1]{KatoMGL} that an oriented cohomology theory on $(\GG, \mathbf{S})$, such as $\mathrm{MGL}_{\GG}$, is a presheaf $E \colon \mathrm{Span}_{\mathbf{S}}(\GG) \to \mathrm{Sp}$ equipped with projective-bundle orientation data.

\begin{theorem}\label{thm:moduli-tree-p1}
Let $(\GG, \mathbf{S}, \mathcal{Q}_{\mathrm{cl}})$ be a distributive $\infty$-category equipped with universal line bundle data and a genus-zero moduli datum $\{\Mfrak_{0,n}\}_{n \ge 3}$, and let $\CC^\otimes$ be an admissible $\infty$-category. For each $n \ge 3$:
\begin{enumerate}
    \item Applying $P_1^{\mathrm{exc}}$ to $\Psi_n^{j_{\CC}}$ induces an equivalence in $\mathrm{Exc}^1_\emptyset(\GG^{\mathrm{op}}, \CC)$:
    \[
        P_1^{\mathrm{exc}}(\Psi_n^{j_{\CC}}) \simeq \Psi_n^{M_1^{\mathrm{exc}}} \colon
        \ARN^{\Tree}(M_1^{\mathrm{exc}}; n)
        \longrightarrow
        \ARN^{\mathrm{mod}}(M_1^{\mathrm{exc}}; n),
    \]
    where $\ARN^{\Tree}(M_1^{\mathrm{exc}}; n) \simeq \Barc(F_{M_1^{\mathrm{exc}}})(n-1)$. Hence, for any reduced excisive symmetric monoidal functor $\mathcal{E} \colon \GG^\times \to \CC^\otimes$, the comparison map $\Psi_n^{\mathcal{E}} \colon \ARN^{\Tree}(\mathcal{E}; n) \to \ARN^{\mathrm{mod}}(\mathcal{E}; n)$ is an equivalence.
    \item For any presheaf $E \in \mathrm{PSh}_{\CC}(\GG)$ with excisive approximation $E_1 = P_1^{\mathrm{exc}} E \colon \GG^{\mathrm{op}} \to \CC$, boundary restriction induces an equivalence
    \[
        \operatorname{fib}\!\Bigl(E_1(\Mfrak_{0,n}) \xrightarrow{\ i_{\partial,n}^*\ } E_1(\partial\Mfrak_{0,n})\Bigr)
        \longrightarrow
        \operatorname{fib}\!\Bigl(E_1(\Mfrak_{0,n}) \longrightarrow \lim_{T \in (\Tree^\circ(n))^{\mathrm{op}}} E_1(\Dfrak_T)\Bigr).
    \]
    In particular, this equivalence holds after applying $P_1^{\mathrm{exc}}$ to any oriented cohomology theory $E \colon \mathrm{Span}_{\mathbf{S}}(\GG) \to \mathrm{Sp}$, including $\mathrm{MGL}_{\GG}$, and holds before localization whenever $E|_{\GG^{\mathrm{op}}}$ belongs to $\mathrm{Exc}^1_\emptyset(\GG^{\mathrm{op}}, \mathrm{Sp})$.
\end{enumerate}
\end{theorem}
\begin{proof}
For~(1), let $\mathcal{E} \colon \GG^\times \to \CC^\otimes$ be any reduced excisive symmetric monoidal functor, in particular $\mathcal{E} = M_1^{\mathrm{exc}}$ by Proposition~\ref{prop:monoidal-p1}(2). Applying Lemma~\ref{lem:closed-cech} to the $\mathcal{Q}_{\mathrm{cl}}$-closed cover $\{\bar{\iota}_T \colon \Dfrak_T \to \partial\Mfrak_{0,n}\}_{T \in \mathcal{B}_1(n)}$ over $\Mfrak_{0,n}$ from Definition~\ref{def:moduli-datum}(4) gives an equivalence
\[
    \colim_{S \in \mathcal{P}_{\neq\emptyset}(\mathcal{B}_1(n))^{\mathrm{op}}} \mathcal{E}(\Dfrak_S) \longrightarrow \mathcal{E}(\partial\Mfrak_{0,n}),
    \qquad
    \Dfrak_S = \prod^{\times_{\Mfrak_{0,n}}}_{T \in S} \Dfrak_T.
\]
Let $\mathcal{P}^{\mathrm{lam}} \subset \mathcal{P} = \mathcal{P}_{\neq\emptyset}(\mathcal{B}_1(n))^{\mathrm{op}}$ denote the full subposet of nonempty subsets $S \subseteq \mathcal{B}_1(n)$ whose union of singleton laminar families $\mathcal{N}_S = \bigcup_{T \in S} \mathcal{N}(T)$ is a proper laminar family on $\underline{n-1}$. By Lemma~\ref{lem:tree-poset}(2), assigning $S \mapsto T_S$ with $\mathcal{N}(T_S) = \mathcal{N}_S$ defines an isomorphism of posets $\mathcal{P}^{\mathrm{lam}} \to \Tree^\circ(n)$. By Definition~\ref{def:moduli-datum}(3), $\Dfrak_S \simeq \Dfrak_{T_S}$ for each $S \in \mathcal{P}^{\mathrm{lam}}$, whereas $\Dfrak_S \simeq \emptyset_{\GG}$ for each $S \in \mathcal{P} \setminus \mathcal{P}^{\mathrm{lam}}$.

Since any subset of a laminar family is laminar, $\mathcal{P}^{\mathrm{lam}}$ is upward-closed in $\mathcal{P}$. Thus for each $S \in \mathcal{P} \setminus \mathcal{P}^{\mathrm{lam}}$, the slice poset $(\mathcal{P}^{\mathrm{lam}})_{/S} = \{S' \in \mathcal{P}^{\mathrm{lam}} \mid S' \supseteq S\}$ is empty. As $\mathcal{E}$ is reduced, we have $\mathcal{E}(\Dfrak_S) \simeq \mathcal{E}(\emptyset_{\GG}) \simeq 0 \simeq \colim_{\emptyset} \mathcal{E}(\Dfrak_\bullet)$ for all $S \in \mathcal{P} \setminus \mathcal{P}^{\mathrm{lam}}$, which exhibits $\mathcal{E}(\Dfrak_\bullet) \colon \mathrm{N}(\mathcal{P}) \to \CC$ as the left Kan extension of its restriction to $\mathrm{N}(\mathcal{P}^{\mathrm{lam}}) \cong \mathrm{N}(\Tree^\circ(n))$. Passing to colimits implies that
\[
    \beta_n^{\mathcal{E}} \colon
    \colim_{T \in \Tree^\circ(n)} \mathcal{E}(\Dfrak_T)
    \longrightarrow
    \colim_{S \in \mathcal{P}} \mathcal{E}(\Dfrak_S)
    \longrightarrow
    \mathcal{E}(\partial\Mfrak_{0,n})
\]
is an equivalence. By Lemma~\ref{lem:comparison-obstruction}, $\operatorname{cofib}(\Psi_n^{\mathcal{E}}) \simeq \Sigma^2\,\operatorname{cofib}(\beta_n^{\mathcal{E}}) \simeq 0$, so $\Psi_n^{\mathcal{E}}$ is an equivalence.

Part~(2) follows by applying the same argument to the opposite functor $E_1^{\mathrm{op}} \colon \GG \to \CC^{\mathrm{op}}$, which is reduced excisive and therefore carries $\partial\Mfrak_{0,n}$ to $\lim_{S \in \mathcal{P}^{\mathrm{op}}} E_1(\Dfrak_S) \simeq \lim_{T \in (\Tree^\circ(n))^{\mathrm{op}}} E_1(\Dfrak_T)$. In particular, this proves Theorem~\ref{thm:main-excisive}.
\end{proof}

From the perspective of the pushout-product $\square$ in arrow $\infty$-categories, if $i_a \colon \partial X_a \to X_a$ for $a = 1, 2$ are morphisms in $\GG$ whose product boundary $\partial(X_1 \times X_2)$ is covered via $\mathcal{Q}_{\mathrm{cl}}$ by $\partial X_1 \times X_2$ and $X_1 \times \partial X_2$ along $\partial X_1 \times \partial X_2$, any reduced excisive symmetric monoidal functor $\mathcal{E} \colon \GG^\times \to \CC^\otimes$ carries $\partial(X_1 \times X_2) \to X_1 \times X_2$ to $\mathcal{E}(i_1) \square \mathcal{E}(i_2)$, giving $\operatorname{cofib}(\mathcal{E}(i_1) \square \mathcal{E}(i_2)) \simeq \operatorname{cofib}(\mathcal{E}(i_1)) \otimes \operatorname{cofib}(\mathcal{E}(i_2))$. On split square-zero extensions over a product $X = X_1 \times X_2$, the pushout-product $\eta_1 \square \eta_2 \colon \OO_X \oplus M_1 \oplus M_2 \to (\OO_X \oplus M_1) \otimes^{\mathbf{L}}_{\OO_X} (\OO_X \oplus M_2)$ of the unit inclusions $\eta_a \colon \OO_X \to \OO_X \oplus M_a$ in $\mathrm{Mod}_{\OO_X}$ has cofiber $M_1 \otimes^{\mathbf{L}}_{\OO_X} M_2$, which is the quadratic cross-term obstructing multiplicativity across boundary strata. Goodwillie's excisive approximation $P_1$ \cite[Section~6.1.1]{HA} on augmented algebras and the module-level excisive approximation $P^1_{\mathrm{Mod}}$ along square-zero extensions $\operatorname{sqz}_{\OO_X}$ \cite{KatoAlmostdMGL} eliminate these mixed cross-terms and give the vertex-wise $\Tree(n)$-decomposition of first-order moduli thickenings.

\begin{proposition}\label{prop:goodwillie-cotangent-split}
Let $\CC$ be a presentable stable $\infty$-category.
\begin{enumerate}
    \item Let $X = \prod_{a=1}^r X_a$ be a finite product of smooth or derived schemes with split square-zero extensions $U_{X_a} = \OO_{X_a} \oplus \LL_{X_a}$, or $\OO_{X_a} \oplus \Omega^1_{X_a}(\log D_a)$ for log-smooth pairs, and set $M_a = \mathrm{pr}_a^*\LL_{X_a}$ or $M_a = \mathrm{pr}_a^*\Omega^1_{X_a}(\log D_a)$, respectively. For any accessible reduced functor $H \colon \mathrm{CAlg}_{\OO_X // \OO_X} \to \CC$ on augmented $\OO_X$-algebras, the excisive approximation $P_1 H$ decomposes the external derived tensor product $\boxtimes_{a=1}^r{}^{\mathbf{L}} U_{X_a} \simeq \bigotimes_{a=1}^r{}^{\mathbf{L}}_{\OO_X} (\OO_X \oplus M_a)$ via the coproduct-inclusion equivalence
    \[
        \bigoplus_{a=1}^r (P_1 H)(\OO_X \oplus M_a)
        \longrightarrow
        (P_1 H)\Bigl(\bigotimes_{a=1}^r{}^{\mathbf{L}}_{\OO_X} (\OO_X \oplus M_a)\Bigr).
    \]
    On $(\mathrm{Mod}_{\OO_X}^{\mathrm{cn}})^r$, the module-level excisive approximation $P^1_{\mathrm{Mod}}$ of the functor sending $(N_1, \dots, N_r)$ to $H\bigl(\bigotimes_{a=1}^r{}^{\mathbf{L}}_{\OO_X} (\OO_X \oplus N_a)\bigr)$ identifies on $(M_1, \dots, M_r)$ with
    \[
        \bigoplus_{a=1}^r P^1_{\mathrm{Mod}}(H \circ \operatorname{sqz}_{\OO_X})(M_a)
        \;\simeq\;
        P^1_{\mathrm{Mod}}(H \circ \operatorname{sqz}_{\OO_X})\Bigl(\bigoplus_{a=1}^r M_a\Bigr).
    \]
    \item Set $X = D_T = \prod_{v \in V(T)} \Mbar_{0,|v|+1}$ over $\mathrm{Spec}\,\mathbb{Z}$ for $n \ge 3$ and $T \in \Tree(n)$, and let $M_v = \mathrm{pr}_v^*\LL_{\Mbar_{0,|v|+1}}$. For any accessible reduced functor $H \colon \mathrm{CAlg}_{\OO_X // \OO_X} \to \CC$, applying $P^1_{\mathrm{Mod}}$ to the vertex thickenings $U_{|v|+1}$ for $v \in V(T)$ decomposes their external product additively over $V(T)$ into $P^1_{\mathrm{Mod}}(H \circ \operatorname{sqz}_{\OO_X})(\LL_{D_T})$. For $T \in \Tree^\circ(n)$, this reduces the stratum covariantly to vertex arities $|v| \le n - 2$, while each $\LL_{\Mbar_{0,|v|+1}}$ is presented contravariantly from $\Mbar_{0,4} = \PP^1_{\mathbb{Z}}$ via Proposition~\ref{prop:moduli-constructions}(2).
\end{enumerate}
\end{proposition}
\begin{proof}
For~(1), the pointed $\infty$-category $\mathrm{CAlg}_{\OO_X // \OO_X}$ has zero object $\OO_X$, and finite coproducts are given by derived tensor products over $\OO_X$. Hence, $\bigotimes_{a=1}^r{}^{\mathbf{L}}_{\OO_X} (\OO_X \oplus M_a)$ is the finite coproduct in $\mathrm{CAlg}_{\OO_X // \OO_X}$ of the single-factor extensions $\OO_X \oplus M_a$. Since $P_1 H \colon \mathrm{CAlg}_{\OO_X // \OO_X} \to \CC$ is a reduced excisive functor into a stable $\infty$-category \cite[Section~6.1.1]{HA}, it carries finite coproducts to finite direct sums, so the coproduct inclusions induce an equivalence $\bigoplus_{a=1}^r (P_1 H)(\OO_X \oplus M_a) \to (P_1 H)\bigl(\bigotimes_{a=1}^r{}^{\mathbf{L}}_{\OO_X} (\OO_X \oplus M_a)\bigr)$ with inverse induced by the augmentation projections onto $\OO_X \oplus M_a$. Similarly, for $F(\underline{N}) = H\bigl(\bigotimes_{a=1}^r{}^{\mathbf{L}}_{\OO_X} (\OO_X \oplus N_a)\bigr)$ on $\underline{N} = (N_1, \dots, N_r) \in (\mathrm{Mod}_{\OO_X}^{\mathrm{cn}})^r$, decomposing $\underline{N} \simeq \coprod_{a=1}^r \iota_a(N_a)$ into single-slot tuples gives $(P^1_{\mathrm{Mod}} F)(\underline{N}) \simeq \bigoplus_{a=1}^r P^1_{\mathrm{Mod}}(H \circ \operatorname{sqz}_{\OO_X})(N_a) \simeq P^1_{\mathrm{Mod}}(H \circ \operatorname{sqz}_{\OO_X})\bigl(\bigoplus_{a=1}^r N_a\bigr)$, which evaluates at $(M_1, \dots, M_r)$ as stated. Part~(2) follows by specializing~(1) to $X = D_T = \prod_{v \in V(T)} \Mbar_{0,|v|+1}$ with $\LL_{D_T} \simeq \bigoplus_{v \in V(T)} M_v$ and combining with Proposition~\ref{prop:koszul-atomic}(2) and Proposition~\ref{prop:moduli-constructions}(2).
\end{proof}

\section{Cotangent thickenings and polylogarithmic realization}\label{sec:cotangent}

This section realizes the Arnold spectrum on first-order cotangent thickenings of $\Mbar_{0,n}$ over $\mathrm{Spec}\,\mathbb{Z}$ and proves Theorem~\ref{thm:main-realization}. Section~\ref{subsec:unitalization} defines $U_n = \OO_{\Mbar_{0,n}} \oplus \Omega^1_{\Mbar_{0,n}}$ and $\Mtilde_{0,n} = \mathrm{Spec}_{\Mbar_{0,n}}(U_n)$, shows in Theorem~\ref{thm:cotangent-n4} that the $4$-point forgetful product $\Phi_n \colon \Mbar_{0,n} \to \prod_{|I|=4} \Mbar_{0,I}$ is a regular closed immersion cut out for $n \ge 5$ by $5$-point cross-ratio ideals, and deduces presentations of $\Omega^1_{\Mbar_{0,n}}$, $\Omega^1_{\Mbar_{0,n}}(\log D_n)$, and $\Mtilde_{0,n}$. Section~\ref{subsec:geom-functor} constructs the $\infty$-operad maps $F_{\mathrm{cot}}, F_{\mathrm{base}} \colon \Tree^\otimes \to \CC_{\mathrm{nc}}^\otimes = \Mloc(\mathbb{Z})^\otimes$ and $\sigma \colon F_{\mathrm{cot}} \to F_{\mathrm{base}}$ via boundary correspondences in Theorem~\ref{thm:geom-operad}. Section~\ref{subsec:realization} proves in Theorem~\ref{thm:realization} that $\sigma_n$ becomes an equivalence under $L_{\AAf^1}$ and in characteristic $0$ under $\mathrm{HP}_k$, while $\mathrm{HH}_k(\ARN^{\mathrm{base},k}(n))$ computes $H^\bullet(\Mopen_{0,n}; k)$ and global logarithmic forms.

\subsection{Geometry, four-point cotangent determination, and thick generation of \texorpdfstring{$\Perf(U_n)$}{Perf(Un)}}\label{subsec:unitalization}
For $n \ge 3$, the moduli scheme $\Mbar_{0,n}$ is smooth and projective of relative dimension $n - 3$ over $\mathrm{Spec}\,\mathbb{Z}$ \cite[Theorem~2.7]{Knu83}, \cite[Section~1]{Kee92}. Smoothness over $\mathrm{Spec}\,\mathbb{Z}$ concentrates its absolute cotangent complex in degree zero as a finite locally free sheaf of rank $n - 3$, namely $\LL_{\Mbar_{0,n}} \simeq \Omega^1_{\Mbar_{0,n}}[0]$.

To retain first-order data prior to $\AAf^1$-localization, we consider the split square-zero extension $U_n$ and the associated first-order cotangent thickening $\Mtilde_{0,n}$,
\[
    U_n = \OO_{\Mbar_{0,n}} \oplus \LL_{\Mbar_{0,n}} \simeq \OO_{\Mbar_{0,n}} \oplus \Omega^1_{\Mbar_{0,n}},
    \qquad
    \Mtilde_{0,n} = \mathrm{Spec}_{\Mbar_{0,n}}(U_n),
\]
where $\Omega^1_{\Mbar_{0,n}}$ has square zero, together with its logarithmic variant $U_n^{\log} = \OO_{\Mbar_{0,n}} \oplus \Omega^1_{\Mbar_{0,n}}(\log D_n)$ employed in Section~\ref{sec:computations}. Geometrically, $\Mtilde_{0,n}$ is isomorphic to the first-order diagonal neighborhood $\Delta^{(1)}_{\Mbar_{0,n}} \subset \Mbar_{0,n} \times_{\mathbb{Z}} \Mbar_{0,n}$ and comes with the retraction diagram
\[
    \Mbar_{0,n} \xrightarrow{\ s_n\ } \Mtilde_{0,n} \xrightarrow{\ p_n\ } \Mbar_{0,n},
    \qquad
    p_n \circ s_n = \mathrm{id}_{\Mbar_{0,n}},
\]
where $p_n$ is the affine, finite locally free, and flat projection dual to $\eta_n \colon \OO_{\Mbar_{0,n}} \hookrightarrow U_n$, and $s_n$ is the zero section dual to the augmentation $\epsilon_n \colon U_n \to \OO_{\Mbar_{0,n}}$ killing $\Omega^1_{\Mbar_{0,n}}$. For $n = 3$, the scheme $\Mbar_{0,3} = \mathrm{Spec}\,\mathbb{Z}$ has $\Omega^1_{\Mbar_{0,3}} = 0$, so $U_3 = \OO_{\Mbar_{0,3}}$ and $\Mtilde_{0,3} = \mathrm{Spec}\,\mathbb{Z}$.

For $n \ge 4$, let $\mathcal{Q}_n = \{I \subseteq \{1,\dots,n\} \mid |I| = 4\}$ index the forgetful morphisms $\pi_I \colon \Mbar_{0,n} \to \Mbar_{0,I} \cong \PP^1_{\mathbb{Z}}$ \cite[Theorem~2.4]{Knu83}, where for $I = \{i_1 < i_2 < i_3 < i_4\}$ we identify $\Mbar_{0,I}$ with $\PP^1_{\mathbb{Z}}$ via $r(y_{i_1}, y_{i_2}, y_{i_3}, y_{i_4}) = \frac{(y_{i_1}-y_{i_3})(y_{i_2}-y_{i_4})}{(y_{i_1}-y_{i_4})(y_{i_2}-y_{i_3})}$, sending $D_{\{i_1,i_3\}|\{i_2,i_4\}}$, $D_{\{i_1,i_2\}|\{i_3,i_4\}}$, and $D_{\{i_1,i_4\}|\{i_2,i_3\}}$ to $0, 1, \infty$, with $\mathfrak{S}_4$ acting via $\langle t \mapsto 1 - t,\, t \mapsto t^{-1} \rangle \subset \mathrm{PGL}_2(\mathbb{Z})$. Set
\[
    \Phi_n = \prod_{I \in \mathcal{Q}_n} \pi_I \colon \Mbar_{0,n} \longrightarrow P_n = \prod_{I \in \mathcal{Q}_n} \Mbar_{0,I} \;\cong\; \bigl(\PP^1_{\mathbb{Z}}\bigr)^{\binom{n}{4}}.
\]

We extend over $\mathrm{Spec}\,\mathbb{Z}$ the $5$-point cross-ratio characterization of Gerritzen--Herrlich--van der Put \cite[Section~2]{GHvdP88} and apply the transitivity fiber sequence for cotangent complexes \cite[Proposition~II.2.1.2]{MR0491680}, \cite[Theorem~7.4.3.1]{HA} along $\Phi_n$.

\begin{theorem}\label{thm:cotangent-n4}
Let $n \ge 4$. Over $\mathrm{Spec}\,\mathbb{Z}$, the following hold:
\begin{enumerate}
    \item For each point $x \in \Mbar_{0,n}$ with dual stable tree $T$ on the geometric fiber, there exist $n - 3$ four-element subsets $I_1, \dots, I_{n-3} \in \mathcal{Q}_n$, comprising $\operatorname{val}(v) - 3$ subsets meeting four distinct branches at $v$ for each $v \in V(T)$ and one subset $I_e$ separating two branches on each side of $e$ for each $e \in E_{\mathrm{int}}(T)$, such that $\Phi_x = \prod_{a=1}^{n-3} \pi_{I_a} \colon \Mbar_{0,n} \to \prod_{a=1}^{n-3} \Mbar_{0,I_a}$ is \'etale on a Zariski open neighborhood $V \ni x$ in $\Mbar_{0,n}$ and pulls back the product boundary divisor scheme-theoretically to $D_n|_V$. In particular, pullback along $\Phi_x$ induces isomorphisms on $V$,
    \[
        \bigoplus_{a=1}^{n-3} \mathbf{L}\pi_{I_a}^*\LL_{\Mbar_{0,I_a}}\Big|_V \longrightarrow \LL_{\Mbar_{0,n}}\Big|_V,
        \qquad
        \bigoplus_{a=1}^{n-3} \pi_{I_a}^*\Omega^1_{\Mbar_{0,I_a}}(\log D_{I_a})\Big|_V \longrightarrow \Omega^1_{\Mbar_{0,n}}(\log D_n)\Big|_V.
    \]
    \item The total forgetful morphism $\Phi_n \colon \Mbar_{0,n} \hookrightarrow P_n$ is an $\mathfrak{S}_n$-equivariant regular closed immersion of codimension $\binom{n}{4} - (n - 3)$. For $n \ge 5$, $\Mbar_{0,n}$ coincides scheme-theoretically inside $P_n$ with the intersection of the preimages of the $5$-point moduli subschemes:
    \[
        \Mbar_{0,n} \;=\; \bigcap_{\substack{J \subseteq \{1,\dots,n\} \\ |J| = 5}} p_J^{-1}(\Mbar_{0,J}) \quad \subset P_n,
    \]
    where $p_J \colon P_n \to P_J = \prod_{I \subset J,\, |I|=4} \Mbar_{0,I}$ denotes the sub-product projection; equivalently, the ideal sheaf $\mathcal{I}_n \subset \OO_{P_n}$ of $\Phi_n$ satisfies $\mathcal{I}_n = \sum_{|J|=5} p_J^*\mathcal{I}_J$.
    \item Let $\mathcal{I}_n/\mathcal{I}_n^2$ be the conormal bundle of $\Phi_n$, locally free of rank $\binom{n}{4} - (n - 3)$ on $\Mbar_{0,n}$. The transitivity fiber sequence of cotangent complexes for $\Mbar_{0,n} \xrightarrow{\Phi_n} P_n \to \mathrm{Spec}\,\mathbb{Z}$ gives an $\mathfrak{S}_n$-equivariant cofiber sequence in $\Perf(\Mbar_{0,n})$,
    \[
        \mathcal{I}_n/\mathcal{I}_n^2[0] \xrightarrow{\ d\ } \bigoplus_{I \in \mathcal{Q}_n} \mathbf{L}\pi_I^*\LL_{\Mbar_{0,I}} \xrightarrow{\ \Phi_n^*\ } \LL_{\Mbar_{0,n}},
    \]
    presenting $\Omega^1_{\Mbar_{0,n}} \simeq \mathcal{H}^0(\LL_{\Mbar_{0,n}})$ globally over $\mathrm{Spec}\,\mathbb{Z}$ via the projections $\pi_J \colon \Mbar_{0,n} \to \Mbar_{0,J}$:
    \[
        \bigoplus_{\substack{J \subseteq \{1,\dots,n\} \\ |J| = 5}} \pi_J^*\bigl(\mathcal{I}_J/\mathcal{I}_J^2\bigr)
        \xrightarrow{\ \sum d\ }
        \bigoplus_{I \in \mathcal{Q}_n} \pi_I^*\Omega^1_{\Mbar_{0,I}}
        \xrightarrow{\ \Phi_n^*\ }
        \Omega^1_{\Mbar_{0,n}}
        \longrightarrow 0.
    \]
    Likewise, the logarithmic pullback $\bigoplus_{I \in \mathcal{Q}_n} \pi_I^*\Omega^1_{\Mbar_{0,I}}(\log D_I) \to \Omega^1_{\Mbar_{0,n}}(\log D_n)$ is surjective and Zariski-locally split over $\mathrm{Spec}\,\mathbb{Z}$, so $\Omega^1_{\Mbar_{0,n}}(\log D_n)$ is globally generated over $\mathbb{Z}$ by pullbacks of logarithmic $1$-forms from $\Omega^1_{\Mbar_{0,4}}(\log D_4) \cong \OO_{\PP^1_{\mathbb{Z}}}(1)$.
    \item Functoriality of first-order diagonal neighborhoods $\Mtilde_{0,m} \cong \Delta^{(1)}_{\Mbar_{0,m}}$ along $\pi_I$ induces an $\mathfrak{S}_n$-equivariant closed immersion over $\mathrm{Spec}\,\mathbb{Z}$,
    \[
        \prod_{I \in \mathcal{Q}_n} \widetilde{\pi}_I \colon
        \Mtilde_{0,n} \;\xhookrightarrow{\ \widetilde{\Phi}_n\ }\; \Delta^{(1)}_{P_n} \;\xhookrightarrow{\ \ \ }\; \prod_{I \in \mathcal{Q}_n} \Mtilde_{0,I},
    \]
    where $\Delta^{(1)}_{P_n} \hookrightarrow \prod_{I \in \mathcal{Q}_n} \Mtilde_{0,I}$ annihilates the quadratic cross-terms $\Omega^1_{\Mbar_{0,I}} \boxtimes \Omega^1_{\Mbar_{0,I'}}$ for $I \neq I'$, and for $n \ge 5$ the immersion $\widetilde{\Phi}_n$ cuts out $\Mtilde_{0,n} = \bigcap_{|J|=5} \widetilde{p}_J^{-1}(\Mtilde_{0,J})$ scheme-theoretically inside $\Delta^{(1)}_{P_n}$.
\end{enumerate}
\end{theorem}
\begin{proof}
For~(1), let $\bar{x} \colon \mathrm{Spec}\,k \to \Mbar_{0,n}$ be a geometric point over $x$ with $k$ algebraically closed, representing a stable $n$-pointed curve $(C; p_1, \dots, p_n)$ with dual tree $T$. At each vertex $v \in V(T)$ of valence $d_v = \operatorname{val}(v) \ge 3$, choose one marked leaf $i_{v,m} \in \{1,\dots,n\}$ in each of the $d_v$ connected branches of $C \setminus C_v^\circ$ for $1 \le m \le d_v$, and for $d_v \ge 4$ set $I_{v,r} = \{i_{v,1}, i_{v,2}, i_{v,3}, i_{v,r}\} \in \mathcal{Q}_n$ for $4 \le r \le d_v$. For each internal edge $e \in E_{\mathrm{int}}(T)$ joining adjacent vertices $v_+$ and $v_-$, stability $d_{v_\pm} \ge 3$ gives two distinct non-$e$ branches at $v_+$ with chosen leaves $i_e, j_e$ and two distinct non-$e$ branches at $v_-$ with chosen leaves $a_e, b_e$; set $I_e = \{i_e, j_e, a_e, b_e\}$. Since $\sum_{v \in V(T)} d_v = n + 2|E_{\mathrm{int}}(T)|$, the number of chosen quartets is $\sum_v (d_v - 3) + |E_{\mathrm{int}}(T)| = n - 3$.

By deformation theory of stable curves \cite[Theorem~2.7]{Knu83}, the completed local ring at $\bar{x}$ satisfies $\widehat{\OO}_{\Mbar_{0,n,k},\bar{x}} \cong k[\![\{w_{v,r}\}_{v,r},\, \{t_e\}_{e \in E_{\mathrm{int}}(T)}]\!]$, where $t_e = 0$ defines the boundary divisor $D_e$ preserving the node $e$ via $x_+ x_- = t_e$ and $w_{v,r}$ restricts on $\bigcap_e D_e \cong \prod_v \Mopen_{0,d_v,k}$ to $r_v = r(q_{v,1}, q_{v,2}, q_{v,3}, q_{v,r}) \in k \setminus \{0,1\}$ on $C_v$. For each $I_{v,r}$, we have $\pi_{I_{v,r}}(\bar{x}) \in \Mopen_{0,I_{v,r}}(k)$ and $\pi_{I_{v,r}}^*(r) \equiv w_{v,r} \pmod{(t_{e'})}$. For each $I_e$, let $t_{I_e} = r(y_{i_e}, y_{a_e}, y_{j_e}, y_{b_e})$ be the local cross-ratio vanishing at $D_{\{i_e,j_e\}|\{a_e,b_e\}}$. Along $D_e = \{t_e = 0\}$ near $\bar{x}$, the node $e$ separates $\{i_e, j_e\}$ from $\{a_e, b_e\}$ while those branches remain distinct from $e$ on $C_{v_\pm}$, so $\pi_{I_e}^*(t_{I_e})$ vanishes along $D_e$. Smoothing $e$ via $x_+ x_- = t_e$ with $q_{i_e}, q_{j_e}$ at $\alpha_i \neq \alpha_j \in k^\times$ and $q_{a_e}, q_{b_e}$ at $\beta_a \neq \beta_b \in k^\times$ gives
\[
    \pi_{I_e}^*(t_{I_e}) \;=\; \frac{(\alpha_i - \alpha_j)(t_e/\beta_a - t_e/\beta_b)}{(\alpha_i - t_e/\beta_b)(t_e/\beta_a - \alpha_j)} \;=\; u_e \cdot t_e,
    \qquad
    u_e(\bar{x}) = \frac{(\alpha_i - \alpha_j)(\beta_a - \beta_b)}{\alpha_i\alpha_j\beta_a\beta_b} \in k^\times.
\]
Thus the Jacobian matrix of $(\{\pi_{I_{v,r}}^*(r)\},\, \{\pi_{I_e}^*(t_{I_e})\})$ at $\bar{x}$ is upper-triangular with invertible diagonal $(1,\dots,1, \{u_e(\bar{x})\}_e)$ in any residue characteristic, so the geometric fiber morphism $\Phi_{x,k}$ is \'etale at $\bar{x}$ \cite[Tag~039N]{stacks-project}. Since $\Mbar_{0,n}$ and $\prod_{a=1}^{n-3} \Mbar_{0,I_a}$ are smooth and, hence, flat of finite presentation over $\mathrm{Spec}\,\mathbb{Z}$ of relative dimension $n - 3$, the fibral criteria for flatness and \'etaleness \cite[Tags~039E and~03PC]{stacks-project} imply that $\Phi_x$ is \'etale on a Zariski open neighborhood $V \ni x$. Shrinking $V$ so that $u_e \in \OO_V^\times$ and $\pi_{I_{v,r}}(V) \subset \Mopen_{0,I_{v,r}}$ identifies the pulled-back boundary divisor with $\sum_e D_e|_V = D_n|_V$, giving both local sheaf isomorphisms.

For~(2), $\Phi_n$ is proper between smooth projective $\mathbb{Z}$-schemes, and~(1) shows that $d\Phi_n$ is injective on each geometric tangent space. On geometric $k$-points, a collection of $4$-point cross-ratios determines the dual tree $T$, since an edge split $S \sqcup S^c$ occurs if and only if $\pi_{\{i,j,a,b\}}([C]) = D_{\{i,j\}|\{a,b\}}$ for all $i, j \in S$ and $a, b \in S^c$, and determines the $\mathrm{PGL}_2(k)$-class of each component $C_v$ via $\{I_{v,r}\}$. Hence, $\Phi_n$ is injective on $k$-points and unramified, and is therefore a closed immersion \cite[Tag~04XV]{stacks-project}; smoothness of $\Mbar_{0,n}$ and $P_n$ over $\mathbb{Z}$ makes $\Phi_n$ a regular closed immersion.

For $n \ge 5$, set $Y_n = \bigcap_{|J|=5} p_J^{-1}(\Mbar_{0,J}) \subseteq P_n$, through which $\Phi_n$ factors as a closed immersion $\Mbar_{0,n} \hookrightarrow Y_n$. By Gerritzen--Herrlich--van der Put \cite[Section~2]{GHvdP88}, a tuple in $P_n(k)$ comes from $\Mbar_{0,n}(k)$ if and only if each $5$-element sub-tuple satisfies the $5$-point cross-ratio relations, so $\Mbar_{0,n}(k) \to Y_n(k)$ is bijective and $|\Mbar_{0,n}| = |Y_n|$. We verify $T_{\bar{x}}(\Mbar_{0,n,k}) = T_{\bar{x}}(Y_{n,k})$ at each geometric point $\bar{x} \in \Mbar_{0,n}(k)$ with dual tree $T$. By~(1), it suffices to show that for any $\delta z = (\delta z_I)_{I \in \mathcal{Q}_n} \in T_{\bar{x}}(Y_{n,k})$ and each $I = \{p,q,r,s\} \in \mathcal{Q}_n$, $\delta z_I$ is uniquely determined by $\{\delta z_{I_a}\}_{a=1}^{n-3}$ via $5$-element subsets $J$:
\begin{itemize}
    \item If $\{p,q\}$ and $\{r,s\}$ are separated in $T$ by a path $(e_1,\dots,e_m)$ of length $m \ge 2$ with vertex $u$ between $e_1$ and $e_2$, pick a leaf $t$ in a third branch at $u$ and set $J = \{p,q,r,s,t\}$. On $\Mbar_{0,J}$ near $\pi_J(\bar{x})$, the $5$-point identity $r(p,r,q,s) = r(p,r,q,t)\,r(p,r,t,s)$ holds near $(0,0,0)$; differentiating forces $\delta z_I = 0$.
    \item If $\{p,q\}$ and $\{r,s\}$ diverge at adjacent vertices $v_+, v_-$ joined by $e$, replacing $p$ by a leaf $p'$ on a non-$e$ branch of $v_+$ distinct from $q$'s branch gives the identity $r(p,r,q,s) = r(p,p',q,s)\,r(p',r,q,s)$ on $J = \{p,p',q,r,s\}$, evaluating at $\bar{x}$ to $(0, c, 0)$ with $c = 1$ if $p, p'$ share a branch of $v_+$ and $c \in k \setminus \{0,1\}$ otherwise. Differentiating gives $\delta r(p,r,q,s) = c\,\delta r(p',r,q,s)$; stepping $(p,q) \to (i_e,j_e)$ and $(r,s) \to (a_e,b_e)$ determines $\delta z_I$ from $\delta z_{I_e}$.
    \item If $p,q,r,s$ lie in four distinct branches of $v \in V(T)$, replacing $p$ by the chosen representative $p'$ in the same branch separated from $v$ by an internal edge $e_0$ evaluates $r(p,r,q,s) = r(p,p',q,s)\,r(p',r,q,s)$ on $J = \{p,p',q,r,s\}$ to $(w, 1, w)$ with $w \in k \setminus \{0,1\}$, giving $\delta r(p,r,q,s) - \delta r(p',r,q,s) = -w\,\delta r(p,q,p',s)$, where $\{p,p'\}|\{q,s\}$ is resolved and already determined. Once $I \subseteq \{i_{v,1},\dots,i_{v,d_v}\}$, smooth $5$-point relations on $\Mopen_{0,d_v}$ determine $\delta z_I$ from $\{\delta z_{I_{v,r}}\}_{r=4}^{d_v}$.
\end{itemize}
Now let $x_0 \in |\Mbar_{0,n}| = |Y_n|$ be any closed point of residue characteristic $p > 0$, let $R = \OO_{P_n,x_0}$ have maximal ideal $\mathfrak{m}$, and let $J_0 \subseteq I_0 \subset R$ be the ideals of $Y_n$ and $\Mbar_{0,n}$. Regularity of $\Phi_n$ over $\mathbb{Z}$ implies that $\overline{I}_0 = I_0/pI_0 \subset \overline{R} = R/pR$ is generated by part of a regular system of parameters, so $\overline{I}_0 \cap \overline{\mathfrak{m}}^2 = \overline{\mathfrak{m}}\overline{I}_0$. Equality of Zariski tangent spaces at $\bar{x}_0$ forces $\overline{I}_0 \subseteq \overline{J}_0 + \overline{\mathfrak{m}}^2$ for $\overline{J}_0 = (J_0 + pR)/pR \subseteq \overline{I}_0$; hence, $\overline{I}_0 = \overline{J}_0 + \overline{\mathfrak{m}}\overline{I}_0$ and $\overline{I}_0 = \overline{J}_0$ by Nakayama's lemma. Since $R/I_0$ is $\mathbb{Z}$-flat, we have $I_0 \cap pR = pI_0$, so $I_0 \subseteq J_0 + pR$ implies $I_0 = J_0 + pI_0 \subseteq J_0 + \mathfrak{m}I_0$ and, hence, $I_0 = J_0$ by Nakayama's lemma, proving $Y_n = \Mbar_{0,n}$ scheme-theoretically.

For~(3), since $\Phi_n$ is a regular closed immersion of smooth $\mathbb{Z}$-schemes, $\LL_{\Mbar_{0,n}/P_n} \simeq (\mathcal{I}_n/\mathcal{I}_n^2)[1]$ and $\mathbf{L}\Phi_n^*\LL_{P_n} \simeq \bigoplus_{I \in \mathcal{Q}_n} \mathbf{L}\pi_I^*\LL_{\Mbar_{0,I}}$ \cite[Proposition~III.3.2.4]{MR0491680}, \cite[Section~7.4.3]{HA}, giving the cofiber sequence in $\Perf(\Mbar_{0,n})$. From~(2), surjectivity of $\bigoplus_{|J|=5} p_J^*\mathcal{I}_J \to \mathcal{I}_n$ induces a surjection $\bigoplus_{|J|=5} \pi_J^*(\mathcal{I}_J/\mathcal{I}_J^2) \to \mathcal{I}_n/\mathcal{I}_n^2$, giving the right-exact presentation of $\Omega^1_{\Mbar_{0,n}}$. On logarithmic $1$-forms, part~(1) shows that the pullback $\bigoplus_{I \in \mathcal{Q}_n} \pi_I^*\Omega^1_{\Mbar_{0,I}}(\log D_I) \to \Omega^1_{\Mbar_{0,n}}(\log D_n)$ admits local sections around each point of $\Mbar_{0,n}$ and is therefore surjective. Since $\Omega^1_{\Mbar_{0,4}}(\log D_4) \cong \OO_{\PP^1_{\mathbb{Z}}}(1)$ is globally generated over $\mathbb{Z}$ by $d\log w$ and $d\log(w-1)$, as $d\log(w-1) - d\log w = \frac{dw}{w(w-1)}$ trivializes $\Omega^1_{\PP^1_{\mathbb{Z}}}(\log D_4)$ on $\{X_1 \neq 0\}$ while $d\log(w-1) = \frac{ds}{s(s-1)}$ for $s = w^{-1}$ trivializes it on $\{X_0 \neq 0\}$, global generation of $\Omega^1_{\Mbar_{0,n}}(\log D_n)$ follows.

For~(4), on any affine open $\mathrm{Spec}(R) \subset P_n$ with $\mathcal{I}_n|_{\mathrm{Spec}(R)} = I_0 = \sum_{|J|=5} R\cdot I_J$, the induced homomorphism $R \oplus \Omega^1_R \to (R/I_0) \oplus \Omega^1_{R/I_0}$ on square-zero extensions is surjective with kernel $I_0 \oplus (I_0\Omega^1_R + dI_0) = \sum_{|J|=5} \bigl(R I_J \oplus (I_J\Omega^1_R + R\,dI_J)\bigr)$, cutting out $\Mtilde_{0,n} = \bigcap_{|J|=5} \widetilde{p}_J^{-1}(\Mtilde_{0,J})$ scheme-theoretically inside $\Delta^{(1)}_{P_n}$, while the quotient map $\bigotimes_I (\OO_{\Mbar_{0,I}} \oplus \Omega^1_{\Mbar_{0,I}}) \to \OO_{P_n} \oplus \Omega^1_{P_n}$ kills all mixed degree-$\ge 2$ products of differentials.
\end{proof}

\begin{lemma}\label{lem:unital-gen}
For each $n \ge 3$, the pullback $\mathbf{L}p_n^* = p_n^* \colon \Perf(\Mbar_{0,n}) \to \Perf(U_n)$ and pushforward $p_{n,*} \colon \Perf(U_n) \to \Perf(\Mbar_{0,n})$ preserve perfect complexes and form an adjoint pair $p_n^* \dashv p_{n,*}$, while $\mathbf{L}s_n^* \colon \Perf(U_n) \to \Perf(\Mbar_{0,n})$ satisfies $\mathbf{L}s_n^* \circ p_n^* \simeq \mathrm{id}_{\Perf(\Mbar_{0,n})}$. If $\Perf(\Mbar_{0,n})$ admits a full exceptional collection $\langle \mathcal{E}_1, \dots, \mathcal{E}_N \rangle$, then $\langle p_n^*\mathcal{E}_1, \dots, p_n^*\mathcal{E}_N \rangle$ thickly generates $\Perf(U_n)$.
\end{lemma}
\begin{proof}
Since $U_n = \OO_{\Mbar_{0,n}} \oplus \Omega^1_{\Mbar_{0,n}}$ is a finite locally free $\OO_{\Mbar_{0,n}}$-module, $p_n$ is flat and finite locally free; hence, $p_n^*$ is exact and $p_{n,*}$ carries the local generator $U_n$ to $\OO_{\Mbar_{0,n}} \oplus \Omega^1_{\Mbar_{0,n}} \in \Perf(\Mbar_{0,n})$, so $p_{n,*}$ preserves $\Perf$. Functoriality along $p_n \circ s_n = \mathrm{id}_{\Mbar_{0,n}}$ gives $\mathbf{L}s_n^* \circ p_n^* \simeq \mathrm{id}$. Since $p_n$ is affine, $p_{n,*}$ is conservative; by adjunction $p_n^* \dashv p_{n,*}$, any object of $\Perf(U_n)$ right-orthogonal to $\{p_n^*\mathcal{E}_i\}_{i=1}^N$ has vanishing image under $p_{n,*}$ and is therefore zero.
\end{proof}

\subsection{The ambient category \texorpdfstring{$\CC_{\mathrm{nc}}^\otimes$}{Cnc} and correspondence construction of \texorpdfstring{$F_{\mathrm{cot}}$}{Fcot}}\label{subsec:geom-functor}
For a commutative ring $R$, let $\Catperf(R) = \mathrm{Mod}_{\Perf(R)}(\Catperf)$ denote the symmetric monoidal $\infty$-category of small idempotent-complete $R$-linear stable $\infty$-categories and $R$-linear exact functors under the relative tensor product $\otimes_{\Perf(R)}$ with unit $\Perf(R)$ \cite[Section~4.8.1]{HA}, \cite[Section~4]{BGT14}. Following \cite[Sections~8--9]{BGT13}, \cite[Section~5]{BGT14}, and \cite[Section~5.1]{HSS17}, we pass to the $\infty$-category $\Mloc(R)^\otimes$ of $R$-linear localizing noncommutative motives, equipped with the universal finitary localizing invariant $\Uloc \colon \Catperf(R)^\otimes \to \Mloc(R)^\otimes$, which is symmetric monoidal and identifies $\mathrm{Fun}^{\mathrm{L}}(\Mloc(R), \mathcal{D})$ with $\mathrm{Fun}_{\mathrm{loc}}(\Catperf(R), \mathcal{D})$ for any presentable stable $\infty$-category $\mathcal{D}$. Over $R = \mathbb{Z}$, we set $\CC_{\mathrm{nc}}^\otimes = \Mloc(\mathbb{Z})^\otimes$ with unit $\mathbf{1}_{\CC_{\mathrm{nc}}} = \Uloc(\Perf(\mathbb{Z}))$, which is an admissible $\infty$-category in the sense of Definition~\ref{def:ambient}.

Since $\Mtilde_{0,n}$ is non-regular for $n \ge 4$ and direct pushforward from a reduced boundary stratum into $\Mtilde_{0,n}$ does not preserve $\Perf$, we construct the operad map $F_{\mathrm{cot}}$ via local complete intersection correspondences pulled back along the flat projection $p_n \colon \Mtilde_{0,n} \to \Mbar_{0,n}$. Let $\mathrm{Corr}^{\mathrm{all},\mathrm{lci}}(\mathrm{dSch}_{\mathbb{Z}})^\otimes$ denote the symmetric monoidal $\infty$-category of correspondences of quasi-compact separated derived $\mathbb{Z}$-schemes \cite[Part~III, Chapter~7]{GR17}, whose morphisms from $Z_1$ to $Z_2$ are spans $Z_1 \xleftarrow{f} W \xrightarrow{g} Z_2$ with $f$ arbitrary and $g$ proper quasi-smooth, composed by derived fiber products, with cartesian monoidal structure over $\mathrm{Spec}\,\mathbb{Z}$. For any such span, derived pullback $\mathbf{L}f^* \colon \Perf(Z_1) \to \Perf(W)$ and proper quasi-smooth pushforward $\mathbf{R}g_* \colon \Perf(W) \to \Perf(Z_2)$ preserve perfect complexes. Combined with derived base change and the K\"unneth equivalence $\Perf(Z_1) \otimes_{\Perf(\mathbb{Z})} \Perf(Z_2) \to \Perf(Z_1 \times_{\mathbb{Z}} Z_2)$ \cite[Theorem~1.2, Proposition~3.9]{BZFN10}, the assignment $Z \mapsto \Perf(Z)$ and $(f, g) \mapsto \mathbf{R}g_* \circ \mathbf{L}f^*$ defines a symmetric monoidal functor
\[
    \Perf_{\mathrm{Corr}} \colon \mathrm{Corr}^{\mathrm{all},\mathrm{lci}}(\mathrm{dSch}_{\mathbb{Z}})^\otimes \longrightarrow \Catperf(\mathbb{Z})^\otimes.
\]

Via Proposition~\ref{prop:tree-envelope}(2) and \cite[Proposition~2.2.4.9]{HA}, symmetric monoidal functors out of $\Env(\Tree^\otimes)$ correspond to $\infty$-operad maps out of $\Tree^\otimes$.

\begin{theorem}\label{thm:geom-operad}
\begin{enumerate}
    \item Assigning $\underline{k} \mapsto \Mtilde_{0,k+1} = \mathrm{Spec}(U_{k+1})$ for $k \ge 2$, leaf-relabeling isomorphisms on $1$-ary corollas, and to each multi-vertex tree $T \in \Tree^\circ(\underline{k})$ the correspondence
    \[
        \prod_{v \in V(T)} \Mtilde_{0,|v|+1}
        \;\xleftarrow{\ f_T\ }\;
        D_T \times_{\Mbar_{0,k+1}} \Mtilde_{0,k+1}
        \;\xrightarrow{\ j_T\ }\;
        \Mtilde_{0,k+1},
    \]
    where $j_T$ is the pullback of $\iota_T \colon D_T \hookrightarrow \Mbar_{0,k+1}$ along $p_{k+1} \colon \Mtilde_{0,k+1} \to \Mbar_{0,k+1}$, $q_T$ is the projection onto $D_T$, and $f_T = \bigl(\prod_{v \in V(T)} s_{|v|+1}\bigr) \circ q_T$, defines a symmetric monoidal functor
    \[
        \mathcal{C}\mathrm{orr}_{\mathrm{cot}} \colon \Env(\Tree^\otimes) \longrightarrow \mathrm{Corr}^{\mathrm{all},\mathrm{lci}}(\mathrm{dSch}_{\mathbb{Z}})^\otimes.
    \]
    \item Composing $\mathcal{C}\mathrm{orr}_{\mathrm{cot}}$ with $\Uloc \circ \Perf_{\mathrm{Corr}}$ induces an $\infty$-operad map
    \[
        F_{\mathrm{cot}} \colon \Tree^\otimes \longrightarrow \CC_{\mathrm{nc}}^\otimes,
        \qquad
        F_{\mathrm{cot}}(\underline{k}) = \Uloc\bigl(\Perf(U_{k+1})\bigr),
    \]
    with unital $3$-pointed component $F_{\mathrm{cot}}(\underline{2}) = \Uloc(\Perf(\mathbb{Z})) = \mathbf{1}_{\CC_{\mathrm{nc}}}$. For each $T \in \Tree^\circ(\underline{k})$, its multi-ary operation $\gamma_T$ is given by
    \[
        \gamma_T \;\simeq\; \Uloc\!\Bigl(p_{k+1}^* \circ \mathbf{R}(\iota_T)_* \circ \bigotimes_{v \in V(T)} \mathbf{L}s_{|v|+1}^*\Bigr).
    \]
    \item Let $F_{\mathrm{base}} \colon \Tree^\otimes \to \CC_{\mathrm{nc}}^\otimes$ be the smooth base operad map sending $\underline{k} \mapsto \Uloc(\Perf(\Mbar_{0,k+1}))$ and $T \mapsto \Uloc(\mathbf{R}(\iota_T)_*)$. The zero-section correspondences $\Mtilde_{0,m} \xleftarrow{s_m} \Mbar_{0,m} \xrightarrow{\mathrm{id}} \Mbar_{0,m}$ induce a morphism of $\infty$-operads
    \[
        \sigma \colon F_{\mathrm{cot}} \longrightarrow F_{\mathrm{base}}
    \]
    acting on colors by $\Uloc(\mathbf{L}s_{k+1}^*) \colon \Uloc(\Perf(U_{k+1})) \to \Uloc(\Perf(\Mbar_{0,k+1}))$.
\end{enumerate}
\end{theorem}
\begin{proof}
Since $\iota_T \colon D_T \hookrightarrow \Mbar_{0,k+1}$ is a regular closed immersion of smooth $\mathbb{Z}$-schemes and $p_{k+1}$ is flat, the ordinary fiber product $W_T = D_T \times_{\Mbar_{0,k+1}} \Mtilde_{0,k+1}$ coincides with the derived fiber product, and $j_T \colon W_T \hookrightarrow \Mtilde_{0,k+1}$ is a proper quasi-smooth closed immersion. To verify~(1), let $\mathrm{Corr}^{\mathrm{all},\mathrm{lci}}_{\mathrm{Tor}}(\mathrm{Sch}_{\mathbb{Z}})^\otimes \hookrightarrow \mathrm{Corr}^{\mathrm{all},\mathrm{lci}}(\mathrm{dSch}_{\mathbb{Z}})^\otimes$ denote the symmetric monoidal $(2,1)$-subcategory of ordinary $\mathbb{Z}$-schemes and proper local complete intersection spans that are Tor-independent \cite[Part~III, Chapter~7]{GR17}. For each $1$-ary leaf relabeling and each multi-vertex tree $T$, the right leg $j_T \colon W_T \to \Mtilde_{0,k+1}$ is a monomorphism in $\mathrm{Sch}_{\mathbb{Z}}$, being an isomorphism when $|V(T)| = 1$ and a closed immersion when $|V(T)| \ge 2$; hence, each span $(f_T, j_T)$ has trivial automorphism group over $\bigl(\prod_{v \in V(T)} \Mtilde_{0,|v|+1}\bigr) \times \Mtilde_{0,k+1}$, and the mapping groupoids among such spans are $0$-truncated. Since $\Env(\Tree)$ is a $1$-category and pullback squares in $\mathrm{Sch}_{\mathbb{Z}}$ are determined up to unique isomorphism by their universal property, the pentagon, unit, and symmetry coherence $2$-isomorphisms for a symmetric monoidal pseudofunctor $\Env(\Tree) \to \mathrm{Corr}^{\mathrm{all},\mathrm{lci}}_{\mathrm{Tor}}(\mathrm{Sch}_{\mathbb{Z}})$ hold uniquely once we check that for any vertex substitution $T \circ \{S_w\}_{w \in V(T)}$ in $\mathbf{Tree}$, the Tor-independent fiber product of the spans for $\{S_w\}_{w \in V(T)}$ and the span for $T$ coincides with the span for $T \circ \{S_w\}$.

Partition $V(T) = V_1 \sqcup V_{\ge 2}$ into vertices with $|V(S_w)| = 1$, where the $S_w$-span is an isomorphism, and vertices with $|V(S_w)| \ge 2$. For each $w \in V_{\ge 2}$, the right leg $j_{S_w} \colon W_{S_w} \hookrightarrow \Mtilde_{0,|w|+1}$ is pulled back from $\iota_{S_w} \colon D_{S_w} \hookrightarrow \Mbar_{0,|w|+1}$ along $p_{|w|+1}$, while the $w$-component of $f_T$ factors through $s_{|w|+1} \colon \Mbar_{0,|w|+1} \hookrightarrow \Mtilde_{0,|w|+1}$. Since $p_{|w|+1} \circ s_{|w|+1} = \mathrm{id}_{\Mbar_{0,|w|+1}}$, associativity of derived pullbacks gives
\[
    W_{S_w} \times^{\mathbf{L}}_{\Mtilde_{0,|w|+1}} \Mbar_{0,|w|+1}
    \;\simeq\;
    D_{S_w} \times^{\mathbf{L}}_{\Mbar_{0,|w|+1}} \bigl(\Mtilde_{0,|w|+1} \times^{\mathbf{L}}_{\Mtilde_{0,|w|+1}} \Mbar_{0,|w|+1}\bigr)
    \;\simeq\;
    D_{S_w},
\]
which is concentrated in degree $0$. Taking the product over all $w \in V(T)$ and pulling back along $q_T \colon W_T \to D_T = \prod_{w \in V(T)} \Mbar_{0,|w|+1}$ gives
\begin{align*}
    \Bigl(\prod_{w \in V_{\ge 2}} D_{S_w} \times \prod_{w \in V_1} \Mbar_{0,|w|+1}\Bigr) \times_{\Mbar_{0,k+1}} \Mtilde_{0,k+1}
    &= D_{T \circ \{S_w\}} \times_{\Mbar_{0,k+1}} \Mtilde_{0,k+1} \\
    &= W_{T \circ \{S_w\}},
\end{align*}
matching both $f_{T \circ \{S_w\}}$ and $j_{T \circ \{S_w\}}$.

For~(2), flat base change for the cartesian square defining $W_T$ gives $\mathbf{R}(j_T)_* \circ \mathbf{L}q_T^* \simeq p_{k+1}^* \circ \mathbf{R}(\iota_T)_*$, so $\Perf_{\mathrm{Corr}}$ sends $(f_T, j_T)$ to $p_{k+1}^* \circ \mathbf{R}(\iota_T)_* \circ \bigotimes_v \mathbf{L}s_{|v|+1}^*$. For~(3), composing $(f_T, j_T)$ on the right with $(s_{k+1}, \mathrm{id})$ again uses $p_{k+1} \circ s_{k+1} = \mathrm{id}$ to collapse $W_T \times^{\mathbf{L}}_{\Mtilde_{0,k+1}} \Mbar_{0,k+1} \simeq D_T$, agreeing with composing $\iota_T$ on the left with $\prod_v s_{|v|+1}$.
\end{proof}

\begin{remark}\label{rem:cotangent-retention}
Since $\mathbf{L}s_m^* \circ p_m^* \simeq \mathrm{id}_{\Perf(\Mbar_{0,m})}$ by Lemma~\ref{lem:unital-gen}, the induced pullback maps $\Uloc(p_{k+1}^*)$ from $\Uloc(\Perf(\Mbar_{0,k+1}))$ to $\Uloc(\Perf(U_{k+1}))$ satisfy $\gamma_T \circ \bigotimes_{v \in V(T)} \Uloc(p_{|v|+1}^*) \simeq \Uloc(p_{k+1}^*) \circ \Uloc(\mathbf{R}(\iota_T)_*)$ and therefore define a section $\rho \colon F_{\mathrm{base}} \to F_{\mathrm{cot}}$ of $\sigma \colon F_{\mathrm{cot}} \to F_{\mathrm{base}}$ as a morphism of $\infty$-operads. Hence, prior to $\AAf^1$-localization, the cotangent Arnold spectrum splits in $\CC_{\mathrm{nc}}$ as a direct sum
\[
    \ARN^{\mathrm{cot}}(n) \;\simeq\; \ARN^{\mathrm{base}}(n) \;\oplus\; \operatorname{fib}(\sigma_n).
\]
Writing $\mathcal{K}_m = \operatorname{fib}\bigl(\Uloc(\mathbf{L}s_m^*) \colon \Uloc(\Perf(U_m)) \to \Uloc(\Perf(\Mbar_{0,m}))\bigr)$ for the cotangent summand, the fiber $\operatorname{fib}(\sigma_n)$ retains the square-zero data on each vertex and corolla, evaluating to $\Sigma\mathcal{K}_4$ at $n = 4$, to $\Sigma\mathcal{K}_5 \oplus \Sigma^2\mathcal{K}_4^{\oplus 10}$ at $n = 5$, and acquiring mixed terms such as $\Sigma\mathcal{K}_4 \otimes \ARN^{\mathrm{base}}(4)$ for $n \ge 6$. In the logarithmic variant at $n = 4$, the boundary map $\gamma_{T_{ab}}$ lands in $p_4^*\OO_x$ inside $\Perf(U_4^{\log}) \simeq \Perf(B_4^{\mathrm{op}})$, leaving the $8$-dimensional square-zero radical $J_4 \subset B_4$ of Proposition~\ref{prop:deg4-kronecker}(1) intact inside $\operatorname{fib}(\sigma_4^{\log})$ and detectable on $\mathrm{HH}_{\ge 1}$ prior to applying $L_{\AAf^1}$ or $\mathrm{HP}_k$, while the smooth base factor $\ARN^{\mathrm{base}}(n)$ carries the algebra of global logarithmic forms and the cooperadic realizations of Theorem~\ref{thm:realization}(2) and Section~\ref{sec:computations}.
\end{remark}

\subsection{\texorpdfstring{$\AAf^1$}{A1}-localization and Hochschild realization of global logarithmic forms}\label{subsec:realization}
Applying Construction~\ref{const:arnold-spectrum} to $F_{\mathrm{cot}}$ and $F_{\mathrm{base}}$ defines the \emph{cotangent Arnold spectrum}
\[
    \ARN^{\mathrm{cot}}(n) = \Sigma\,\operatorname{cofib}\!\Bigl(\colim_{T \in \Tree^\circ(n)} F_{\mathrm{cot},n}(T) \longrightarrow F_{\mathrm{cot},n}(\tau_n)\Bigr)
\]
and the base spectrum $\ARN^{\mathrm{base}}(n)$ in $\CC_{\mathrm{nc}}$, together with the morphism $\sigma_n \colon \ARN^{\mathrm{cot}}(n) \to \ARN^{\mathrm{base}}(n)$ induced by Theorem~\ref{thm:geom-operad}(3). Prior to $\AAf^1$-localization, $\ARN^{\mathrm{cot}}(n)$ retains the square-zero cotangent summand $\Omega^1_{\Mbar_{0,n}}$ on $F_{\mathrm{cot},n}(\tau_n) = \Uloc(\Perf(U_n))$, and $\Omega^1_{\Mbar_{0,|v|+1}}$ on each boundary vertex in $\Tree^\circ(n)$, which is detected by Hochschild homology $\mathrm{HH}$.

Let $L_{\AAf^1} \colon \CC_{\mathrm{nc}} \to L_{\AAf^1}\CC_{\mathrm{nc}}$ denote the Bousfield localization of $\CC_{\mathrm{nc}}$ that inverts the projection morphisms $\Uloc(\mathcal{A}) \to \Uloc\bigl(\mathcal{A} \otimes_{\Perf(\mathbb{Z})} \Perf(\mathbb{Z}[t])\bigr)$ for all $\mathcal{A} \in (\Catperf(\mathbb{Z}))^\omega$; the K\"unneth equivalence \cite[Theorem~1.2, Proposition~3.9]{BZFN10} implies that $L_{\AAf^1}$ inverts $\Uloc(\Perf(Z)) \to \Uloc(\Perf(Z \times \AAf^1_{\mathbb{Z}}))$ for any quasi-compact separated derived $\mathbb{Z}$-scheme $Z$.

\begin{theorem}\label{thm:realization}
\begin{enumerate}
    \item For each $m \ge 3$, the zero section $s_m \colon \Mbar_{0,m} \to \Mtilde_{0,m}$ and projection $p_m \colon \Mtilde_{0,m} \to \Mbar_{0,m}$ are mutually inverse $\AAf^1$-homotopy equivalences over $\mathrm{Spec}\,\mathbb{Z}$. Hence, the augmentation $\sigma_n$ becomes an equivalence after $\AAf^1$-localization for each $n \ge 3$:
    \[
        L_{\AAf^1}(\sigma_n) \colon L_{\AAf^1}\bigl(\ARN^{\mathrm{cot}}(n)\bigr) \longrightarrow L_{\AAf^1}\bigl(\ARN^{\mathrm{base}}(n)\bigr).
    \]
    \item Let $k$ be a field of characteristic $0$, and write $\sigma_{n,k} \colon \ARN^{\mathrm{cot},k}(n) \to \ARN^{\mathrm{base},k}(n)$ for the morphism obtained after base change to $\mathrm{Spec}\,k$. Periodic cyclic homology $\mathrm{HP}_k \colon \CC_{\mathrm{nc},k} \to \mathrm{Mod}_{k((u))}$ sends $\sigma_{n,k}$ to an equivalence
    \[
        \mathrm{HP}_k\bigl(\ARN^{\mathrm{cot},k}(n)\bigr) \longrightarrow \mathrm{HP}_k\bigl(\ARN^{\mathrm{base},k}(n)\bigr),
    \]
    with $\mathrm{HP}_k\bigl(\ARN^{\mathrm{base},k}(n)\bigr) \simeq \mathrm{HH}_k\bigl(\ARN^{\mathrm{base},k}(n)\bigr) \otimes_k k((u))$, and as $\mathfrak{S}_{n-1}$-modules, $k$-linear Hochschild homology $\mathrm{HH}_k \colon \CC_{\mathrm{nc},k} \to \mathrm{Mod}_k$ satisfies, for each $n \ge 3$ and each $p \ge 0$,
    \begin{align*}
        \pi_{p+1}\,\mathrm{HH}_k\bigl(\ARN^{\mathrm{base},k}(n)\bigr)
        &\cong H^p(\Mopen_{0,n}; k)
        \;\cong\; H^0\bigl(\Mbar_{0,n,k}, \Omega^p_{\Mbar_{0,n,k}}(\log D)\bigr) \\
        &\cong \bigl(\Arn_{n-1} \otimes_{\mathbb{Z}} k \big/ (\omega_{12})\bigr)^p.
    \end{align*}
\end{enumerate}
\end{theorem}
\begin{proof}
For~(1), define a morphism of quasi-coherent $\OO_{\Mbar_{0,m}}$-algebras
\[
    h_m^\sharp \colon U_m = \OO_{\Mbar_{0,m}} \oplus \Omega^1_{\Mbar_{0,m}} \longrightarrow U_m \otimes_{\mathbb{Z}} \mathbb{Z}[t],
    \qquad
    (f, \omega) \longmapsto (f, t\omega).
\]
Since $(\Omega^1_{\Mbar_{0,m}})^2 = 0$, we have $(t\omega_1)(t\omega_2) = 0$. Thus, $h_m^\sharp$ is a well-defined ring homomorphism defining an $\AAf^1$-homotopy $h_m \colon \Mtilde_{0,m} \times \AAf^1_{\mathbb{Z}} \to \Mtilde_{0,m}$ whose evaluation at $t = 1$ is $\mathrm{id}_{\Mtilde_{0,m}}$ and whose evaluation at $t = 0$ is $s_m \circ p_m$. Together with $p_m \circ s_m = \mathrm{id}_{\Mbar_{0,m}}$, this exhibits $\Uloc(\mathbf{L}s_m^*)$ as an equivalence in $L_{\AAf^1}\CC_{\mathrm{nc}}$ for each $m \ge 3$. Since $L_{\AAf^1}$ preserves colimits and tensor products, $L_{\AAf^1}(\sigma_n)$ is an equivalence on each term of the relative colimit defining $\ARN^{\mathrm{cot}}(n)$.

For (2), since $\epsilon_{m,k} \colon U_{m,k} \to \OO_{\Mbar_{0,m,k}}$ is a nilpotent extension of $\OO_{\Mbar_{0,m,k}}$-algebras in characteristic $0$, Goodwillie's theorem \cite[Theorem~II.5.1]{Goo85}, applied Zariski-locally and glued via localization excision for $\mathrm{HP}_k$ \cite[Section~8.1]{BGT13}, implies that $\mathrm{HP}_k(\mathbf{L}s_{m,k}^*)$ is an equivalence for each $m \ge 3$. Hence, $\mathrm{HP}_k(\sigma_{n,k}) \colon \mathrm{HP}_k(\ARN^{\mathrm{cot},k}(n)) \to \mathrm{HP}_k(\ARN^{\mathrm{base},k}(n))$ is an equivalence.

To evaluate $\mathrm{HH}_k\bigl(\ARN^{\mathrm{base},k}(n)\bigr)$, we apply $\mathrm{HH}_k$ to the internal-edge filtration of Theorem~\ref{thm:bar-equiv}(2) and analyze the resulting Mayer--Vietoris complex. For each $T \in \Tree(n)$, the smooth projective stratum $D_{T,k} = \prod_{v \in V(T)} \Mbar_{0,|v|+1,k}$ has dimension $d - p$, where $d = n - 3$ and $p = |E_{\mathrm{int}}(T)|$. By Keel \cite[Theorem~1]{Kee92}, the cycle class map $A^*(D_{T,k}) \otimes_{\mathbb{Z}} k \to H^{2*}(D_{T,k}; k)$ is an isomorphism and $H^q(D_{T,k}, \Omega^r_{D_{T,k}}) = 0$ for $q \neq r$. By the Hochschild--Kostant--Rosenberg theorem, $\mathrm{HH}_q(\Perf(D_{T,k})) = 0$ for all $q \neq 0$, and the Todd-twisted HKR map $\mathrm{I}^{\mathrm{td}}_{D_{T,k}} = \mathrm{I}^{\mathrm{HKR}}_{D_{T,k}} \cdot \mathrm{td}(D_{T,k})$ gives an isomorphism
\[
    \mathrm{HH}_0\bigl(\Perf(D_{T,k})\bigr) \longrightarrow \bigoplus_{r=0}^{d-p} H^r(D_{T,k}, \Omega^r_{D_{T,k}}) \;\cong\; H^{2*}(D_{T}; k),
\]
under which Connes' $B$-operator vanishes, giving $\mathrm{HP}_k \simeq \mathrm{HH}_k \otimes_k k((u))$. Since the Chern character $\mathrm{ch} \colon K_0(D_{T,k}) \otimes_{\mathbb{Z}} k \to H^{2*}(D_T; k)$ is an isomorphism and factors as the Dennis trace $K_0(D_{T,k}) \otimes_{\mathbb{Z}} k \to \mathrm{HH}_0(\Perf(D_{T,k}))$ followed by $\mathrm{I}^{\mathrm{HKR}}_{D_{T,k}}$ \cite[Section~6]{HSS17}, the Dennis trace is an isomorphism on each stratum $D_{T,k}$. By naturality of the Dennis trace with respect to $\mathbf{R}(\iota_e)_*$ and the Grothendieck--Riemann--Roch theorem \cite[Theorem~15.2]{FultonIT}, the isomorphism $\mathrm{I}^{\mathrm{td}}$ identifies $\mathrm{HH}_0(\mathbf{R}(\iota_e)_*)$ in each degree with the Gysin pushforward $\iota_{e,*}^{\mathrm{Gysin}} \colon H^{2r}(D_T; k)(-1) \to H^{2r+2}(D_{T/e}; k)$; compare \cite{MR4219217}.

Since $\mathrm{HH}_q(\Perf(D_{T,k})) = 0$ for $q \neq 0$, applying the colimit-preserving functor $\mathrm{HH}_k$ to the filtration of Theorem~\ref{thm:bar-equiv}(2) concentrates $\mathrm{HH}_k\bigl(\operatorname{gr}_p \ARN^{\mathrm{base},k}(n)\bigr)$ in homological degree $p + 1$; the resulting $E^1$-page sits on a single row and degenerates at $E^2$. Thus $\mathrm{HH}_k\bigl(\Sigma^{-1}\ARN^{\mathrm{base},k}(n)\bigr)$ is represented by the chain complex $C_\bullet$ with
\[
    C_p = \bigoplus_{|E_{\mathrm{int}}(T)| = p} H^{2*}(D_T; k) \qquad (0 \le p \le d),
\]
and Gysin differentials $d_p = \sum_e \pm \iota_{e,*}^{\mathrm{Gysin}}$. Since each stratum $D_T$ and inclusion $\iota_e$ is defined over $\mathbb{Q}$, we have $C_\bullet = C_{\bullet,\mathbb{Q}} \otimes_{\mathbb{Q}} k$; we therefore reduce to $k = \mathbb{Q}$ and extend scalars to $\mathbb{C}$ to track Deligne's mixed Hodge weights \cite[Section~3.2]{Del71}; Poincar\'e duality on the $(d - p)$-dimensional smooth projective variety $D_T$ combined with the $(-p)$ Tate twist matching the $(-1)$ twist of each codimension-$1$ Gysin pushforward then gives an isomorphism $H^{2(d-p-m)}(D_T; k)(-p) \to H_{2m}(D_T; k)(-d)$ of pure weight $2d - 2m$. Hence, $C_\bullet$ splits as $C_\bullet = \bigoplus_{m=0}^d C_\bullet^{(m)}$ with
\[
    C_p^{(m)} = \bigoplus_{|E_{\mathrm{int}}(T)| = p} H_{2m}(D_T; k)(-d),
\]
and $d_p$ becomes the homology pushforward along $D_T \hookrightarrow D_{T/e}$. Since $\{D_T\}_{T \in \Tree^\circ(n)}$ is the full intersection poset of the closed cover of $D = \bigcup D_i$ and $H_{\mathrm{odd}}(D_T) = 0$, the Mayer--Vietoris spectral sequence for $D$ has vanishing $d^2$ by parity and vanishing $d^r$ for $r \ge 3$ by purity of the Hodge weight $2d - 2m$ on $H_{2m}(D_T)(-d)$ \cite[Corollaire~1.2.10, Section~3.2.15]{Del71}, giving $H_p(C_{\bullet > 0}^{(m)}) \cong \operatorname{Gr}^W_{2d - 2m}\bigl(H_{2m+p-1}(D; k)(-d)\bigr)$ for $p \ge 1$. Applying the exact functor $\operatorname{Gr}^W_{2d - 2m}$ \cite[Th\'eor\`eme~2.3.5]{Del71} to the $(-d)$-twisted long exact homology sequence of the pair $(\Mbar_{0,n}, D)$, where $\operatorname{Gr}^W_{2d - 2m}\bigl(H_{2m+q}(\Mbar_{0,n}; k)(-d)\bigr)$ equals $C_0^{(m)}$ for $q = 0$ and vanishes by purity of weight $2d - 2m - q$ for all $q \neq 0$, and applying Poincar\'e--Lefschetz duality $H_{2m+p}(\Mbar_{0,n}, D)(-d) \cong H^{2d - 2m - p}(\Mopen_{0,n}; k)$ gives
\[
    H_p\bigl(C_\bullet^{(m)}\bigr) \;\cong\; \operatorname{Gr}^W_{2d - 2m} H^{2d - 2m - p}(\Mopen_{0,n}; k) \qquad (0 \le p \le d).
\]
By Section~\ref{subsec:log-forms}, $H^q(\Mopen_{0,n}; \mathbb{C})$ is pure of Hodge type $(q,q)$ and weight $2q$. Thus the graded piece $\operatorname{Gr}^W_{2d - 2m} H^{2d - 2m - p}(\Mopen_{0,n})$ vanishes unless $2d - 2m = 2(2d - 2m - p)$, that is, $p = d - m$, where it equals $H^p(\Mopen_{0,n}; k)$. Summing over $m$ implies
\[
    \pi_{p+1}\,\mathrm{HH}_k\bigl(\ARN^{\mathrm{base},k}(n)\bigr) \;\cong\; H_p(C_\bullet) \;=\; H_p\bigl(C_\bullet^{(d-p)}\bigr) \;\cong\; H^p(\Mopen_{0,n}; k),
\]
which combines with Propositions~\ref{prop:arnold-M0n} and~\ref{prop:log-arnold}. Combined with Theorem~\ref{thm:cotangent-n4}, this proves Theorem~\ref{thm:main-realization}.
\end{proof}

For $k = \mathbb{C}$, Theorem~\ref{thm:realization}(2) recovers the algebra of global logarithmic forms of Proposition~\ref{prop:log-arnold} with Poincar\'e polynomial $\prod_{j=2}^{n-2}(1 + jt)$, and the dual cooperad structure of Proposition~\ref{prop:koszul-atomic}(1) induces the shuffle relations on iterated integrals.

\begin{remark}\label{rem:log-unitalization}
The proofs of Lemma~\ref{lem:unital-gen}, Theorem~\ref{thm:geom-operad}, and Theorem~\ref{thm:realization} depend only on $U_m$ being a split square-zero $\OO_{\Mbar_{0,m}}$-algebra that is locally free of finite rank and therefore hold verbatim for the logarithmic split square-zero extension $U_m^{\log} = \OO_{\Mbar_{0,m}} \oplus \Omega^1_{\Mbar_{0,m}}(\log D_m)$ with $\Mtilde_{0,m}^{\log} = \mathrm{Spec}_{\Mbar_{0,m}}(U_m^{\log})$. In particular, the correspondence construction defines an $\infty$-operad map $F_{\mathrm{cot}}^{\log} \colon \Tree^\otimes \to \CC_{\mathrm{nc}}^\otimes$ with $F_{\mathrm{cot}}^{\log}(\underline{k}) = \Uloc(\Perf(U_{k+1}^{\log}))$, together with a comparison morphism $\sigma_n^{\log} \colon \ARN^{\mathrm{cot},\log}(n) \to \ARN^{\mathrm{base}}(n)$ inverted by $L_{\AAf^1}$ and, in characteristic $0$, by $\mathrm{HP}_k$.
\end{remark}

\section{Low-degree computations and polylogarithmic functional equations}\label{sec:computations}

This section computes the logarithmic Arnold spectrum in degrees $n = 4, 5, 6$ and derives polylogarithmic functional equations from boundary tree posets. Section~\ref{subsec:deg4} describes $\Perf(U_4^{\log})$ via a $12$-dimensional split square-zero extension of the Kronecker quiver algebra in Proposition~\ref{prop:deg4-kronecker} and determines the generator $\kappa_4 \in \Lambda^2 M_4$ in Lemma~\ref{lem:n4-steinberg}. Section~\ref{subsec:deg5} evaluates $\ARN^{\mathrm{cot},k}(5)$ over the subdivided Petersen graph $|\Tree^\circ(5)|$ in Proposition~\ref{prop:deg5-petersen} and proves the $5$-term relation in $\Lambda^2 M_5$ together with the functional equations for the Rogers and Bloch--Wigner dilogarithms in Theorem~\ref{thm:five-term} and Corollary~\ref{cor:5term}. Section~\ref{subsec:deg6} decomposes $\ARN^{\mathrm{cot},k}(6)$ over $\Tree^\circ(6)$ and resolves the quadratic Arnold relation module $\mathcal{S}_6^{(2)}$ over $\mathbb{Z}$ by the chain complex of $\Delta^5$ in Proposition~\ref{prop:deg6-bypass}. Section~\ref{subsec:coalgebra-22term} constructs a surjective Lie coalgebra morphism from cyclic corollas onto $G(F) \otimes_{\mathbb{Q}} k$ in Proposition~\ref{prop:gravity-lie} and recovers $B_3(F) \otimes_{\mathbb{Z}} k$ and the $22$-term relation in Corollary~\ref{cor:22term}.

Fix a field $k$ of characteristic $0$ and let $U_m^{\log} = \OO_{\Mbar_{0,m}} \oplus \Omega^1_{\Mbar_{0,m}}(\log D_m)$ be the split square-zero extension of Remark~\ref{rem:log-unitalization}. We write $\Perf(U_m^{\log})$ for $\Uloc(\Perf(U_{m,k}^{\log})) \in \CC_{\mathrm{nc},k} = \Mloc(k)$ and $\ARN^{\mathrm{cot},k}(n)$ for the base-changed logarithmic Arnold spectrum $\ARN^{\mathrm{cot},\log,k}(n)$.

\subsection{Degree \texorpdfstring{$n=4$}{n=4}: the discrete poset \texorpdfstring{$\Tree^\circ(4)$}{Tree(4)} and the square-zero extension of the Kronecker algebra}\label{subsec:deg4}
For $n = 4$, the boundary poset $\Tree^\circ(4) = \{T_{12}, T_{13}, T_{23}\}$ is discrete, consisting of the three binary trees corresponding to the boundary divisor $D_4 = \{0, 1, \infty\} \subset \Mbar_{0,4} \simeq \PP^1_k$. Since each vertex of a binary tree has arity $2$ and $U_3^{\log} = k$, the relative colimit of Construction~\ref{const:arnold-spectrum} reduces to the single cofiber sequence
\begin{equation}\label{eq:arn4-cofib}
    \Sigma\Perf(k)^{\oplus 3} \xrightarrow{\ \Sigma\alpha_4\ } \Sigma\Perf(U_4^{\log}) \longrightarrow \ARN^{\mathrm{cot},k}(4).
\end{equation}

The logarithmic thickening $U_4^{\log} = \OO_{\PP^1} \oplus \Omega^1_{\PP^1}(\log D_4) \simeq \OO_{\PP^1} \oplus \OO_{\PP^1}(1)$ admits a finite-dimensional presentation via Beilinson's exceptional collection $\langle \OO_{\PP^1}, \OO_{\PP^1}(1) \rangle$ \cite[Theorem~2]{Bei78}, whose Kronecker quiver $Q_2$ has arrows $x_0, x_1 \colon 0 \to 1$ corresponding to homogeneous coordinates $X_0, X_1$ with $w = X_0/X_1$. Setting $\widetilde{\mathcal{E}}_i = p_4^*\OO_{\PP^1}(i)$ for $i = 0, 1$, Lemma~\ref{lem:unital-gen} and Remark~\ref{rem:log-unitalization} give $\Perf(U_4^{\log}) \simeq \Perf(B_4^{\mathrm{op}})$ for $B_4 = \mathbf{R}\mathrm{End}_{U_4^{\log}}(\widetilde{\mathcal{E}}_0 \oplus \widetilde{\mathcal{E}}_1)$.

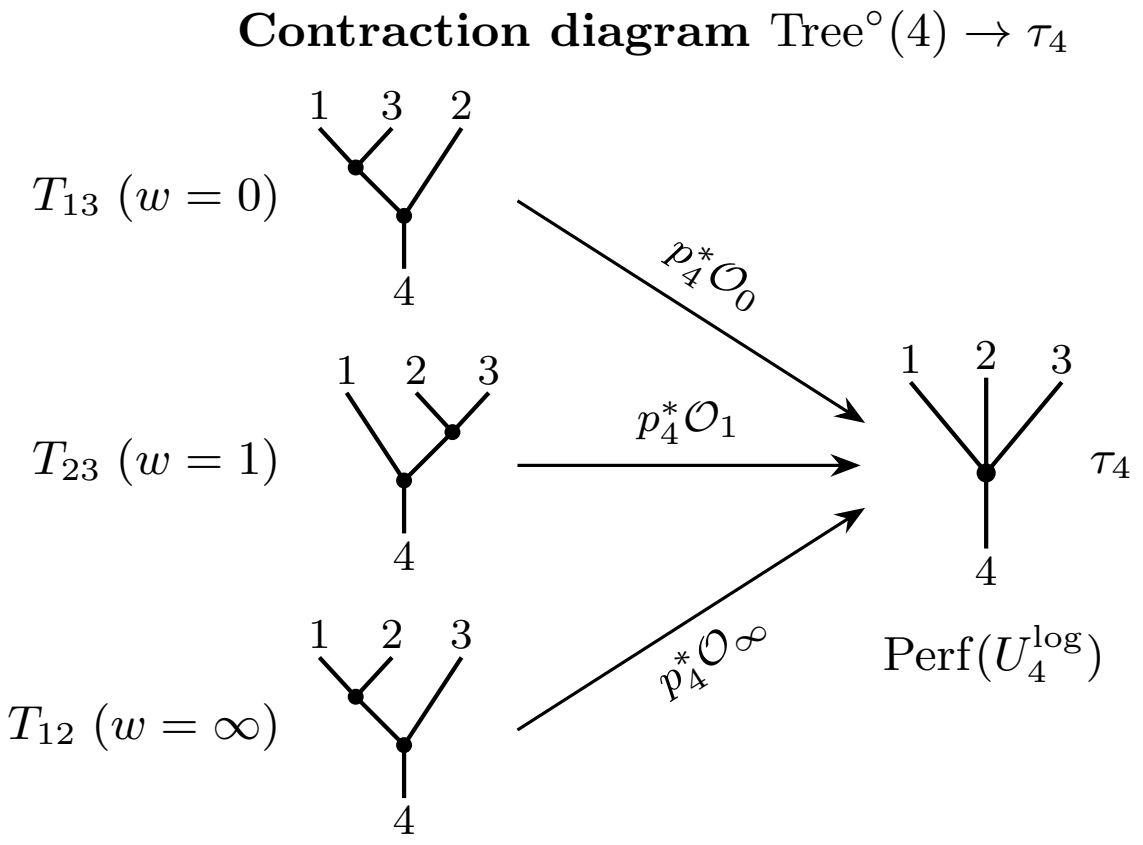
\begin{figure}[htbp]
\centering
\begin{tikzpicture}[>=Stealth, font=\small]
    \node[font=\footnotesize\bfseries] at (1.65, 3.05) {Contraction diagram $\Tree^\circ(4) \to \tau_4$};

    \begin{scope}[shift={(0, 1.85)}]
        \draw[thick] (0, -0.35) -- (0, 0);
        \draw[thick] (0, 0) -- (-0.32, 0.32);
        \draw[thick] (0, 0) -- (0.38, 0.58);
        \draw[thick] (-0.32, 0.32) -- (-0.56, 0.58);
        \draw[thick] (-0.32, 0.32) -- (-0.08, 0.58);
        \filldraw (0,0) circle (1.3pt) (-0.32,0.32) circle (1.3pt);
        \node[above, inner sep=1.5pt, font=\scriptsize] at (-0.56, 0.58) {$1$};
        \node[above, inner sep=1.5pt, font=\scriptsize] at (-0.08, 0.58) {$3$};
        \node[above, inner sep=1.5pt, font=\scriptsize] at (0.38, 0.58) {$2$};
        \node[below, inner sep=1.5pt, font=\scriptsize] at (0, -0.35) {$4$};
        \node[left, font=\footnotesize] at (-0.68, 0.12) {$T_{13}\; (w=0)$};
    \end{scope}

    \begin{scope}[shift={(0, 0.1)}]
        \draw[thick] (0, -0.35) -- (0, 0);
        \draw[thick] (0, 0) -- (-0.38, 0.58);
        \draw[thick] (0, 0) -- (0.32, 0.32);
        \draw[thick] (0.32, 0.32) -- (0.08, 0.58);
        \draw[thick] (0.32, 0.32) -- (0.56, 0.58);
        \filldraw (0,0) circle (1.3pt) (0.32,0.32) circle (1.3pt);
        \node[above, inner sep=1.5pt, font=\scriptsize] at (-0.38, 0.58) {$1$};
        \node[above, inner sep=1.5pt, font=\scriptsize] at (0.08, 0.58) {$2$};
        \node[above, inner sep=1.5pt, font=\scriptsize] at (0.56, 0.58) {$3$};
        \node[below, inner sep=1.5pt, font=\scriptsize] at (0, -0.35) {$4$};
        \node[left, font=\footnotesize] at (-0.68, 0.12) {$T_{23}\; (w=1)$};
    \end{scope}

    \begin{scope}[shift={(0, -1.65)}]
        \draw[thick] (0, -0.35) -- (0, 0);
        \draw[thick] (0, 0) -- (-0.32, 0.32);
        \draw[thick] (0, 0) -- (0.38, 0.58);
        \draw[thick] (-0.32, 0.32) -- (-0.56, 0.58);
        \draw[thick] (-0.32, 0.32) -- (-0.08, 0.58);
        \filldraw (0,0) circle (1.3pt) (-0.32,0.32) circle (1.3pt);
        \node[above, inner sep=1.5pt, font=\scriptsize] at (-0.56, 0.58) {$1$};
        \node[above, inner sep=1.5pt, font=\scriptsize] at (-0.08, 0.58) {$2$};
        \node[above, inner sep=1.5pt, font=\scriptsize] at (0.38, 0.58) {$3$};
        \node[below, inner sep=1.5pt, font=\scriptsize] at (0, -0.35) {$4$};
        \node[left, font=\footnotesize] at (-0.68, 0.12) {$T_{12}\; (w=\infty)$};
    \end{scope}

    \begin{scope}[shift={(3.85, 0.1)}]
        \draw[thick] (0, -0.45) -- (0, 0.05);
        \draw[thick] (0, 0.05) -- (-0.50, 0.65);
        \draw[thick] (0, 0.05) -- (0, 0.68);
        \draw[thick] (0, 0.05) -- (0.50, 0.65);
        \filldraw (0, 0.05) circle (1.6pt);
        \node[above, inner sep=1.5pt, font=\scriptsize] at (-0.50, 0.65) {$1$};
        \node[above, inner sep=1.5pt, font=\scriptsize] at (0, 0.68) {$2$};
        \node[above, inner sep=1.5pt, font=\scriptsize] at (0.50, 0.65) {$3$};
        \node[below, inner sep=1.5pt, font=\scriptsize] at (0, -0.45) {$4$};
        \node[right, font=\footnotesize] at (0.55, 0.1) {$\tau_4$};
        \node[below, font=\footnotesize] at (0.05, -0.82) {$\Perf(U_4^{\log})$};
    \end{scope}

    \draw[->, semithick] (0.75, 1.95) -- node[above, sloped, font=\scriptsize] {$p_4^*\OO_0$} (3.05, 0.48);
    \draw[->, semithick] (0.75, 0.20) -- node[above, font=\scriptsize] {$p_4^*\OO_1$} (3.02, 0.20);
    \draw[->, semithick] (0.75, -1.55) -- node[below, sloped, font=\scriptsize] {$p_4^*\OO_\infty$} (3.05, -0.08);
\end{tikzpicture}
\caption{Edge contractions from the discrete boundary poset $\Tree^\circ(4) = \{T_{13}, T_{23}, T_{12}\}$, evaluating to $\Perf(k)^{\oplus 3}$, into the $4$-corolla $\tau_4$ carrying $\Perf(U_4^{\log})$, defining the degree-$4$ boundary morphism $\alpha_4$.}
\label{fig:deg4-atomic}
\end{figure}

\begin{proposition}\label{prop:deg4-kronecker}
\begin{enumerate}
    \item The endomorphism dg-algebra $B_4$ is formal and concentrated in cohomological degree $0$, isomorphic to a $12$-dimensional split square-zero extension $k[Q_2] \ltimes J_4$ with $J_4^2 = 0$. Under left-to-right path composition, $B_4^{\mathrm{op}}$ is the path algebra of the $2$-vertex quiver with forward arrows $x_0, x_1 \colon 0 \to 1$ and a backward arrow $\eta \colon 1 \to 0$ given by $\alpha = \frac{X_1\,dX_0 - X_0\,dX_1}{X_0 X_1(X_0 - X_1)} \in H^0(\PP^1, \OO(-1) \otimes \Omega^1_{\PP^1}(\log D_4)) \cong k$, subject to
    \[
        x_0 \eta x_1 = x_1 \eta x_0,
        \qquad
        \eta x_0 \eta = \eta x_1 \eta = 0.
    \]
    At each vertex $i \in \{0, 1\}$, the $2$-dimensional nilpotent loop space $e_i J_4 e_i$ agrees with $H^0(\PP^1, \Omega^1_{\PP^1}(\log D_4))$ and is spanned by $\omega_{23} = d\log(w - 1) = x_0\eta$ at $i = 0$ and $\eta x_0$ at $i = 1$, together with $\omega_{13} = d\log w = (x_0 - x_1)\eta$ at $i = 0$ and $\eta(x_0 - x_1)$ at $i = 1$.
    \item In~\eqref{eq:arn4-cofib}, the boundary morphism $\alpha_4$ sends the three binary trees $T_{13}, T_{23}, T_{12} \in \Tree^\circ(4)$ to the point modules $p_4^*\OO_x \simeq \operatorname{cofib}(\widetilde{\mathcal{E}}_0 \xrightarrow{\ell_x} \widetilde{\mathcal{E}}_1)$ for $x = 0, 1, \infty$, respectively, where $\ell_0 = x_0$, $\ell_1 = x_0 - x_1$, and $\ell_\infty = x_1$. On $\mathrm{HH}_k\bigl(\ARN^{\mathrm{base},k}(4)\bigr)$, the group $\pi_1 \cong k$ is spanned by $[1]$ and $\pi_2 \cong \ker(k^3 \xrightarrow{+} k) \cong k^2$ is spanned by $\omega_{13}$ and $\omega_{23}$, matching the Poincar\'e polynomial $1 + 2t$ of Proposition~\ref{prop:arnold-M0n}.
\end{enumerate}
\end{proposition}
\begin{proof}
By Lemma~\ref{lem:unital-gen}, Remark~\ref{rem:log-unitalization}, and $p_{4,*}p_4^*\OO(j) \cong \OO(j) \oplus \OO(j+1)$, one has
\[
    \mathbf{R}\mathrm{Hom}_{U_4^{\log}}(\widetilde{\mathcal{E}}_i, \widetilde{\mathcal{E}}_j)
    \;\simeq\;
    \mathbf{R}\mathrm{Hom}_{\PP^1_k}\bigl(\OO(i),\, p_{4,*}p_4^*\OO(j)\bigr)
    \;\simeq\;
    \mathbf{R}\Gamma\bigl(\PP^1_k,\, \OO(j-i) \oplus \OO(j-i+1)\bigr).
\]
Since $j - i \ge -1$ for $i, j \in \{0, 1\}$, all higher cohomology $H^{\ge 1}$ vanishes on both summands, so $B_4$ is formal and concentrated in degree $0$. Its four matrix blocks decompose into $k[Q_2]$ of dimension $4$ and $J_4$ of block dimensions $2, 2, 3, 1$, totaling dimension $12$. On $X_1 = 1$, the form $\alpha = X_1^{-1}\frac{dw}{w(w-1)}$ trivializes $\OO(-1) \otimes \Omega^1_{\PP^1}(\log D_4)$ globally, giving $X_0\alpha = \omega_{23}$, $(X_0 - X_1)\alpha = \omega_{13}$, and $X_0\alpha X_1 = X_1\alpha X_0$ in $\mathrm{Sym}^2 H^0(\OO(1))$, while $J_4^2 = 0$ forces $\eta x_a \eta = 0$.

For~(2), each $T \in \Tree^\circ(4)$ has $D_T = \{x\}$ and $U_3^{\log} = k$; hence, flat base change identifies $\mathbf{R}(j_T)_*\mathbf{L}f_T^*(k)$ with $p_4^*\OO_x \simeq \operatorname{cofib}(\widetilde{\mathcal{E}}_0 \xrightarrow{\ell_x} \widetilde{\mathcal{E}}_1)$. Under the Todd-twisted HKR isomorphism
\[
    \mathrm{HH}_0\bigl(\Perf(\PP^1_k)\bigr) \longrightarrow H^0(\PP^1_k, \OO) \oplus H^1(\PP^1_k, \Omega^1_{\PP^1}) \;\cong\; k \oplus k,
\]
each $\OO_x$ maps to $(0, 1)$, so $\mathrm{HH}_0(\alpha_4^{\mathrm{base}}) \colon k^3 \to k \oplus k$ is $(a_0, a_1, a_\infty) \mapsto (0, a_0 + a_1 + a_\infty)$, giving $\pi_1 \cong k$ and $\pi_2 \cong k^2$; see Figure~\ref{fig:deg4-atomic}.
\end{proof}

To study multiplicative relations on $\Mopen_{0,n}$ over $\mathbb{Z}$, set $M_n = \OO(\Mopen_{0,n,\mathbb{Z}})^\times / \{\pm 1\}$ for $n \ge 4$, and write $\mathcal{B}_p(n) = \{T \in \Tree^\circ(n) \mid |E_{\mathrm{int}}(T)| = p\}$ for the set of codimension-$p$ boundary trees. In the normalized coordinates $(0, 1, w_3, \dots, w_{n-1}, \infty)$ of Section~\ref{subsec:arnold-M0n}, the coordinate ring $\OO(\Mopen_{0,n,\mathbb{Z}})$ is the localized polynomial ring $\mathbb{Z}[w_3, \dots, w_{n-1}]\bigl[w_i^{-1}, (w_i - 1)^{-1}, (w_i - w_j)^{-1}\bigr]$, and $f \mapsto \bigl[\tfrac{1}{2\pi i}\,d\log f\bigr]$ identifies $M_n$ with $H^1(\Mopen_{0,n}; \mathbb{Z})$ by Proposition~\ref{prop:arnold-M0n}. On $\Mopen_{0,4,\mathbb{Z}}$, we pass from the coordinate $r$ of Section~\ref{subsec:unitalization} to the cross-ratio
\[
    \mathrm{cr}(y_1, y_2, y_3, y_4)
    = \frac{(y_2 - y_1)(y_4 - y_3)}{(y_3 - y_1)(y_4 - y_2)}
    = 1 - r(y_1, y_2, y_3, y_4)^{-1},
\]
identifying $\Mopen_{0,4,\mathbb{Z}}$ with $\PP^1_{\mathbb{Z}} \setminus \{0, 1, \infty\}$ so that the three $1$-edge trees $\mathcal{B}_1(4) = \{T_{12}, T_{23}, T_{13}\}$ correspond to $z = \mathrm{cr} \in \{0, 1, \infty\}$.

\begin{lemma}\label{lem:n4-steinberg}
\begin{enumerate}
    \item The abelian group $M_4 = \OO(\Mopen_{0,4,\mathbb{Z}})^\times / \{\pm 1\} \cong H^1(\Mopen_{0,4}; \mathbb{Z})$ is free of rank $2$, generated by $[z]$ and $[1 - z]$.
    \item Since $\mathcal{B}_2(4) = \emptyset$, one has $H^2(\Mopen_{0,4}; \mathbb{Z}) = 0$, so the cup product $\mu_4 \colon \Lambda^2 M_4 \to H^2(\Mopen_{0,4}; \mathbb{Z})$ vanishes and $\ker(\mu_4) = \Lambda^2 M_4$ is a free $\mathbb{Z}$-module of rank $1$ generated by the Steinberg element
    \[
        \kappa_4 = [z] \wedge [1 - z] = [r] \wedge [1 - r] \;\in\; \Lambda^2 M_4 \;\cong\; \mathbb{Z},
    \]
    on which the symmetric group $\mathfrak{S}_4$ acts via the sign character $\mathrm{sgn}_4 \colon \mathfrak{S}_4 \to \{\pm 1\}$.
\end{enumerate}
\end{lemma}
\begin{proof}
Since $\OO(\Mopen_{0,4,\mathbb{Z}}) = \mathbb{Z}[z, z^{-1}, (1 - z)^{-1}]$, unique factorization in $\mathbb{Z}[z]$ implies that $M_4$ is free of rank $2$ with basis $[z]$ and $[1 - z]$. By Poincar\'e--Lefschetz duality on $(\PP^1(\mathbb{C}), D_4(\mathbb{C}))$, one has $H^2(\Mopen_{0,4}; \mathbb{Z}) \cong H_0(\PP^1(\mathbb{C}), D_4(\mathbb{C}); \mathbb{Z})$, which vanishes by surjectivity of $\deg \colon H_0(D_4(\mathbb{C}); \mathbb{Z}) \cong \mathbb{Z}^{\mathcal{B}_1(4)} \to H_0(\PP^1(\mathbb{C}); \mathbb{Z}) \cong \mathbb{Z}$ in the relative homology sequence. Modulo $\{\pm 1\}$, the identities $z = (r - 1)/r$ and $1 - z = r^{-1}$ give $[z] \wedge [1 - z] = ([1 - r] - [r]) \wedge (-[r]) = [r] \wedge [1 - r]$. The generating transpositions $(12)$, $(23)$, and $(34)$ in $\mathfrak{S}_4$ act on $z = \mathrm{cr}(y_1, y_2, y_3, y_4)$ by $z \mapsto z/(z - 1)$, $z \mapsto z^{-1}$, and $z \mapsto z/(z - 1)$, each sending $[z] \wedge [1 - z]$ to $-[z] \wedge [1 - z]$ in $\Lambda^2 M_4$.
\end{proof}

In the perspective of the Taylor tower $\{P_w\}_{w \ge 1}$ extending $P_1$ in Proposition~\ref{prop:goodwillie-cotangent-split}, the generator $\kappa_4 \in \ker(\mu_4)$ corresponds to the weight-$2$ quadratic relation associated with the second layer beyond $P_1$, whose analytic realization gives the dilogarithm on $\Mopen_{0,4}$; see Remark~\ref{rem:paper-ii-bridge}.

\subsection{Degree \texorpdfstring{$n=5$}{n=5}: the boundary poset \texorpdfstring{$\Tree^\circ(5)$}{Tree(5)} and the \texorpdfstring{$5$}{5}-term relation}\label{subsec:deg5}
For $n = 5$, rather than passing through an exceptional collection on $\Perf(\Mbar_{0,5})$ via Orlov's blow-up formula \cite[Theorem~4.3]{Orl92}, the filtration of Theorem~\ref{thm:bar-equiv}(2) expresses $\ARN^{\mathrm{cot},k}(5)$ in terms of the bipartite poset $\Tree^\circ(5)$ and $\Perf(U_4^{\log})$. We work on $\Mopen_{0,5,\mathbb{Z}}$ in the normalized coordinates $(z_1, z_2, z_3, z_4, z_5) = (0, u, v, 1, \infty)$.

\begin{proposition}\label{prop:deg5-petersen}
\begin{enumerate}
    \item The boundary poset $\Tree^\circ(5)$ is bipartite of height $1$, formed by $10$ codimension-$1$ trees $\mathcal{B}_1(5)$, each evaluating to $\Perf(U_4^{\log})$, and $15$ binary trees $\mathcal{B}_2(5)$, each evaluating to $\Perf(k)$. Its nerve $|\Tree^\circ(5)|$ is homeomorphic to the barycentric subdivision of the Petersen graph with $10$ vertices, $15$ edges, homotopy type $\bigvee^6 S^1$, and twelve $5$-cycles corresponding to the $12$ associahedra $K_4$ tessellating $\Mbar_{0,5}(\mathbb{R})$.
    \item The object $\ARN^{\mathrm{cot},k}(5)$ is the iterated cofiber of the $3$-stage complex
    \[
        \Perf(k)^{\oplus 15} \xrightarrow{\ d_2\ } \Perf(U_4^{\log})^{\oplus 10} \xrightarrow{\ d_1\ } \Perf(U_5^{\log}),
    \]
    and the chain complex $C_\bullet = \mathrm{HH}_k(\Sigma^{-1}\ARN^{\mathrm{base},k}(5))$ splits into three weight subcomplexes:
    \begin{itemize}
        \item the subcomplex $C_\bullet^{(2)} = [0 \to 0 \to H_4(\Mbar_{0,5}; k)]$, with $\pi_1 \cong H^0(\Mopen_{0,5}; k) \cong k$;
        \item the subcomplex $C_\bullet^{(1)} = [0 \to k^{\oplus 10} \to H_2(\Mbar_{0,5}; k) \cong k^{\oplus 5}]$, exact in degree $0$ with $\pi_2 \cong H^1(\Mopen_{0,5}; k) \cong k^{\oplus 5}$;
        \item the subcomplex $C_\bullet^{(0)} = [k^{\oplus 15} \xrightarrow{\partial_{\mathrm{Pet}}} k^{\oplus 10} \xrightarrow{+} H_0(\Mbar_{0,5}; k) \cong k]$, exact in degree $1$ with $6$-dimensional cycle kernel $\pi_3 \cong H_1(\mathrm{Petersen}; k) \cong H^2(\Mopen_{0,5}; k) \cong k^{\oplus 6}$ and Poincar\'e polynomial $1 + 5t + 6t^2$.
    \end{itemize}
    \item Over $\mathbb{Z}$, the unit module $M_5 = \OO(\Mopen_{0,5,\mathbb{Z}})^\times / \{\pm 1\} \cong H^1(\Mopen_{0,5}; \mathbb{Z})$ is free of rank $5$ with basis $\{[u], [1 - u], [v], [1 - v], [v - u]\}$, so $\Lambda^2 M_5$ is free of rank $10$. Fixing an orientation on each edge $T = D_{ab} \cap D_{cd} \in \mathcal{B}_2(5)$ of the Petersen graph defines an exact sequence of free $\mathbb{Z}$-modules
    \[
        0 \longrightarrow H^2(\Mopen_{0,5}; \mathbb{Z})
          \longrightarrow \mathbb{Z}^{\mathcal{B}_2(5)}
          \xrightarrow{\ \partial_1\ } \mathbb{Z}^{\mathcal{B}_1(5)}
          \xrightarrow{\ \deg\ } \mathbb{Z}
          \longrightarrow 0,
    \]
    giving an isomorphism $H^2(\Mopen_{0,5}; \mathbb{Z}) \cong H_1(|\Tree^\circ(5)|; \mathbb{Z}) \cong \mathbb{Z}^6$. The cup-product map $\mu_5 \colon \Lambda^2 M_5 \to H^2(\Mopen_{0,5}; \mathbb{Z})$ is surjective over $\mathbb{Z}$, and its kernel $\mathcal{S}_5 = \ker(\mu_5)$ is free of rank $4$.
\end{enumerate}
\end{proposition}
\begin{proof}
By Lemma~\ref{lem:tree-poset}(2), $\mathcal{B}_1(5)$ consists of the $\binom{4}{2} + \binom{4}{3} = \binom{5}{2} = 10$ proper laminar subsets of $\underline{4}$, in bijection with the two-element subsets of $\{1,\dots,5\}$, and $\mathcal{B}_2(5)$ consists of the $15$ disjoint pairs of such two-element subsets. Thus $|\Tree^\circ(5)|$ is the subdivided Petersen graph, which is connected with Euler characteristic $10 - 15 = -5$ and therefore has homotopy type $\bigvee^6 S^1$, proving~(1). Part~(2) follows from Theorem~\ref{thm:bar-equiv}(2), Proposition~\ref{prop:koszul-atomic}(2), and Theorem~\ref{thm:realization}(2), since $\Mbar_{0,5}$ has $H_2 \cong k^{\oplus 5}$ generated surjectively by the $10$ boundary divisors \cite[Theorem~1]{Kee92} while the cellular boundary $\partial_{\mathrm{Pet}}$ of the connected Petersen graph has kernel $H_1(\mathrm{Petersen}; k)$ of dimension $6$.

For~(3), in the normalized coordinates $(0, u, v, 1, \infty)$, one has $\OO(\Mopen_{0,5,\mathbb{Z}}) = \mathbb{Z}[u, v]\bigl[u^{-1}, (1 - u)^{-1}, v^{-1}, (1 - v)^{-1}, (v - u)^{-1}\bigr]$, so unique factorization in $\mathbb{Z}[u, v]$ shows that $M_5$ is free of rank $5$ with basis $\{[u], [1 - u], [v], [1 - v], [v - u]\}$ and $\operatorname{rk}_{\mathbb{Z}} \Lambda^2 M_5 = 10$. On each component $D_S(\mathbb{C}) \cong \PP^1(\mathbb{C})$ of $D_5(\mathbb{C})$, joining a basepoint to its three double points in $\mathcal{B}_2(5)$ by an embedded $3$-star embeds $|\Tree^\circ(5)|$ as the $1$-skeleton of a CW decomposition of $D_5(\mathbb{C})$ whose ten $2$-cells attach via the contractible stars, giving $H_1(D_5(\mathbb{C}); \mathbb{Z}) \cong H_1(|\Tree^\circ(5)|; \mathbb{Z})$. In the relative homology sequence of $(\Mbar_{0,5}(\mathbb{C}), D_5(\mathbb{C}))$, the map $H_2(D_5(\mathbb{C}); \mathbb{Z}) \to H_2(\Mbar_{0,5}(\mathbb{C}); \mathbb{Z})$ is surjective and $H_1(\Mbar_{0,5}(\mathbb{C}); \mathbb{Z}) = 0$ by Theorem~\ref{thm:keel-chow}, so Poincar\'e--Lefschetz duality gives $H^2(\Mopen_{0,5}; \mathbb{Z}) \cong H_2(\Mbar_{0,5}(\mathbb{C}), D_5(\mathbb{C}); \mathbb{Z}) \cong H_1(|\Tree^\circ(5)|; \mathbb{Z})$. Since the augmented cellular chain complex $\mathbb{Z}^{\mathcal{B}_2(5)} \xrightarrow{\partial_1} \mathbb{Z}^{\mathcal{B}_1(5)} \xrightarrow{\deg} \mathbb{Z}$ of the connected Petersen graph is exact at $\mathbb{Z}^{\mathcal{B}_1(5)}$ and $\mathbb{Z}$ with $\ker(\partial_1) \cong H_1(|\Tree^\circ(5)|; \mathbb{Z}) \cong \mathbb{Z}^6$, identifying $H^2(\Mopen_{0,5}; \mathbb{Z})$ with $\ker(\partial_1)$ gives the exact sequence. By Theorem~\ref{thm:arnold} and Proposition~\ref{prop:arnold-M0n}, $\mu_5$ is surjective over $\mathbb{Z}$, so $\mathcal{S}_5 = \ker(\mu_5)$ is free of rank $10 - 6 = 4$.
\end{proof}

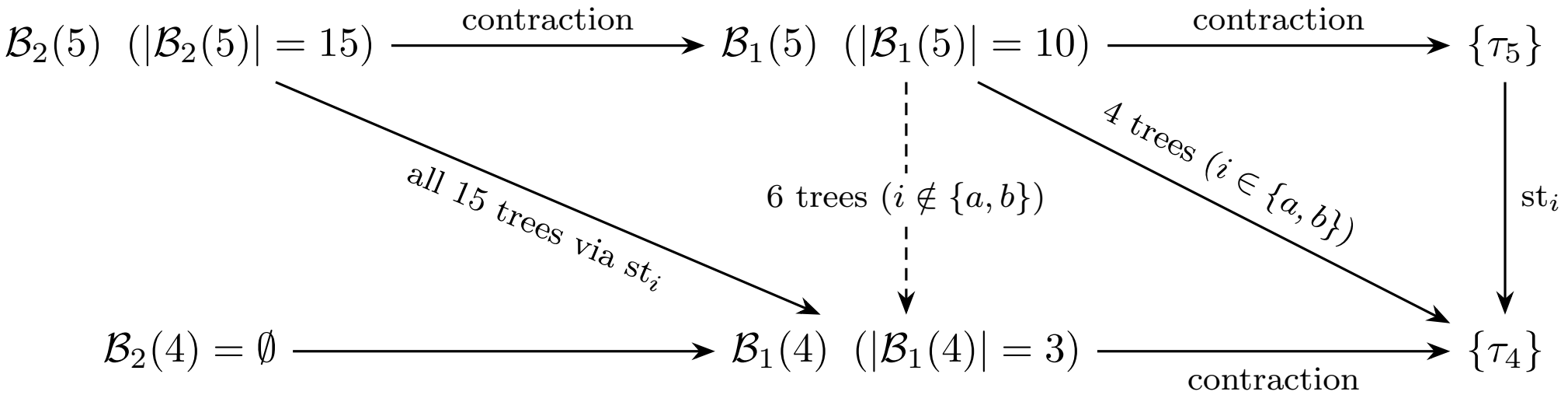
\begin{figure}[htbp]
\centering
\begin{tikzpicture}[>=Stealth, font=\small]
    \node (B25) at (0, 2.6) {$\mathcal{B}_2(5)\;\; (|\mathcal{B}_2(5)| = 15)$};
    \node (B15) at (6.1, 2.6) {$\mathcal{B}_1(5)\;\; (|\mathcal{B}_1(5)| = 10)$};
    \node (T5)  at (11.2, 2.6) {$\{\tau_5\}$};

    \node (B24) at (0, 0) {$\mathcal{B}_2(4) = \emptyset$};
    \node (B14) at (6.1, 0) {$\mathcal{B}_1(4)\;\; (|\mathcal{B}_1(4)| = 3)$};
    \node (T4)  at (11.2, 0) {$\{\tau_4\}$};

    \draw[->, semithick] (B25) -- node[above, font=\scriptsize] {contraction} (B15);
    \draw[->, semithick] (B15) -- node[above, font=\scriptsize] {contraction} (T5);
    \draw[->, semithick] (B24) -- (B14);
    \draw[->, semithick] (B14) -- node[below, font=\scriptsize] {contraction} (T4);

    \draw[->, semithick] (B25) -- node[sloped, below, font=\scriptsize] {all $15$ trees via $\mathrm{st}_i$} (B14);
    \draw[->, semithick, densely dashed] (B15) -- node[fill=white, inner sep=2pt, font=\scriptsize] {$6$ trees ($i \notin \{a,b\}$)} (B14);
    \draw[->, semithick] (B15) -- node[sloped, above, font=\scriptsize] {$4$ trees ($i \in \{a,b\}$)} (T4);
    \draw[->, semithick] (T5)  -- node[right, font=\scriptsize] {$\mathrm{st}_i$} (T4);
\end{tikzpicture}
\caption{Action of a single-leaf stabilization functor $\mathrm{st}_i \colon \Tree(5) \to \Tree(4)$ across codimension strata. For fixed $i \in \{1,\dots,5\}$, six divisors $D_{ab} \in \mathcal{B}_1(5)$ with $i \notin \{a,b\}$ map to $\mathcal{B}_1(4)$ and four divisors with $i \in \{a,b\}$ contract to $\tau_4$; dually, for a fixed divisor $D_{ab}$, three indices $i \notin \{a,b\}$ land in $\mathcal{B}_1(4)$ and two indices $i \in \{a,b\}$ contract to $\tau_4$. Each binary tree $T \in \mathcal{B}_2(5)$ retains one internal edge under all five stabilizations and lands in $\mathcal{B}_1(4) = \Tree^\circ(4)$.}
\label{fig:tree5-to-tree4-colimit}
\end{figure}

For each $i \in \{1, \dots, 5\}$, write $\mathrm{st}_i = \mathrm{st}_{[5]\setminus\{i\}} \colon \Tree(5) \to \Tree(4)$ for the single-leaf stabilization functor of Lemma~\ref{lem:stree-props}(2), inducing the forgetful morphism $\mathrm{ft}_i = \Mbar_{0,\bullet+1}(\mathrm{st}_i) \colon \Mbar_{0,5} \to \Mbar_{0,4}$ \cite[Theorem~2.4]{Knu83}, and set $r_i = \mathrm{ft}_i^*(\mathrm{cr}) \in \OO(\Mopen_{0,5,\mathbb{Z}})^\times$; see Figure~\ref{fig:tree5-to-tree4-colimit}. In the normalized coordinates $(0, u, v, 1, \infty)$, these five pullbacks are given by
\begin{equation}\label{eq:five-cross-ratios}
    r_1 = \frac{v - u}{1 - u}, \qquad
    r_2 = v, \qquad
    r_3 = u, \qquad
    r_4 = \frac{u}{v}, \qquad
    r_5 = \frac{u(1 - v)}{v(1 - u)}.
\end{equation}

\begin{figure}[htbp]
\centering
\begin{tikzpicture}[>=Stealth, font=\footnotesize]
    \coordinate (V1) at (90:4.45);
    \coordinate (V2) at (18:4.45);
    \coordinate (V3) at (-54:4.45);
    \coordinate (V4) at (-126:4.45);
    \coordinate (V5) at (162:4.45);

    \coordinate (E1) at (54:3.60);
    \coordinate (E2) at (-18:3.60);
    \coordinate (E3) at (-90:3.60);
    \coordinate (E4) at (-162:3.60);
    \coordinate (E5) at (126:3.60);

    \node[draw, rounded corners=3pt, fill=white, inner sep=4.5pt] (tau5) at (0,0) {
        \begin{tikzpicture}[scale=0.62, every node/.style={inner sep=1.2pt, font=\tiny}]
            \draw[thick] (0,-0.45) -- (0,0);
            \draw[thick] (0,0) -- (-0.82,0.68);
            \draw[thick] (0,0) -- (-0.28,0.74);
            \draw[thick] (0,0) -- (0.28,0.74);
            \draw[thick] (0,0) -- (0.82,0.68);
            \filldraw (0,0) circle (1.8pt);
            \node[above] at (-0.82,0.70) {$1$};
            \node[above] at (-0.28,0.76) {$2$};
            \node[above] at (0.28,0.76) {$3$};
            \node[above] at (0.82,0.70) {$4$};
            \node[below] at (0,-0.47) {$5$};
            \node[below, font=\scriptsize] at (0,-0.92) {$\tau_5\colon \Perf(U_5^{\log})$};
        \end{tikzpicture}
    };

    \node[draw=gray!65, rounded corners=2pt, fill=white, inner sep=3.2pt] (nV1) at (V1) {
        \begin{tikzpicture}[scale=0.54, every node/.style={inner sep=1pt, font=\tiny}]
            \draw[thick] (0,-0.40) -- (0,0) -- (0.72,0.82);
            \draw[thick] (0,0) -- (-0.34,0.30) -- (0.18,0.82);
            \draw[thick] (-0.34,0.30) -- (-0.66,0.56);
            \draw[thick] (-0.66,0.56) -- (-0.94,0.82);
            \draw[thick] (-0.66,0.56) -- (-0.38,0.82);
            \filldraw (0,0) circle (1.8pt) (-0.34,0.30) circle (1.8pt) (-0.66,0.56) circle (1.8pt);
            \node[above] at (-0.94,0.84) {$1$};
            \node[above] at (-0.38,0.84) {$2$};
            \node[above] at (0.18,0.84) {$3$};
            \node[above] at (0.72,0.84) {$4$};
            \node[below] at (0,-0.42) {$5$};
        \end{tikzpicture}
    };
    \node[above=2pt of nV1, font=\scriptsize] {$((12)3)4$};

    \node[draw=gray!65, rounded corners=2pt, fill=white, inner sep=3.2pt] (nV2) at (V2) {
        \begin{tikzpicture}[scale=0.54, every node/.style={inner sep=1pt, font=\tiny}]
            \draw[thick] (0,-0.40) -- (0,0);
            \draw[thick] (0,0) -- (-0.48,0.40);
            \draw[thick] (0,0) -- (0.48,0.40);
            \draw[thick] (-0.48,0.40) -- (-0.82,0.80);
            \draw[thick] (-0.48,0.40) -- (-0.20,0.80);
            \draw[thick] (0.48,0.40) -- (0.20,0.80);
            \draw[thick] (0.48,0.40) -- (0.82,0.80);
            \filldraw (0,0) circle (1.8pt) (-0.48,0.40) circle (1.8pt) (0.48,0.40) circle (1.8pt);
            \node[above] at (-0.82,0.82) {$1$};
            \node[above] at (-0.20,0.82) {$2$};
            \node[above] at (0.20,0.82) {$3$};
            \node[above] at (0.82,0.82) {$4$};
            \node[below] at (0,-0.42) {$5$};
        \end{tikzpicture}
    };
    \node[right=3pt of nV2, font=\scriptsize] {$(12)(34)$};

    \node[draw=gray!65, rounded corners=2pt, fill=white, inner sep=3.2pt] (nV3) at (V3) {
        \begin{tikzpicture}[scale=0.54, every node/.style={inner sep=1pt, font=\tiny}]
            \draw[thick] (0,-0.40) -- (0,0) -- (-0.72,0.82);
            \draw[thick] (0,0) -- (0.34,0.30) -- (-0.18,0.82);
            \draw[thick] (0.34,0.30) -- (0.66,0.56);
            \draw[thick] (0.66,0.56) -- (0.38,0.82);
            \draw[thick] (0.66,0.56) -- (0.94,0.82);
            \filldraw (0,0) circle (1.8pt) (0.34,0.30) circle (1.8pt) (0.66,0.56) circle (1.8pt);
            \node[above] at (-0.72,0.84) {$1$};
            \node[above] at (-0.18,0.84) {$2$};
            \node[above] at (0.38,0.84) {$3$};
            \node[above] at (0.94,0.84) {$4$};
            \node[below] at (0,-0.42) {$5$};
        \end{tikzpicture}
    };
    \node[below right=1pt and 2pt of nV3, font=\scriptsize] {$1(2(34))$};

    \node[draw=gray!65, rounded corners=2pt, fill=white, inner sep=3.2pt] (nV4) at (V4) {
        \begin{tikzpicture}[scale=0.54, every node/.style={inner sep=1pt, font=\tiny}]
            \draw[thick] (0,-0.40) -- (0,0) -- (-0.75,0.82);
            \draw[thick] (0,0) -- (0.34,0.30) -- (0.85,0.82);
            \draw[thick] (0.34,0.30) -- (0.02,0.56);
            \draw[thick] (0.02,0.56) -- (-0.26,0.82);
            \draw[thick] (0.02,0.56) -- (0.30,0.82);
            \filldraw (0,0) circle (1.8pt) (0.34,0.30) circle (1.8pt) (0.02,0.56) circle (1.8pt);
            \node[above] at (-0.75,0.84) {$1$};
            \node[above] at (-0.26,0.84) {$2$};
            \node[above] at (0.30,0.84) {$3$};
            \node[above] at (0.85,0.84) {$4$};
            \node[below] at (0,-0.42) {$5$};
        \end{tikzpicture}
    };
    \node[below left=1pt and 2pt of nV4, font=\scriptsize] {$1((23)4)$};

    \node[draw=gray!65, rounded corners=2pt, fill=white, inner sep=3.2pt] (nV5) at (V5) {
        \begin{tikzpicture}[scale=0.54, every node/.style={inner sep=1pt, font=\tiny}]
            \draw[thick] (0,-0.40) -- (0,0) -- (0.75,0.82);
            \draw[thick] (0,0) -- (-0.34,0.30) -- (-0.85,0.82);
            \draw[thick] (-0.34,0.30) -- (-0.02,0.56);
            \draw[thick] (-0.02,0.56) -- (-0.30,0.82);
            \draw[thick] (-0.02,0.56) -- (0.26,0.82);
            \filldraw (0,0) circle (1.8pt) (-0.34,0.30) circle (1.8pt) (-0.02,0.56) circle (1.8pt);
            \node[above] at (-0.85,0.84) {$1$};
            \node[above] at (-0.30,0.84) {$2$};
            \node[above] at (0.26,0.84) {$3$};
            \node[above] at (0.75,0.84) {$4$};
            \node[below] at (0,-0.42) {$5$};
        \end{tikzpicture}
    };
    \node[left=3pt of nV5, font=\scriptsize] {$(1(23))4$};

    \node[draw, rounded corners=2pt, fill=white, inner sep=3.2pt] (nE1) at (E1) {
        \begin{tikzpicture}[scale=0.54, every node/.style={inner sep=1pt, font=\tiny}]
            \draw[thick] (0,-0.40) -- (0,0);
            \draw[thick] (0,0) -- (-0.46,0.38);
            \draw[thick] (-0.46,0.38) -- (-0.76,0.78);
            \draw[thick] (-0.46,0.38) -- (-0.18,0.78);
            \draw[thick] (0,0) -- (0.24,0.78);
            \draw[thick] (0,0) -- (0.72,0.78);
            \filldraw (0,0) circle (1.8pt) (-0.46,0.38) circle (1.8pt);
            \node[above] at (-0.76,0.80) {$1$};
            \node[above] at (-0.18,0.80) {$2$};
            \node[above] at (0.24,0.80) {$3$};
            \node[above] at (0.72,0.80) {$4$};
            \node[below] at (0,-0.42) {$5$};
        \end{tikzpicture}
    };
    \node[above right=1pt and 2pt of nE1, font=\scriptsize] {$D_{12}\colon \Perf(U_4^{\log})$};

    \node[draw, rounded corners=2pt, fill=white, inner sep=3.2pt] (nE2) at (E2) {
        \begin{tikzpicture}[scale=0.54, every node/.style={inner sep=1pt, font=\tiny}]
            \draw[thick] (0,-0.40) -- (0,0);
            \draw[thick] (0,0) -- (-0.72,0.78);
            \draw[thick] (0,0) -- (-0.24,0.78);
            \draw[thick] (0,0) -- (0.46,0.38);
            \draw[thick] (0.46,0.38) -- (0.18,0.78);
            \draw[thick] (0.46,0.38) -- (0.76,0.78);
            \filldraw (0,0) circle (1.8pt) (0.46,0.38) circle (1.8pt);
            \node[above] at (-0.72,0.80) {$1$};
            \node[above] at (-0.24,0.80) {$2$};
            \node[above] at (0.18,0.80) {$3$};
            \node[above] at (0.76,0.80) {$4$};
            \node[below] at (0,-0.42) {$5$};
        \end{tikzpicture}
    };
    \node[right=3pt of nE2, font=\scriptsize] {$D_{34}\colon \Perf(U_4^{\log})$};

    \node[draw, rounded corners=2pt, fill=white, inner sep=3.2pt] (nE3) at (E3) {
        \begin{tikzpicture}[scale=0.54, every node/.style={inner sep=1pt, font=\tiny}]
            \draw[thick] (0,-0.40) -- (0,0) -- (-0.70,0.78);
            \draw[thick] (0,0) -- (0.34,0.38);
            \draw[thick] (0.34,0.38) -- (-0.10,0.78);
            \draw[thick] (0.34,0.38) -- (0.34,0.80);
            \draw[thick] (0.34,0.38) -- (0.78,0.78);
            \filldraw (0,0) circle (1.8pt) (0.34,0.38) circle (1.8pt);
            \node[above] at (-0.70,0.80) {$1$};
            \node[above] at (-0.10,0.80) {$2$};
            \node[above] at (0.34,0.82) {$3$};
            \node[above] at (0.78,0.80) {$4$};
            \node[below] at (0,-0.42) {$5$};
        \end{tikzpicture}
    };
    \node[below=2pt of nE3, font=\scriptsize] {$D_{15}\colon \Perf(U_4^{\log})$};

    \node[draw, rounded corners=2pt, fill=white, inner sep=3.2pt] (nE4) at (E4) {
        \begin{tikzpicture}[scale=0.54, every node/.style={inner sep=1pt, font=\tiny}]
            \draw[thick] (0,-0.40) -- (0,0);
            \draw[thick] (0,0) -- (-0.75,0.78);
            \draw[thick] (0,0) -- (0,0.40);
            \draw[thick] (0,0.40) -- (-0.28,0.78);
            \draw[thick] (0,0.40) -- (0.28,0.78);
            \draw[thick] (0,0) -- (0.75,0.78);
            \filldraw (0,0) circle (1.8pt) (0,0.40) circle (1.8pt);
            \node[above] at (-0.75,0.80) {$1$};
            \node[above] at (-0.28,0.80) {$2$};
            \node[above] at (0.28,0.80) {$3$};
            \node[above] at (0.75,0.80) {$4$};
            \node[below] at (0,-0.42) {$5$};
        \end{tikzpicture}
    };
    \node[left=3pt of nE4, font=\scriptsize] {$D_{23}\colon \Perf(U_4^{\log})$};

    \node[draw, rounded corners=2pt, fill=white, inner sep=3.2pt] (nE5) at (E5) {
        \begin{tikzpicture}[scale=0.54, every node/.style={inner sep=1pt, font=\tiny}]
            \draw[thick] (0,-0.40) -- (0,0) -- (0.70,0.78);
            \draw[thick] (0,0) -- (-0.34,0.38);
            \draw[thick] (-0.34,0.38) -- (-0.78,0.78);
            \draw[thick] (-0.34,0.38) -- (-0.34,0.80);
            \draw[thick] (-0.34,0.38) -- (0.10,0.78);
            \filldraw (0,0) circle (1.8pt) (-0.34,0.38) circle (1.8pt);
            \node[above] at (-0.78,0.80) {$1$};
            \node[above] at (-0.34,0.82) {$2$};
            \node[above] at (0.10,0.80) {$3$};
            \node[above] at (0.70,0.80) {$4$};
            \node[below] at (0,-0.42) {$5$};
        \end{tikzpicture}
    };
    \node[above left=1pt and 2pt of nE5, font=\scriptsize] {$D_{45}\colon \Perf(U_4^{\log})$};

    \draw[->, semithick] (nV1) -- (nE1);
    \draw[->, semithick] (nV2) -- (nE1);
    \draw[->, semithick] (nV2) -- (nE2);
    \draw[->, semithick] (nV3) -- (nE2);
    \draw[->, semithick] (nV3) -- (nE3);
    \draw[->, semithick] (nV4) -- (nE3);
    \draw[->, semithick] (nV4) -- (nE4);
    \draw[->, semithick] (nV5) -- (nE4);
    \draw[->, semithick] (nV5) -- (nE5);
    \draw[->, semithick] (nV1) -- (nE5);

    \draw[->, semithick, densely dashed] (nE1) -- node[pos=0.46, right=2pt, font=\scriptsize] {$d_1$} (tau5);
    \draw[->, semithick, densely dashed] (nE2) -- node[pos=0.46, above=2pt, font=\scriptsize] {$d_1$} (tau5);
    \draw[->, semithick, densely dashed] (nE3) -- node[pos=0.46, right=2pt, font=\scriptsize] {$d_1$} (tau5);
    \draw[->, semithick, densely dashed] (nE4) -- node[pos=0.46, above=2pt, font=\scriptsize] {$d_1$} (tau5);
    \draw[->, semithick, densely dashed] (nE5) -- node[pos=0.46, left=2pt, font=\scriptsize] {$d_1$} (tau5);
\end{tikzpicture}
\caption{A planar $5$-cycle $\Gamma_5 \subset |\Tree^\circ(5)|$ inside the subdivided Petersen graph: solid outer arrows depict $d_2$ from the five binary trees carrying $\Perf(k)$ to the five codimension-$1$ strata carrying $\Perf(U_4^{\log})$, and dashed radial arrows depict $d_1$ into the central $5$-corolla $\tau_5$ carrying $\Perf(U_5^{\log})$. The six independent $5$-cycles of the Petersen graph span $H^2(\Mopen_{0,5}; \mathbb{Z}) \cong \mathbb{Z}^6$ and cut out the rank-$4$ kernel $\mathcal{S}_5 = \ker(\mu_5)$, while evaluation at the top vertex $T_0 = ((12)3)4 = D_{12} \cap D_{45}$ eliminates the integration constant for $L$ in Theorem~\ref{thm:five-term}(2) and at any vertex $v_j$ for $D_2$ in Corollary~\ref{cor:5term}(2).}
\label{fig:deg5-pentagon}
\end{figure}
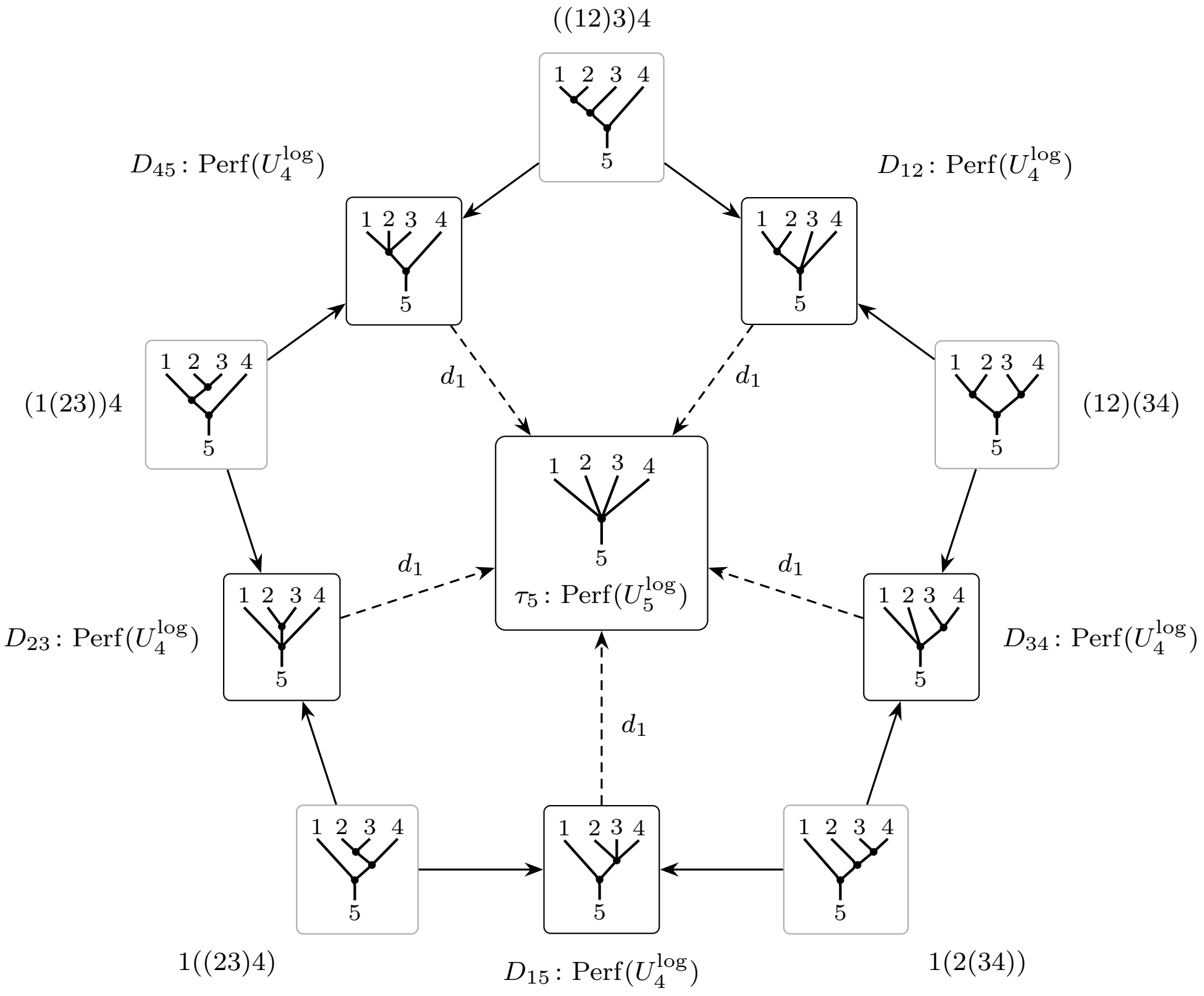

\begin{theorem}\label{thm:five-term}
\begin{enumerate}
    \item The stabilization pullback morphism
    \[
        \Phi_5 \colon \mathbb{Z}^5 \longrightarrow \mathcal{S}_5 = \ker(\mu_5) \cong \mathbb{Z}^4,
        \qquad
        (c_1, \dots, c_5) \longmapsto \sum_{i=1}^5 c_i\,\mathrm{ft}_i^*(\kappa_4),
    \]
    is surjective over $\mathbb{Z}$, and its kernel $\ker(\Phi_5) \cong \mathbb{Z}$ is generated by $(-1, 1, -1, 1, -1)$:
    \begin{equation}\label{eq:syzygy-five-term}
        \sum_{i=1}^5 (-1)^i\,\mathrm{ft}_i^*(\kappa_4) = 0
        \qquad \text{in } \Lambda^2 M_5.
    \end{equation}
    \item On the chamber $K_4 = \{0 < u < v < 1\} \subset \Mopen_{0,5}(\mathbb{R})$, let $L(x) = \mathrm{Li}_2(x) + \frac{1}{2}\log(x)\log(1 - x)$ denote the Rogers dilogarithm. Evaluation at the boundary tree $T_0 = D_{12} \cap D_{45} \in \mathcal{B}_2(5)$ eliminates the integration constant and gives the $5$-term relation
    \begin{equation}\label{eq:rogers-five-term}
        \sum_{i=1}^5 (-1)^i L\bigl(r_i(u, v)\bigr) = 0.
    \end{equation}
\end{enumerate}
\end{theorem}
\begin{proof}
For~(1), naturality of the cup product gives $\mu_5(\mathrm{ft}_i^*\kappa_4) = \mathrm{ft}_i^*\mu_4(\kappa_4) = 0$, so $S_i = \mathrm{ft}_i^*(\kappa_4) = [r_i] \wedge [1 - r_i]$ lies in $\mathcal{S}_5$ for each $1 \le i \le 5$. Expanding $S_1, \dots, S_4$ in the $\mathbb{Z}$-basis $\{[u], [1 - u], [v], [1 - v], [v - u]\}$ of $M_5$ via~\eqref{eq:five-cross-ratios} gives $S_3 = [u] \wedge [1 - u]$, $S_2 = [v] \wedge [1 - v]$, $S_4 = [u] \wedge [v - u] - [u] \wedge [v] - [v] \wedge [v - u]$, and $S_1 = -[1 - u] \wedge [1 - v] - [v - u] \wedge [1 - u] + [v - u] \wedge [1 - v]$. Coordinate projection of $(S_3, S_2, -S_4, -S_1)$ onto the four basis elements
\[
    [u] \wedge [1 - u], \qquad
    [v] \wedge [1 - v], \qquad
    [u] \wedge [v], \qquad
    [1 - u] \wedge [1 - v]
\]
of $\Lambda^2 M_5$ is the $4 \times 4$ identity matrix $I_4$, splitting the inclusion $\mathbb{Z}^4 \to \mathcal{S}_5$ over $\mathbb{Z}$. Since $\mathcal{S}_5 \cong \mathbb{Z}^4$ by Proposition~\ref{prop:deg5-petersen}(3), $\{S_1, S_2, S_3, S_4\}$ is a $\mathbb{Z}$-basis of $\mathcal{S}_5$, so $\Phi_5$ is surjective over $\mathbb{Z}$ and $\operatorname{rk}_{\mathbb{Z}} \ker(\Phi_5) = 5 - 4 = 1$.

To verify without coordinates that $\Sigma = \sum_{i=1}^5 (-1)^i S_i$ vanishes in $\Lambda^2 M_5$ and, hence, generates $\ker(\Phi_5)$, let $\tau = (k, k+1) \in \mathfrak{S}_5$ be an adjacent transposition. Then $\mathrm{ft}_k \circ \tau = \mathrm{ft}_{k+1}$, whereas for $i \notin \{k, k+1\}$ the composite $\mathrm{ft}_i \circ \tau$ differs from $\mathrm{ft}_i$ by an adjacent transposition of the remaining four markings. By Lemma~\ref{lem:n4-steinberg}(2), $\tau^*$ interchanges $S_k$ with $S_{k+1}$ and sends $S_i$ to $-S_i$ for $i \notin \{k, k+1\}$, implying $\tau^*(\Sigma) = -\Sigma$. Thus $\Sigma$ transforms under $\mathfrak{S}_5$ by the sign character $V_{(1^5)}$. In the residue exact sequence $0 \to M_5 \otimes_{\mathbb{Z}} \mathbb{Q} \to \mathbb{Q}^{\mathcal{B}_1(5)} \to H_2(\Mbar_{0,5}; \mathbb{Q}) \to 0$ from Proposition~\ref{prop:deg5-petersen}(2), where $H_2(\Mbar_{0,5}; \mathbb{Q}) \cong H^2(\Mbar_{0,5}; \mathbb{Q})$ by Poincar\'e duality, the permutation module decomposes as $\mathbb{Q}^{\mathcal{B}_1(5)} \cong V_{(5)} \oplus V_{(4,1)} \oplus V_{(3,2)}$ while $H^2(\Mbar_{0,5}; \mathbb{Q}) \cong V_{(5)} \oplus V_{(4,1)}$ by Theorem~\ref{thm:keel-chow}, leaving $M_5 \otimes_{\mathbb{Z}} \mathbb{Q} \cong V_{(3,2)}$ and $\Lambda^2 M_5 \otimes_{\mathbb{Z}} \mathbb{Q} \cong V_{(2,1,1,1)} \oplus V_{(3,1,1)}$ with $\mathcal{S}_5 \otimes_{\mathbb{Z}} \mathbb{Q} \cong V_{(2,1,1,1)}$. Since $V_{(1^5)}$ does not occur in $\Lambda^2 M_5 \otimes_{\mathbb{Z}} \mathbb{Q}$ and $\Lambda^2 M_5$ is torsion-free, $\Sigma = 0$.

For~(2), on the chamber $K_4 = \{0 < u < v < 1\}$, the five generators $u, 1 - u, v, 1 - v, v - u$ are positive and span a free abelian subgroup $M_5^+ \subset \OO(\Mopen_{0,5,\mathbb{Z}})^\times$ mapping isomorphically onto $M_5$. By~\eqref{eq:five-cross-ratios}, both $r_i$ and $1 - r_i$ belong to $M_5^+$ and take values in $(0, 1)$ on $K_4$ for each $1 \le i \le 5$, so~\eqref{eq:syzygy-five-term} lifts to $\sum_{i=1}^5 (-1)^i r_i \wedge (1 - r_i) = 0$ in $\Lambda^2 M_5^+$. Since $\log \colon M_5^+ \to C^\infty(K_4)$ and $d\log \colon M_5^+ \to \Omega^1(K_4)$ are $\mathbb{Z}$-linear homomorphisms, the alternating map $\eta \colon \Lambda^2 M_5^+ \to \Omega^1(K_4)$ given by $\eta(f \wedge g) = \frac{1}{2}(\log f\,d\log g - \log g\,d\log f)$ is $\mathbb{Z}$-linear and satisfies $\eta(r_i \wedge (1 - r_i)) = dL(r_i)$. Setting $F(u, v) = \sum_{i=1}^5 (-1)^i L(r_i(u, v))$, we obtain $dF = \eta\bigl(\sum_{i=1}^5 (-1)^i r_i \wedge (1 - r_i)\bigr) = 0$ on $K_4$; along each boundary edge $D_{ab}$ of $\overline{K}_4$, the three indices $i \notin \{a, b\}$ map $D_{ab}$ into $\mathcal{B}_1(4)$ with constant $L(r_i)$, while the two indices $i \in \{a, b\}$ identify $D_{ab}$ with $\Mbar_{0,4}$ up to $b - a - 1$ adjacent transpositions and their differentials cancel via $(-1)^a(-1)^{b-a-1} + (-1)^b = 0$. Connectedness of $K_4$ implies $F(u, v) = C$ for a constant $C \in \mathbb{R}$.

To show $C = 0$, specialize to the binary tree $T_0 = D_{12} \cap D_{45} \in \mathcal{B}_2(5)$, depicted at the top vertex $((12)3)4$ of Figure~\ref{fig:deg5-pentagon}. Since any $T \in \mathcal{B}_2(5)$ has two internal edges and forgetting one leaf contracts at most one edge, $\mathrm{st}_i(\mathcal{B}_2(5)) \subseteq \mathcal{B}_1(4)$ for each $1 \le i \le 5$. At $T_0$, parameterized in the blow-up of $(0, 0)$ by $u = t v$ with $v \to 0^+$ and $t = u/v \to 0^+$, all five stabilizations land in the same boundary tree $\mathrm{st}_i(T_0) = T_{12} \in \mathcal{B}_1(4)$, sending all five cross-ratios to $0$:
\[
    \lim_{(u, v) \to T_0} \bigl(r_1, r_2, r_3, r_4, r_5\bigr) = (0, 0, 0, 0, 0).
\]
Since $L(0) = 0$, continuous extension to the vertex $T_0$ of $\overline{K}_4$ gives $C = \sum_{i=1}^5 (-1)^i L(0) = 0$.
\end{proof}

Fix a planar cyclic ordering of the $5$ markings, isolating the $5$-cycle $\Gamma_5 \subset |\Tree^\circ(5)|$ passing through the five codimension-$1$ strata $D_{12}, D_{34}, D_{15}, D_{23}, D_{45} \in \mathcal{B}_1(5)$ and the five binary trees $v_1, \dots, v_5 \in \mathcal{B}_2(5)$ in Figure~\ref{fig:deg5-pentagon}. For any field $F$ and any $5$-tuple of distinct points $x = (x_1, \dots, x_5)$ in $\PP^1(F)$, set $r_i(x) = \mathrm{cr}(x_1, \dots, \hat{x}_i, \dots, x_5) \in F \setminus \{0, 1\}$.

\begin{corollary}\label{cor:5term}
\begin{enumerate}
    \item For any field $F$ and any $x \in \Mopen_{0,5}(F)$, the cross-ratios $r_1(x), \dots, r_5(x)$ satisfy
    \[
        \sum_{i=1}^5 (-1)^i \bigl([r_i(x)] \wedge [1 - r_i(x)]\bigr) = 0 \quad \text{in } \Lambda^2\bigl(F^\times / \{\pm 1\}\bigr),
    \]
    so $\sum_{i=1}^5 (-1)^i [r_i(x)]_2 \in \mathbb{Z}[F \setminus \{0, 1\}]$ lies in the kernel of the Goncharov coproduct $\delta_2 \colon \mathbb{Z}[F \setminus \{0, 1\}] \to \Lambda^2 F^\times \otimes_{\mathbb{Z}} \mathbb{Q}$ and defines the $5$-term relation of the Bloch group $B_2(F)$.
    \item Over $F = \mathbb{C}$, the Bloch--Wigner dilogarithm $D_2$ satisfies the $5$-term relation
    \[
        \sum_{i=1}^5 (-1)^i D_2\bigl(r_i(x)\bigr) = 0.
    \]
\end{enumerate}
\end{corollary}
\begin{proof}
Part~(1) follows by evaluating~\eqref{eq:syzygy-five-term} at $x \in \Mopen_{0,5}(F)$. For~(2), the differential of $D_2(z) = \mathrm{Im}(\mathrm{Li}_2(z)) + \arg(1 - z)\log|z|$ is $dD_2(z) = \log|z|\,d\arg(1 - z) - \log|1 - z|\,d\arg(z)$, which factors through $\Lambda^2(\mathbb{C}^\times / \{\pm 1\})$, so~(1) implies $d\bigl(\sum_{i=1}^5 (-1)^i D_2(r_i)\bigr) = 0$ on the connected manifold $\Mopen_{0,5}(\mathbb{C})$. Approaching any binary vertex $v_j \in \mathcal{B}_2(5)$ of $\Gamma_5$ sends all five cross-ratios $r_i$ into $D_4 = \{0, 1, \infty\} \subset \Mbar_{0,4}(\mathbb{C})$ by Proposition~\ref{prop:moduli-constructions}(1) and Figure~\ref{fig:tree5-to-tree4-colimit}, where $D_2$ extends continuously by $0$.
\end{proof}

\subsection{Degree \texorpdfstring{$n \ge 6$}{n >= 6}: the poset \texorpdfstring{$\Tree^\circ(6)$}{Tree(6)} and resolution of Arnold relations}\label{subsec:deg6}
The mechanism exhibited for $n = 4$ and $n = 5$ extends across the hierarchy of boundary tree categories $\{\Tree(n)\}_{n \ge 4}$ linked by the stabilization functors $\mathrm{st}_{[n]\setminus\{i\}} \colon \Tree(n) \to \Tree(n-1)$ for $1 \le i \le n$:
\begin{enumerate}
    \item The boundary subposet $\Tree^\circ(n) = \bigsqcup_{p=1}^{n-3} \mathcal{B}_p(n)$ has geometric realization homotopy equivalent to a wedge of $(n - 2)!$ spheres of dimension $n - 4$ by Robinson--Whitehouse \cite[Section~2]{RW96} and Proposition~\ref{prop:koszul-atomic}(1):
    \begin{equation}\label{eq:rw-wedge}
        |\Tree^\circ(n)| \;\simeq\; \bigvee^{(n-2)!} S^{n-4}.
    \end{equation}
    Through the relative boundary colimit defining the Arnold spectrum and Theorem~\ref{thm:realization}(2), the reduced homology group $\widetilde{H}_{n-4}(|\Tree^\circ(n)|; \mathbb{Z})$ of rank $(n - 2)!$ governs the top logarithmic cohomology $H^{n-3}(\Mopen_{0,n}; \mathbb{Z}) \cong \mathbb{Z}^{(n-2)!}$, while the intermediate cohomology groups are free abelian with Poincar\'e polynomial $\prod_{m=2}^{n-2}(1 + m t)$ by Proposition~\ref{prop:arnold-M0n}.
    \item Pullbacks along compositions of $\mathrm{st}_{[n]\setminus\{i\}}$ organize lower-weight identities into higher-codimension relations among relations without coordinate choices, as proved at $n = 6$ in Proposition~\ref{prop:deg6-bypass}(2); extending this mechanism beyond $P_1$ to higher layers $R_w = \operatorname{fib}(P_w \to P_{w-1})$ of the Taylor tower is discussed in Remark~\ref{rem:paper-ii-bridge}.
    \item Each $0$-dimensional boundary stratum $T \in \mathcal{B}_{n-3}(n)$ of $\Mbar_{0,n}$ is indexed by a binary tree. Since each single-leaf stabilization contracts at most one internal edge, any composite of $n - 4$ forgetful functors $\Tree(n) \to \Tree(4)$ sends $\mathcal{B}_{n-3}(n)$ into $\mathcal{B}_1(4) = \Tree^\circ(4)$, degenerating all pulled-back cross-ratios to $\{0, 1, \infty\}$ and fixing the integration constants.
\end{enumerate}

For $n = 6$, the threefold $\Mbar_{0,6}$ admits via Kapranov's blow-up model \cite[Section~4.3]{Kap93}, Orlov's formula \cite[Theorem~4.3]{Orl92}, and Lemma~\ref{lem:unital-gen} an exceptional collection in $\Perf(U_6^{\log})$ of length $\chi(\Mbar_{0,6}) = 4 + 5 \cdot 2 + 10 \cdot 2 = 34$ invariant under $\mathfrak{S}_5 \subset \mathfrak{S}_6$ \cite[Sections~3--4]{MS}, whereas for $n \ge 134$ the ring of global sections of line bundles on $\Mbar_{0,n}$ is no longer finitely generated \cite[Corollary~1.4]{CT15}. The poset $\Tree^\circ(n)$ remains $\mathfrak{S}_{n-1}$-equivariant for all $n \ge 3$; at $n = 6$, it expresses $\ARN^{\mathrm{cot},k}(6)$ in terms of arities $2, 3, 4$ and resolves the quadratic Arnold relation module over $\mathbb{Z}$ via the $5$-simplex $\Delta^5$ on $\{1, \dots, 6\}$.

\begin{proposition}\label{prop:deg6-bypass}
\begin{enumerate}
    \item The boundary poset $\Tree^\circ(6)$ is a $3$-stage poset of $235$ trees decomposing by codimension as follows:
    \begin{itemize}
        \item in codimension $1$, the set $\mathcal{B}_1(6)$ consists of $25$ one-edge trees, comprising $\binom{6}{2} = 15$ divisors $D_{ab}$ of split type $2 \mid 4$ evaluating under $F_{\mathrm{cot},6}^{\log}$ to $\Perf(U_5^{\log})$ and $\frac{1}{2}\binom{6}{3} = 10$ divisors $D_{abc}$ of split type $3 \mid 3$ evaluating to $\Perf(U_4^{\log}) \otimes \Perf(U_4^{\log})$;
        \item in codimension $2$, the set $\mathcal{B}_2(6)$ consists of $105$ two-edge trees, comprising $45$ chains of split type $2 \mid 2 \mid 2$ and $60$ chains of split type $2 \mid 1 \mid 3$, each evaluating to $\Perf(U_4^{\log})$;
        \item in codimension $3$, the set $\mathcal{B}_3(6)$ consists of $7!! = 105$ binary trees, comprising $90$ caterpillar trees and $15$ trees with a central trivalent internal vertex, each evaluating to $\Perf(k)$.
    \end{itemize}
    Its nerve $|\Tree^\circ(6)|$ is the barycentric subdivision of the $2$-dimensional boundary complex with cell counts $(25, 105, 105)$, Euler characteristic $25 - 105 + 105 = 25 = 1 + 4!$, and homotopy type $\bigvee^{24} S^2$, while $\pi_{\bullet+1}\,\mathrm{HH}_k\bigl(\ARN^{\mathrm{base},k}(6)\bigr) \cong H^\bullet(\Mopen_{0,6}; k)$ and $H^\bullet(\Mopen_{0,6}; \mathbb{Z})$ have torsion-free ranks given by $(1+2t)(1+3t)(1+4t) = 1 + 9t + 26t^2 + 24t^3$.
    \item Over $\mathbb{Z}$, the unit module $M_6 = \OO(\Mopen_{0,6,\mathbb{Z}})^\times / \{\pm 1\}$ is free of rank $9$, the relation module
    \[
        \mathcal{S}_6^{(2)} = \ker\Bigl(\mu_6 \colon \Lambda^2 M_6 \cong \mathbb{Z}^{36} \longrightarrow H^2(\Mopen_{0,6}; \mathbb{Z}) \cong \mathbb{Z}^{26}\Bigr)
    \]
    is free of rank $10$, and pulling back $\kappa_4$ along the $\binom{6}{4} = 15$ forgetful morphisms $\pi_I \colon \Mbar_{0,6} \to \Mbar_{0,4}$ for $|I| = 4$ gives a free $\mathbb{Z}$-resolution
    \[
        0 \longrightarrow \mathbb{Z}
          \xrightarrow{\ \partial_5\ } \mathbb{Z}^6
          \xrightarrow{\ \partial_4\ } \mathbb{Z}^{15}
          \xrightarrow{\ \Phi_6^{(2)}\ } \mathcal{S}_6^{(2)}
          \longrightarrow 0,
    \]
    where $\partial_5$ and $\partial_4$ are the simplicial boundary differentials of $\Delta^5$ and $\ker(\Phi_6^{(2)}) = \mathrm{im}(\partial_4) \cong \mathbb{Z}^5$ is spanned by the six five-point pullbacks of~\eqref{eq:syzygy-five-term} subject to the unique alternating relation $\mathrm{im}(\partial_5)$.
\end{enumerate}
\end{proposition}
\begin{proof}
For~(1), partitioning $\{1, \dots, 6\}$ across stable trees gives $15 + 10 = 25$ one-edge trees, $\binom{6}{2}\cdot\frac{1}{2}\binom{4}{2} = 45$ and $\frac{6!}{2!\,1!\,3!} = 60$ two-edge trees, and $\frac{1}{2}\frac{6!}{2!\,1!\,1!\,2!} = 90$ caterpillar trees plus $\frac{6!}{(2!)^3 3!} = 15$ trees with a central internal vertex; viewed as proper laminar families on $\underline{5}$ via Lemma~\ref{lem:tree-poset}(2), these evaluate under $F_{\mathrm{cot},6}^{\log}$ as stated by Proposition~\ref{prop:koszul-atomic}(2). The order complex $\mathrm{N}(\Tree^\circ(6))$ has $25 + 105 + 105 = 235$ vertices, $105 \cdot 2 + 105 \cdot 3 + 105 \cdot 3 = 840$ edges, and $105 \cdot 3! = 630$ triangles, confirming $\chi(|\Tree^\circ(6)|) = 235 - 840 + 630 = 25$, while $\chi(\Mopen_{0,6}) + 15\chi(\Mopen_{0,5}) + 10\chi(\Mopen_{0,4})^2 + 105\chi(\Mopen_{0,4}) + 105 = -6 + 30 + 10 - 105 + 105 = 34 = \chi(\Mbar_{0,6})$. The cohomology ranks follow from Proposition~\ref{prop:arnold-M0n} and Theorem~\ref{thm:realization}(2).

For~(2), in normalized coordinates $(z_1, z_2, z_3, z_4, z_5, z_6) = (0, 1, w_3, w_4, w_5, \infty)$, set $e_{ij} = [z_j - z_i] \in M_6$ for $1 \le i < j \le 5$, so that $e_{12} = 0$ and the nine classes $\{e_{ij} \mid (i, j) \neq (1, 2)\}$ of $w_j$, $w_j - 1$, and $w_j - w_i$ freely generate $M_6 \cong \mathbb{Z}^9$, giving $\operatorname{rk}_{\mathbb{Z}} \Lambda^2 M_6 = \binom{9}{2} = 36$; surjectivity of $\mu_6$ over $\mathbb{Z}$ from Proposition~\ref{prop:arnold-M0n} gives $\mathcal{S}_6^{(2)} \cong \mathbb{Z}^{36 - 26} = \mathbb{Z}^{10}$. Identify $C_3(\Delta^5; \mathbb{Z}) \cong \mathbb{Z}^{15}$ with $\mathbb{Z}^{10}_{\ni 6} \oplus \mathbb{Z}^5_{\not\ni 6}$ according to whether an oriented quartet $[i_1 < i_2 < i_3 < i_4]$ contains $6$, and define $\Phi_6^{(2)}([i_1, i_2, i_3, i_4]) = \pi_{\{i_1, i_2, i_3, i_4\}}^*(\kappa_4)$. By~\eqref{eq:syzygy-five-term}, each $4$-face $F_k = [1, \dots, \hat{k}, \dots, 6] \in C_4(\Delta^5; \mathbb{Z}) \cong \mathbb{Z}^6$ for $1 \le k \le 6$ maps under $\partial_4$ to the negative of the $\pi_{[6]\setminus\{k\}}^*$-pullback of the $5$-term relation, so $\Phi_6^{(2)} \circ \partial_4 = 0$, while contractibility of $\Delta^5$ gives $\ker(\partial_4) = \mathrm{im}(\partial_5) \cong \mathbb{Z}$. For $1 \le k \le 5$, the boundary $\partial_4(F_k)$ projects onto the unique quartet $[1, \dots, \hat{k}, \dots, 5]$ in $\mathbb{Z}^5_{\not\ni 6}$ with coefficient $+1$, so the projection of $\{\partial_4(F_1), \dots, \partial_4(F_5)\}$ onto $\mathbb{Z}^5_{\not\ni 6}$ is the identity matrix $I_5$ and splits $\mathbb{Z}^{15} = \mathrm{im}(\partial_4) \oplus \mathbb{Z}^{10}_{\ni 6}$ over $\mathbb{Z}$. For each basis quartet $[a, b, c, 6]$ of $\mathbb{Z}^{10}_{\ni 6}$ with $1 \le a < b < c \le 5$, the cross-ratio $\mathrm{cr}(z_a, z_b, z_c, \infty) = (z_b - z_a)/(z_c - z_a)$ gives
\[
    \Phi_6^{(2)}([a, b, c, 6])
    = (e_{ab} - e_{ac}) \wedge (e_{bc} - e_{ac})
    = e_{ab} \wedge e_{bc} - e_{ab} \wedge e_{ac} - e_{ac} \wedge e_{bc}
\]
in $\mathcal{S}_6^{(2)} \subset \Lambda^2 M_6$, matching the quadratic Arnold ideal generators of Proposition~\ref{prop:arnold-n4-gen}. Since $b < c$, the unique term of $\Phi_6^{(2)}([a, b, c, 6])$ whose two factors share the same second index is $-e_{ac} \wedge e_{bc}$, while the remaining two terms pair distinct second indices $b < c$. Coordinate projection of the $10$ images $\{\Phi_6^{(2)}([a, b, c, 6])\}_{1 \le a < b < c \le 5}$ onto the $10$ basis elements $\{e_{ac} \wedge e_{bc}\}_{1 \le a < b < c \le 5}$ of $\Lambda^2 M_6$ is therefore $-I_{10}$, splitting $\Phi_6^{(2)}|_{\mathbb{Z}^{10}_{\ni 6}} \colon \mathbb{Z}^{10}_{\ni 6} \to \mathcal{S}_6^{(2)}$ over $\mathbb{Z}$ as a direct summand. As $\mathcal{S}_6^{(2)} \cong \mathbb{Z}^{10}$ is free of rank $10$, its cokernel vanishes without torsion, so $\Phi_6^{(2)}|_{\mathbb{Z}^{10}_{\ni 6}}$ is an isomorphism over $\mathbb{Z}$ and $\ker(\Phi_6^{(2)}) = \mathrm{im}(\partial_4)$.
\end{proof}
\subsection{Comparison with tree Lie coalgebras and the \texorpdfstring{$22$}{22}-term relation}\label{subsec:coalgebra-22term}

Let $F$ be a subfield of a field $k$ of characteristic $0$. By Theorem~\ref{thm:realization}(2), periodic cyclic homology satisfies $\mathrm{HP}_{k}(\ARN^{\mathrm{cot},k}(n)) \simeq \mathrm{HH}_{k}(\ARN^{\mathrm{base},k}(n)) \otimes_{k} k((u))$, and the top-degree homotopy groups
\[
\mathcal{C}\mathrm{or}_{n} = \pi_{n-2}\,\mathrm{HH}_{k}\bigl(\ARN^{\mathrm{base},k}(n)\bigr) \cong H^{n-3}(\Mopen_{0,n};k) \cong \mathrm{Lie}^{\vee}(n-1) \otimes_{\mathbb{Z}} k
\]
have dimension $(n-2)!$ and inherit from $\Barc(F_{\mathrm{base}}^{k})$ the cooperadic tree-splitting structure of Proposition~\ref{prop:koszul-atomic}(1). Restricting along the planar variant $\Tree^{\mathrm{pl}}$ of Remark~\ref{rem:dendroidal-feynman} and normalizing the root half-edge $r_{T}$ at $\infty \in \PP^{1}(F)$, an $(m+2)$-pointed planar corolla $\tau_{m+2}(x_{0},\dots,x_{m})$ carries $m+1$ leaf decorations $(x_{0},\dots,x_{m}) \in F^{m+1}$ on $L(\tau_{m+2})$ as in Definition~\ref{def:planar-rdeco} and Remark~\ref{rem:polygon-ggl}. Pairing these top-degree cooperadic residue decompositions with $F$-decorated planar corollas defines a graded Lie coalgebra $(\mathcal{L}^{\mathrm{cyc}}(F),\delta_{\mathrm{cyc}})$ of cyclic corollas, which we compare with the polygon-tree coalgebra of Gangl--Goncharov--Levin~\cite[Sections~3 and~5]{GGL09}, the polygon dissection formula for symbols of Duhr--Gangl--Rhodes~\cite[Section~3]{DGR12}, and the presentation of the Goncharov Lie coalgebra $G(F) = \bigoplus_{m \ge 1} G_{m}(F)$ given by Kupers--Rudenko--Sierra~\cite[Section~3.3, Theorem~C.a]{KRS26} and Aoki~\cite[Main~Theorem]{Aok26}.

For $m \ge 1$, in the affine coordinates $(z_{0},\dots,z_{m})$ on $\Conf_{m+1}$ with logarithmic $1$-forms $\omega_{ab} = d\log(z_{a}-z_{b})$, the translation vector field $\tau = \sum_{a=0}^{m} \partial_{z_{a}}$ and the Euler dilation vector field $\xi = \sum_{a=0}^{m} z_{a}\partial_{z_{a}}$ generating $\mathrm{Aff}(1)$ satisfy $\iota_{\tau}(\omega_{ab}) = 0$ and $\iota_{\xi}(\omega_{ab}) = 1$. Contracting the $m$-form $\omega_{01} \wedge \omega_{12} \wedge \dots \wedge \omega_{m-1,m}$ with $\xi$ therefore defines a logarithmic $(m-1)$-form in $H^{0}(\Mbar_{0,m+2,k}, \Omega^{m-1}(\log D)) \cong \mathcal{C}\mathrm{or}_{m+2}$,
\[
\varpi_{m}^{\mathrm{pl}} = \iota_{\xi}\bigl(\omega_{01} \wedge \omega_{12} \wedge \dots \wedge \omega_{m-1,m}\bigr) = \sum_{r=0}^{m-1} (-1)^{r}\, \omega_{01} \wedge \dots \wedge \widehat{\omega_{r,r+1}} \wedge \dots \wedge \omega_{m-1,m},
\]
with $\varpi_{1}^{\mathrm{pl}} = \iota_{\xi}(\omega_{01}) = 1 \in H^{0}(\Mopen_{0,3};k) = k$ and cyclic shifts $\varpi_{m}^{(j)} = (\sigma_{m+1}^{j})^{*}\varpi_{m}^{\mathrm{pl}} \in \mathcal{C}\mathrm{or}_{m+2}$ for $\sigma_{m+1} = (0\,1\,\dots\,m) \in \mathfrak{S}_{m+1}$ and $0 \le j \le m$. Let $\mathcal{L}^{\mathrm{cyc}}(F) = \bigoplus_{m \ge 1} \mathcal{L}_{m}^{\mathrm{cyc}}(F)$ denote the graded $k$-vector space generated in weight $m$ by cyclic corolla classes $\tau^{\mathrm{cyc}}(x_{0},\dots,x_{m})$ of planar $F$-decorated corollas for $(x_{0},\dots,x_{m}) \in F^{m+1}$, subject to cyclic invariance $\tau^{\mathrm{cyc}}(x_{0},x_{1},\dots,x_{m}) = \tau^{\mathrm{cyc}}(x_{1},\dots,x_{m},x_{0})$ and $\tau^{\mathrm{cyc}}(x,\dots,x) = 0$~\cite[Section~2.2]{Gon05}. Define the cyclic edge-splitting map $\delta_{\mathrm{cyc}} \colon \mathcal{L}^{\mathrm{cyc}}(F) \to \Lambda^{2}\mathcal{L}^{\mathrm{cyc}}(F)$ of weight $0$ by
\[
\delta_{\mathrm{cyc}}\bigl(\tau^{\mathrm{cyc}}(x_{0},\dots,x_{m})\bigr) = \sum_{j=0}^{m} \sum_{i=1}^{m-1} \tau^{\mathrm{cyc}}(x_{j},x_{j+1},\dots,x_{j+i}) \wedge \tau^{\mathrm{cyc}}(x_{j},x_{j+i+1},\dots,x_{j+m}),
\]
with indices read modulo $m+1$. Write $\overline{\mathfrak{t}}_{n-1} = \mathfrak{t}_{n-1}/\mathbb{Q}c_{n-1}$ for the reduced Drinfeld--Kohno Lie algebra obtained from $\mathfrak{t}_{n-1}$ in Theorem~\ref{thm:arnold-koszul} by quotienting out the central element $c_{n-1} = \sum_{1 \le a < b \le n-1} t_{ab}$. Recall the gravity cooperad $\{H^{\bullet}(\Mopen_{0,n};k)\}_{n \ge 3}$ \cite[Theorem~4.5]{Get95}, Koszul dual to $\{H_{*}(\Mbar_{0,n};k)\}_{n \ge 3}$, and let $\mathrm{Cor}(x_{0},\dots,x_{m}) \in G_{m}(F)$ and $c \in \mathbb{Q}^{\times}$ denote the correlators and normalization constant in the presentation of $G(F)$ modulo ordered spanning-tree decomposition relations \cite[Section~3.3, Theorem~C.a]{KRS26}, \cite[Main~Theorem]{Aok26}.

\begin{proposition}\label{prop:gravity-lie}
Let $F \subset k$ be a subfield of a field $k$ of characteristic $0$.
\begin{enumerate}
\item The sequence $\{\ARN^{\mathrm{base},k}(n)\}_{n \ge 3} \simeq \{\Barc(F_{\mathrm{base}}^{k})(n-1)\}_{n \ge 3}$ forms a cooperad in arities $n-1 \ge 2$ whose decompositions split internal edges of trees in $\Tree^{\circ}(n)$. Applying $\mathrm{HH}_{k}$, the groups $\{\pi_{\bullet+1}\,\mathrm{HH}_{k}(\ARN^{\mathrm{base},k}(n))\}_{n \ge 3}$ form the gravity cooperad $\{H^{\bullet}(\Mopen_{0,n};k)\}_{n \ge 3}$, Koszul dual to $\{H_{*}(\Mbar_{0,n};k)\}_{n \ge 3}$; its top-degree component $\mathcal{C}\mathrm{or}_{n} = H^{n-3}(\Mopen_{0,n};k)$ is the Lie cooperad $\mathrm{Lie}^{\vee}(n-1) \otimes_{\mathbb{Z}} k$, and for each $n \ge 3$ the graded algebra $H^{*}(\Mopen_{0,n};k)$ is quadratic Koszul with Koszul dual $U(\overline{\mathfrak{t}}_{n-1}) \otimes_{\mathbb{Q}} k$.
\item Summing over $0 \le j \le m$ the cooperadic boundary residue maps on $\varpi_{m}^{(j)} \in \mathcal{C}\mathrm{or}_{m+2}$ along codimension-$1$ strata $D_{T_{S}} \simeq \Mbar_{0,|S|+1} \times \Mbar_{0,m-|S|+3}$ indexed by proper subsets $S \subsetneq \{0,\dots,m\}$ with $j \in S$ and $j - 1 \notin S$ modulo $m+1$, transported to $\Lambda^{2}\mathcal{L}^{\mathrm{cyc}}(F)$ via operadic d\'ecalage and decorated in $F^{m+1}$ by assigning $x_{j}$ to both half-edges of the internal edge, induces $\delta_{\mathrm{cyc}}$ on $\mathcal{L}^{\mathrm{cyc}}(F)$, and $(\mathcal{L}^{\mathrm{cyc}}(F),\delta_{\mathrm{cyc}})$ satisfies the co-Jacobi identity $d_{\mathrm{CE}}^{2} = 0$. For the normalization constant $c \in \mathbb{Q}^{\times}$, assigning $\tau^{\mathrm{cyc}}(x_{0},\dots,x_{m}) \mapsto c^{1-m}\mathrm{Cor}(x_{0},\dots,x_{m})$ defines a surjective morphism of graded Lie coalgebras
\[
\Theta_{F} \colon \mathcal{L}^{\mathrm{cyc}}(F) \longrightarrow G(F) \otimes_{\mathbb{Q}} k
\]
whose kernel in each weight $m \ge 1$ is generated by the ordered spanning-tree decomposition relations.
\end{enumerate}
\end{proposition}

\begin{proof}
For~(1), Theorem~\ref{thm:bar-equiv}(1) and Proposition~\ref{prop:koszul-atomic}(1) give the cooperad structure on $\Barc(F_{\mathrm{base}}^{k})$. The K\"unneth symmetric monoidal structure of $\mathrm{HH}_{k}$ together with compatibility of the Todd-twisted HKR isomorphism in Theorem~\ref{thm:realization}(2) with Gysin pushforwards along $D_{T} \hookrightarrow D_{T/e}$ dualizes via Poincar\'e--Lefschetz duality to the logarithmic residue maps $\mathrm{Res}_{D_{T}} \colon H^{p}(\Mopen_{0,n};k) \to \bigoplus_{|v|} H^{p_{v}}(\Mopen_{0,|v|+1};k)$ defining the gravity cooperad~\cite[Sections~3.4 and~4.5]{Get95}. In top cohomological degree $p = n-3$, $\mathrm{Res}_{D_{T}}$ vanishes unless $|E_{\mathrm{int}}(T)| = 1$ with top-degree factors on both vertices, recovering the Lie cooperad $\{\mathrm{Lie}^{\vee}(n-1) \otimes_{\mathbb{Z}} k\}_{n \ge 3}$. By Proposition~\ref{prop:arnold-M0n}, $\Arn_{n-1} \cong \Lambda_{\mathbb{Z}}[\omega_{12}] \otimes_{\mathbb{Z}} H^{*}(\Mopen_{0,n};\mathbb{Z})$. Since $[t_{ab},c_{n-1}] = 0$ in $\mathfrak{t}_{n-1}$ by the four-term relation of Theorem~\ref{thm:arnold-koszul}, we have $\mathfrak{t}_{n-1} = \mathbb{Q}c_{n-1} \oplus \overline{\mathfrak{t}}_{n-1}$ with $\omega_{12}$ dual to $c_{n-1}$. Since $\Arn_{n-1} \otimes_{\mathbb{Z}} \mathbb{Q}$ is quadratic Koszul, $H^{*}(\Mopen_{0,n};\mathbb{Q})$ is also quadratic Koszul with Koszul dual $U(\overline{\mathfrak{t}}_{n-1})$.

For~(2), any proper subset $S \subsetneq \{0,\dots,m\}$ with $2 \le |S| \le m$ indexing $T_{S} \in \mathcal{B}_{1}(m+2)$ via Lemma~\ref{lem:tree-poset}(2) contains at least one element $j \in S$ satisfying $j - 1 \notin S$ modulo $m+1$. By Remark~\ref{rem:residue-tree}, for a fixed $j \in \{0,\dots,m\}$, the residue $\mathrm{Res}_{D_{T_{S}}}(\varpi_{m}^{(j)}) \in \mathcal{C}\mathrm{or}_{|S|+1} \otimes \mathcal{C}\mathrm{or}_{m-|S|+3}$ on subsets $S$ with $j \in S$ and $j - 1 \notin S$ modulo $m+1$ is nonzero only if the induced subgraph of the linear chain $(j - (j+1) - \dots - (j+m))$ on $S$ contains $|S|-1$ edges, that is, only if $S$ is the contiguous cyclic interval $S_{j,i} = \{j, j+1, \dots, j+i\}$ for $1 \le i \le m-1$ modulo $m+1$. Set $\eta_{m}^{(j)} = \omega_{j,j+1} \wedge \dots \wedge \omega_{j+m-1,j+m}$, so that $\varpi_{m}^{(j)} = \iota_{\xi}(\eta_{m}^{(j)})$. Along $D_{T_{S_{j,i}}}$, writing $\omega_{j+a,j+a+1} = d\log\epsilon + \tilde{\omega}_{j+a,j+a+1}$ for $0 \le a \le i - 1$ while $\omega_{j+i,j+i+1}$ restricts to $\omega_{j,j+i+1}$, matching the basepointed polygon diagonal cut at $x_{j}$ of~\cite[Section~2.2]{Gon05} and~\cite[Section~5]{GGL09}, gives
\[
\mathrm{Res}_{D_{T_{S_{j,i}}}}\bigl(\eta_{m}^{(j)}\bigr) = \varpi_{i}^{\mathrm{pl}} \wedge \eta_{m-i}^{(j)},
\qquad
\mathrm{Res}_{D_{T_{S_{j,i}}}}\bigl(\varpi_{m}^{(j)}\bigr) = (-1)^{i}\,\varpi_{i}^{\mathrm{pl}} \otimes \varpi_{m-i}^{\mathrm{pl}}
\]
on $\Mopen_{0,S_{j,i} \cup \{e\}} \times \Mopen_{0,(\{0,\dots,m\}\setminus S_{j,i}) \cup \{e,\infty\}}$, where the factor $(-1)^{i}$ arises from passing the degree-$(-1)$ derivation $\iota_{\xi}$ past the degree-$i$ form $d\log\epsilon \wedge \varpi_{i}^{\mathrm{pl}}$. Under the operadic d\'ecalage passing from the graded Lie cooperad $\mathcal{C}\mathrm{or}_{r+2} = H^{r-1}(\Mopen_{0,r+2};k)$ to the ungraded exterior square $\Lambda^{2}\mathcal{L}^{\mathrm{cyc}}(F)$, removing this Koszul sign $(-1)^{i}$ and propagating the decoration $(x_{0},\dots,x_{m})$ by assigning $x_{j}$ to both half-edges of the internal edge gives, upon summing over $0 \le j \le m$, the cobracket $\delta_{\mathrm{cyc}}$.

Extend $\delta_{\mathrm{cyc}}$ as a degree-$1$ coderivation $d_{\mathrm{CE}}$ on $\Lambda^{\bullet}\mathcal{L}^{\mathrm{cyc}}(F)$ with $d_{\mathrm{CE}}(u \wedge v) = \delta_{\mathrm{cyc}}(u) \wedge v - u \wedge \delta_{\mathrm{cyc}}(v)$. Then each triple $A \wedge B \wedge C$ in $d_{\mathrm{CE}}^{2}\bigl(\tau^{\mathrm{cyc}}(x_{0},\dots,x_{m})\bigr)$ corresponds to a codimension-$2$ planar tree $T' \in \Tree^{\circ}(m+2)$ with $|E_{\mathrm{int}}(T')| = 2$, splitting $(x_{0},\dots,x_{m})$ by two non-crossing diagonal cuts reached in two orders whose signs cancel in $\Lambda^{3}\mathcal{L}^{\mathrm{cyc}}(F)$ by~\cite[Section~2.2]{Gon05} and~\cite[Section~3]{DGR12}, giving $d_{\mathrm{CE}}^{2} = 0$. Finally, by~\cite[Section~3.3, Theorem~C.a]{KRS26}, $G_{m}(F)$ is presented by correlators $\mathrm{Cor}(x_{0},\dots,x_{m})$ with cobracket $c\,\delta_{\mathrm{cyc}}$ modulo homogeneity, cyclic symmetry, shuffle, and ordered spanning-tree decomposition relations, and by~\cite[Main~Theorem]{Aok26} the decomposition relations imply homogeneity, cyclic symmetry, and shuffle. Since $c^{1-m} \cdot c = c^{1-i}c^{1-(m-i)}$, $\Theta_{F}$ is a surjective morphism of graded Lie coalgebras with kernel generated by the decomposition relations.
\end{proof}

Iterating the top-degree cooperadic splittings of Proposition~\ref{prop:gravity-lie} along internal edges to planar binary trees recovers the polygon-tree and symbol dissection models of~\cite[Sections~3 and~5]{GGL09} and~\cite[Section~3]{DGR12}, matching in weights $2$ and $3$ the $3$-term and $15$-term expansions indexed by $\mathcal{B}_1(4)$ and $\mathcal{B}_2(5)$. In weight $3$, Goncharov~\cite[Section~1.9, Theorem~1.14]{Gon95} defines the trilogarithm Bloch group $B_{3}(F)$ via the $22$-term relation for $\mathrm{Li}_{3}$; see also~\cite{Gan03,Gan16,CGR23} for polygonal functional equations in higher weights.

\begin{corollary}\label{cor:22term}
Let $F \subset k$ be a subfield of a field $k$ of characteristic $0$, and let $\Theta_{F} \colon \mathcal{L}^{\mathrm{cyc}}(F) \to G(F) \otimes_{\mathbb{Q}} k$ be the surjective Lie coalgebra morphism of Proposition~\ref{prop:gravity-lie}(2).
\begin{enumerate}
\item In weight $2$, for distinct $x_{0},x_{1},x_{2} \in F$ with cross-ratio $r = \frac{x_{0}-x_{1}}{x_{0}-x_{2}}$, the morphism $\Theta_{F} \wedge \Theta_{F}$ carries $\delta_{\mathrm{cyc}}\bigl(\tau^{\mathrm{cyc}}(x_{0},x_{1},x_{2})\bigr)$ in $(\Lambda^{2}F_{\mathbb{Q}}^{\times}) \otimes_{\mathbb{Q}} k$ to $[1-r] \wedge [r]$. For any $5$-tuple $x \in \Mopen_{0,5}(F)$, the $5$-term sum $\sum_{i=1}^{5} (-1)^{i}\tau^{\mathrm{cyc}}(0, r_{i}(x), 1)$ lies in $\ker\bigl((\Theta_{F} \wedge \Theta_{F}) \circ \delta_{\mathrm{cyc}}\bigr)$ by Corollary~\ref{cor:5term}(1) and in $\ker(\Theta_{F})_{2}$ by the weight-$2$ ordered spanning-tree decomposition relation.
\item In weight $3$, the morphism $\Theta_{F}$ maps $\mathcal{L}_{3}^{\mathrm{cyc}}(F)$ surjectively onto $G_{3}(F) \otimes_{\mathbb{Q}} k \cong B_{3}(F) \otimes_{\mathbb{Z}} k$, whose defining relations are generated by the $22$-term relation for $\mathrm{Li}_{3}$, and restricts on the primitive kernel $\ker\bigl(G_{3}(F) \to G_{2}(F) \otimes_{\mathbb{Q}} G_{1}(F)\bigr) \otimes_{\mathbb{Q}} k$ to $\ker\bigl(\delta_{3} \colon B_{3}(F) \otimes_{\mathbb{Z}} k \to (B_{2}(F) \otimes_{\mathbb{Z}} F^{\times}) \otimes_{\mathbb{Z}} k\bigr)$.
\end{enumerate}
\end{corollary}

\begin{proof}
For~(1), since $\Theta_{F}\bigl(\tau^{\mathrm{cyc}}(x_{a},x_{b})\bigr) = [x_{a}-x_{b}] = [x_{b}-x_{a}]$ in $F_{\mathbb{Q}}^{\times} \otimes_{\mathbb{Q}} k$, applying $\Theta_{F} \wedge \Theta_{F}$ to $\delta_{\mathrm{cyc}}\bigl(\tau^{\mathrm{cyc}}(x_{0},x_{1},x_{2})\bigr)$ gives
\begin{align*}
[x_{0}-x_{1}] \wedge [x_{0}-x_{2}]
&+ [x_{1}-x_{2}] \wedge [x_{1}-x_{0}]
+ [x_{2}-x_{0}] \wedge [x_{2}-x_{1}] \\
&= \bigl([x_{1}-x_{2}] - [x_{0}-x_{2}]\bigr) \wedge \bigl([x_{0}-x_{1}] - [x_{0}-x_{2}]\bigr) = [1-r] \wedge [r],
\end{align*}
summing over the three binary trees of $\Tree^{\circ}(4)$. Evaluating at $(0, r_{i}(x), 1)$ gives cross-ratio $r_{i}(x)$, so Corollary~\ref{cor:5term}(1) implies $(\Theta_{F} \wedge \Theta_{F})\bigl(\delta_{\mathrm{cyc}}(\sum_{i=1}^{5} (-1)^{i}\tau^{\mathrm{cyc}}(0, r_{i}(x), 1))\bigr) = 0$; this alternating sum also lies in $\ker(\Theta_{F})_{2}$ by the weight-$2$ ordered spanning-tree decomposition relation of~\cite[Section~7.2]{KRS26} and~\cite[Main~Theorem]{Aok26}. For~(2), Proposition~\ref{prop:gravity-lie}(2) induces $\delta_{\mathrm{cyc}}$ and its co-Jacobi cancellation on $5$-pointed corollas from one- and two-edge strata of $\Tree^{\circ}(5)$, while \cite[Sections~7.2--7.3, Theorem~C.c]{KRS26} and \cite[Main~Theorem]{Aok26} identify $G_{3}(F)$ with $B_{3}(F) \otimes_{\mathbb{Z}} \mathbb{Q}$ presented by the $22$-term relation~\cite[Section~1.9, Theorem~1.14]{Gon95}, intertwining the Lie cobracket $G_{3}(F) \to G_{2}(F) \otimes_{\mathbb{Q}} G_{1}(F)$ with $\delta_{3} \colon B_{3}(F)_{\mathbb{Q}} \to B_{2}(F)_{\mathbb{Q}} \otimes_{\mathbb{Q}} F_{\mathbb{Q}}^{\times}$.
\end{proof}

\begin{remark}\label{rem:paper-ii-bridge}
Corollary~\ref{cor:22term}(2) recovers the trilogarithm Bloch group $B_3(F) \otimes_{\mathbb{Z}} k$ rationally through the top-degree Lie coalgebra quotient $\Theta_F \colon \mathcal{L}^{\mathrm{cyc}}(F) \to G(F) \otimes_{\mathbb{Q}} k$. To lift weight-$3$ identities to real analytic functional equations with integration constants on a par with Theorem~\ref{thm:five-term}(2), one passes at $n = 6$ from the weight-$2$ resolution of Proposition~\ref{prop:deg6-bypass}(2) to the third homogeneous layer $R_3 = \operatorname{fib}(P_3 \to P_2)$, where the cohomological target shifts to $H^3(\Mopen_{0,6}; \mathbb{Z}) \cong \widetilde{H}_2(|\Tree^\circ(6)|; \mathbb{Z}) \cong \mathbb{Z}^{24}$ and the real locus $\Mbar_{0,6}(\mathbb{R})$ is tessellated by copies of the $3$-dimensional associahedron $K_5$ having $9$ facets, $21$ edges, and $14$ vertices. Extracting analytic weight-$3$ identities for $\mathrm{Li}_3$ \cite[Section~1.9]{Gon95} as null-space vectors of boundary differential matrices on $\Tree(6)$ over $\mathbb{Z}$, combined with constant elimination at the $105$ binary trees $\mathcal{B}_3(6)$, will be carried out in a sequel to this paper.
\end{remark}

\subsection*{Acknowledgments and declaration of generative AI usage}
The author would like to thank Herbert Gangl for sharing his handwritten notes
on polygons, trees, and bar elements for weight-$2$ and weight-$3$
polylogarithms in Sendai in 2008, which inspired and served as the starting
point for the present work.

The author used Google Gemini 4 Carbon and OpenAI Prism (GPT-5.2) to
assist in exploring proof strategies, checking technical details of
intermediate lemmas, preparing the figures, and refining the clarity and
logical flow of the English exposition. All mathematical ideas,
definitions, main theorems, and proof architectures were conceived
entirely by the author. Each AI-assisted argument, calculation, and
figure was independently verified by the author, who assumes sole
responsibility for the mathematical accuracy and content of this
publication.
\bibliographystyle{amsalpha}
\bibliography{bibkato}

@misc{KatoMGL,
  author        = {Kato, Y.},
  title         = {Algebraic cobordism via spans},
  year          = {2022},
  eprint        = {2203.05331},
  archivePrefix = {arXiv},
  note          = {Revised 2026; arXiv:2203.05331},
  doi           = {10.48550/arXiv.2203.05331},
  url           = {https://arxiv.org/abs/2203.05331}
}

@misc{KatoAlmostdMGL,
  author = {Kato, Y.},
  title  = {Derived algebraic cobordism and {Chow} motives over prisms},
  year   = {2026},
  note   = {arXiv:2611.41323},
  doi    = {10.48550/arXiv.2611.41323},
  url    = {https://arxiv.org/abs/2611.41323}
}

@article{CD,
    author = {Cisinski, D.C. and D{\'e}glise, F.},
    title = {Mixed Weil cohomologies},
    journal = {Advances in Mathematics},
    volume = {230},
    year = {2012},
    number = {1},
    pages = {55--130},
    doi = {10.1016/j.aim.2011.10.021}
}

@misc{stacks-project,
  author       = {The {S}tacks {P}roject {A}uthors},
  title        = {The {S}tacks {P}roject},
  howpublished = {\url{https://stacks.math.columbia.edu}},
  year         = {2022},
}

@article {BGT13,
    AUTHOR = {Blumberg, A. J. and Gepner, D. and Tabuada, G.},
     TITLE = {A universal characterization of higher algebraic {$K$}-theory},
   JOURNAL = {Geom. Topol.},
  FJOURNAL = {Geometry \& Topology},
    VOLUME = {17},
      YEAR = {2013},
    NUMBER = {2},
     PAGES = {733--838},
      ISSN = {1465-3060},
   MRCLASS = {19D10 (18D20 19D25 19D55 55N15 55U40)},
MRREVIEWER = {Ross Staffeldt},
       DOI = {10.2140/gt.2013.17.733},
       URL = {https://doi.org/10.2140/gt.2013.17.733},
}

@book {MR0491680,
   AUTHOR = {Illusie, L.},
    TITLE = {Complexe cotangent et d\'eformations. {I}},
   SERIES = {Lecture Notes in Mathematics, Vol. 239},
 PUBLISHER = {Springer-Verlag},
  ADDRESS = {Berlin},
     YEAR = {1971},
    PAGES = {xv+355},
  MRCLASS = {14B10 (14D15 14F20 55D20)},
MRREVIEWER = {Larry Breen},
}

@book {HT,
   AUTHOR = {Lurie, J.},
    TITLE = {Higher topos theory},
   SERIES = {Annals of Mathematics Studies},
   VOLUME = {170},
 PUBLISHER = {Princeton University Press},
  ADDRESS = {Princeton, NJ},
     YEAR = {2009},
    PAGES = {xviii+925},
     ISBN = {978-0-691-14049-0; 0-691-14049-9},
  MRCLASS = {18-02 (18B25 18E35 18G30 18G55 55U40)},
MRREVIEWER = {Mark Hovey},
}

@inproceedings {V,
   AUTHOR = {Voevodsky, Vladimir},
    TITLE = {{$\mathbb{A}^1$}-homotopy theory},
 BOOKTITLE = {Proceedings of the {I}nternational {C}ongress of
             {M}athematicians, {V}ol. {I} ({B}erlin, 1998)},
  JOURNAL = {Doc. Math.},
 FJOURNAL = {Documenta Mathematica},
     YEAR = {1998},
   NUMBER = {Extra Vol. I},
    PAGES = {579--604 (electronic)},
     ISSN = {1431-0635},
  MRCLASS = {14F35 (14A15 55U35)},
MRREVIEWER = {Mark Hovey},
   zbMATH = {1194164},
      Zbl = {0907.19002},
}

@book {GR,
    AUTHOR = {Gabber, Ofer and Ramero, Lorenzo},
     TITLE = {Almost ring theory},
    SERIES = {Lecture Notes in Mathematics},
    VOLUME = {1800},
 PUBLISHER = {Springer-Verlag, Berlin},
      YEAR = {2003},
     PAGES = {vi+307},
      ISBN = {3-540-40594-1},
   MRCLASS = {13D10 (13B40 13D03 14G22 18D10)},
       DOI = {10.1007/b10047},
       URL = {https://doi.org/10.1007/b10047},
}

@misc{HA,
  author = {Lurie, J.},
  title = {Higher {A}lgebra},
  howpublished = {\url{https://www.math.ias.edu/~lurie/papers/HA.pdf}},
  year = {2017}
}

@misc{Q,
  author = {Quillen, Daniel},
  title = {Module theory over nonunital rings},
  howpublished = {Available at:\url{https://ncatlab.org/nlab/files/QuillenModulesOverRngs.pdf}},
  year = {1996}
}

@article {MR4219217,
    AUTHOR = {Hoyois, M. and Safronov, P. and Scherotzke, S. and Sibilla, N.},
     TITLE = {The categorified {G}rothendieck--{R}iemann--{R}och theorem},
   JOURNAL = {Compos. Math.},
  FJOURNAL = {Compositio Mathematica},
    VOLUME = {157},
      YEAR = {2021},
    NUMBER = {1},
     PAGES = {154--214},
      ISSN = {0010-437X},
   MRCLASS = {14A30 (14C17 14F42 19D55)},
MRREVIEWER = {Oliver R\"{o}ndigs},
       DOI = {10.1112/s0010437x20007642},
       URL = {https://doi.org/10.1112/s0010437x20007642},
}

@Article{Voe10,
    Author = {Voevodsky, V.},
    Title = {Unstable motivic homotopy categories in {Nisnevich} and cdh-topologies},
    FJournal = {Journal of Pure and Applied Algebra},
    Journal = {J. Pure Appl. Algebra},
    ISSN = {0022-4049},
    Volume = {214},
    Number = {8},
    Pages = {1399--1406},
    Year = {2010},
    DOI = {10.1016/j.jpaa.2009.11.005},
    zbMATH = {5678570},
    Zbl = {1187.14025}
}

@incollection{W,
    Author = {Waldhausen, Friedhelm},
    Title = {Algebraic {K}-theory of spaces, localization, and the chromatic filtration of stable homotopy},
    Year = {1984},
    Language = {English},
    BookTitle = {Algebraic topology, {Proc}. {Conf}., {Aarhus} 1982, {Lect}. {Notes} {Math}. 1051, 173-195 (1984).},
    zbMATH = {3895932},
    Zbl = {0562.55002}
}

@article {DS,
    AUTHOR = {Dennis, R. Keith and Stein, Michael R.},
     TITLE = {{$K_{2}$} of discrete valuation rings},
   JOURNAL = {Advances in Math.},
  FJOURNAL = {Advances in Mathematics},
    VOLUME = {18},
      YEAR = {1975},
    NUMBER = {2},
     PAGES = {182--238},
      ISSN = {0001-8708},
   MRCLASS = {18F25 (13H10)},
MRREVIEWER = {M. E. Keating},
       DOI = {10.1016/0001-8708(75)90157-7},
       URL = {https://doi.org/10.1016/0001-8708(75)90157-7},
}

@book{FultonIT,
  author    = {Fulton, W.},
  title     = {Intersection Theory},
  series    = {Ergebnisse der Mathematik und ihrer Grenzgebiete. 3. Folge},
  volume    = {2},
  publisher = {Springer-Verlag},
  address   = {Berlin},
  edition   = {2nd},
  year      = {1998},
  pages     = {xiii+470},
  doi       = {10.1007/978-1-4612-1700-8},
  mr        = {1644323},
  zbl       = {0885.14002}
}

@article{KR19,
  author  = {Khan, A. A. and Rydh, D.},
  title   = {Virtual {Cartier} divisors and blow-ups},
  journal = {Selecta Mathematica. New Series},
  volume  = {31},
  number  = {4},
  pages   = {Paper No. 67, 28 pp.},
  year    = {2025},
  doi     = {10.1007/s00029-025-01060-7}
}

@misc{AI22,
  author        = {Annala, T. and Iwasa, R.},
  title         = {Motivic spectra and universality of {$K$}-theory},
  year          = {2022},
  eprint        = {2204.03434},
  archivePrefix = {arXiv},
  note          = {Revised 2025; arXiv:2204.03434}
}

@misc{Aok26,
  author        = {Aoki, K.},
  title         = {The decomposition relations alone present the {Goncharov} {Lie} coalgebra},
  year          = {2026},
  eprint        = {2609.02307},
  archivePrefix = {arXiv},
  note          = {arXiv:2609.02307}
}

@article{Arn69,
  author  = {Arnold, V. I.},
  title   = {The cohomology ring of the colored braid group},
  journal = {Mat. Zametki},
  volume  = {5},
  pages   = {227--231},
  year    = {1969},
  note    = {English translation in Mathematical Notes 5 (1969), 138--140}
}

@article{Bei78,
  author  = {Beilinson, A. A.},
  title   = {Coherent sheaves on {$\mathbb{P}^n$} and problems of linear algebra},
  journal = {Funktsional. Anal. i Prilozhen.},
  volume  = {12},
  number  = {3},
  pages   = {68--69},
  year    = {1978},
  note    = {English translation in Functional Analysis and Its Applications 12 (1978), no. 3, 214--216}
}

@article{BZFN10,
  author  = {Ben-Zvi, D. and Francis, J. and Nadler, D.},
  title   = {Integral transforms and {Drinfeld} centers in derived algebraic geometry},
  journal = {Journal of the American Mathematical Society},
  volume  = {23},
  number  = {4},
  pages   = {909--966},
  year    = {2010}
}

@book{BPO22,
  author    = {Binda, F. and Park, D. and {\O}stv{\ae}r, P. A.},
  title     = {Triangulated categories of logarithmic motives over a field},
  series    = {Ast{\'e}risque},
  volume    = {433},
  publisher = {Soci{\'e}t{\'e} Math{\'e}matique de France},
  year      = {2022},
  note      = {ix+267 pages}
}

@incollection{BM08,
  author    = {Borisov, D. V. and Manin, Yu. I.},
  title     = {Generalized operads and their inner cohomomorphisms},
  booktitle = {Geometry and Dynamics of Groups and Spaces},
  series    = {Progress in Mathematics},
  volume    = {265},
  pages     = {247--308},
  publisher = {Birkh{\"a}user},
  address   = {Boston, MA},
  year      = {2008}
}

@incollection{Bri73,
  author    = {Brieskorn, E.},
  title     = {Sur les groupes de tresses (d'apr{\`e}s {V. I. Arnold})},
  booktitle = {S{\'e}minaire Bourbaki, 1971/72, Expos{\'e} 401},
  series    = {Lecture Notes in Mathematics},
  volume    = {317},
  pages     = {21--44},
  publisher = {Springer},
  address   = {Berlin},
  year      = {1973}
}

@article{Bro09,
  author  = {Brown, F.},
  title   = {Multiple zeta values and periods of moduli spaces {$\overline{\mathfrak{M}}_{0,n}$}},
  journal = {Ann. Sci. {\'Ec. Norm. Sup{\'e}r.} (4)},
  volume  = {42},
  number  = {3},
  pages   = {371--489},
  year    = {2009}
}

@article{CT15,
  author  = {Castravet, A.-M. and Tevelev, J.},
  title   = {{$\overline{M}_{0,n}$} is not a {Mori} dream space},
  journal = {Duke Mathematical Journal},
  volume  = {164},
  number  = {8},
  pages   = {1641--1667},
  year    = {2015}
}

@article{Chi05,
  author  = {Ching, M.},
  title   = {Bar constructions for topological operads and the {Taylor} derivatives of the identity},
  journal = {Geometry and Topology},
  volume  = {9},
  pages   = {833--933},
  year    = {2005}
}

@article{CHH18,
  author  = {Chu, H. and Haugseng, R. and Heuts, G.},
  title   = {Two models for the homotopy theory of {$\infty$}-operads},
  journal = {Journal of Topology},
  volume  = {11},
  number  = {4},
  pages   = {857--873},
  year    = {2018}
}

@incollection{Coh76,
  author    = {Cohen, F. R.},
  title     = {The homology of {$\mathcal{C}_{n+1}$}-spaces, {$n \geq 0$}},
  booktitle = {The Homology of Iterated Loop Spaces},
  series    = {Lecture Notes in Mathematics},
  volume    = {533},
  pages     = {207--351},
  publisher = {Springer},
  year      = {1976}
}

@article{Del71,
  author  = {Deligne, P.},
  title   = {Th{\'e}orie de {Hodge} {II}},
  journal = {Publ. Math. Inst. Hautes {\'Etudes Sci.}},
  volume  = {40},
  pages   = {5--57},
  year    = {1971}
}

@article{Dru91,
  author  = {Drinfeld, V. G.},
  title   = {On quasitriangular quasi-{Hopf} algebras and on a group that is closely connected with {$\mathrm{Gal}(\overline{\mathbb{Q}}/\mathbb{Q})$}},
  journal = {Leningrad Mathematical Journal},
  volume  = {2},
  number  = {4},
  pages   = {829--860},
  year    = {1991}
}

@article{Dup14,
  author  = {Dupont, C.},
  title   = {The {Orlik--Solomon} model for hypersurface arrangements},
  journal = {Ann. Inst. Fourier},
  volume  = {65},
  number  = {6},
  pages   = {2507--2545},
  year    = {2015}
}

@book{GR17,
  author    = {Gaitsgory, D. and Rozenblyum, N.},
  title     = {A Study in Derived Algebraic Geometry. {Vol. I}: Correspondences and Duality},
  series    = {Mathematical Surveys and Monographs},
  volume    = {221},
  publisher = {American Mathematical Society},
  address   = {Providence, RI},
  year      = {2017}
}

@incollection{GGL09,
  author    = {Gangl, H. and Goncharov, A. B. and Levin, A.},
  title     = {Multiple polylogarithms, polygons, trees and algebraic cycles},
  booktitle = {Algebraic Geometry---Seattle 2005, Part 2},
  series    = {Proceedings of Symposia in Pure Mathematics},
  volume    = {80},
  pages     = {547--593},
  publisher = {American Mathematical Society},
  address   = {Providence, RI},
  year      = {2009}
}

@incollection{Get95,
  author    = {Getzler, E.},
  title     = {Operads and moduli spaces of genus {$0$} {Riemann} surfaces},
  booktitle = {The Moduli Space of Curves},
  series    = {Progress in Mathematics},
  volume    = {129},
  pages     = {199--230},
  publisher = {Birkh{\"a}user},
  address   = {Boston, MA},
  year      = {1995},
  note      = {Texel Island, 1994}
}

@misc{GJ94,
  author        = {Getzler, E. and Jones, J. D. S.},
  title         = {Operads, homotopy algebra and iterated integrals for double loop spaces},
  year          = {1994},
  eprint        = {hep-th/9403055},
  archivePrefix = {arXiv},
  note          = {arXiv:hep-th/9403055}
}

@incollection{GK95,
  author    = {Getzler, E. and Kapranov, M. M.},
  title     = {Cyclic operads and cyclic homology},
  booktitle = {Geometry, Topology, and Physics},
  series    = {Conference Proceedings and Lecture Notes in Geometry and Topology},
  volume    = {IV},
  pages     = {167--201},
  publisher = {International Press},
  address   = {Cambridge, MA},
  year      = {1995}
}

@article{GK94,
  author  = {Ginzburg, V. and Kapranov, M.},
  title   = {Koszul duality for operads},
  journal = {Duke Mathematical Journal},
  volume  = {76},
  number  = {1},
  pages   = {203--272},
  year    = {1994}
}

@article{Gon95,
  author  = {Goncharov, A. B.},
  title   = {Geometry of configurations, polylogarithms, and motivic cohomology},
  journal = {Advances in Mathematics},
  volume  = {114},
  number  = {2},
  pages   = {197--318},
  year    = {1995}
}

@misc{Gon01,
  author        = {Goncharov, A. B.},
  title         = {Multiple polylogarithms and mixed {Tate} motives},
  year          = {2001},
  eprint        = {math/0103059},
  archivePrefix = {arXiv},
  note          = {arXiv:math/0103059}
}

@article{Gon05,
  author  = {Goncharov, A. B.},
  title   = {Galois symmetries of fundamental groups and motivic multiple zeta values},
  journal = {Geometry and Topology},
  volume  = {9},
  pages   = {1031--1184},
  year    = {2005}
}

@article{Goo85,
  author  = {Goodwillie, T. G.},
  title   = {Cyclic homology, derivations, and the free loopspace},
  journal = {Topology},
  volume  = {24},
  number  = {2},
  pages   = {187--215},
  year    = {1985}
}

@book{HM22,
  author    = {Heuts, G. and Moerdijk, I.},
  title     = {Simplicial and Dendroidal Homotopy Theory},
  series    = {Ergebnisse der Mathematik und ihrer Grenzgebiete. 3. Folge},
  volume    = {75},
  publisher = {Springer},
  address   = {Cham},
  year      = {2022}
}

@article{Kap93,
  author  = {Kapranov, M. M.},
  title   = {Veronese curves and {Grothendieck--Knudsen} moduli space {$\overline{M}_{0,n}$}},
  journal = {Journal of Algebraic Geometry},
  volume  = {2},
  number  = {2},
  pages   = {239--262},
  year    = {1993}
}

@book{KW17,
  author    = {Kaufmann, R. M. and Ward, B. C.},
  title     = {Feynman Categories},
  series    = {Ast{\'e}risque},
  volume    = {387},
  publisher = {Soci{\'e}t{\'e} Math{\'e}matique de France},
  year      = {2017},
  note      = {vii+161 pages}
}

@article{Kee92,
  author  = {Keel, S.},
  title   = {Intersection theory of moduli space of stable {$n$}-pointed curves of genus zero},
  journal = {Transactions of the American Mathematical Society},
  volume  = {330},
  number  = {2},
  pages   = {545--574},
  year    = {1992}
}

@article{Koh85,
  author  = {Kohno, T.},
  title   = {S{\'e}rie de {Poincar{\'e}}--{Koszul} associ{\'e}e aux groupes de tresses pures},
  journal = {Inventiones Mathematicae},
  volume  = {82},
  number  = {1},
  pages   = {57--75},
  year    = {1985}
}

@article{KM94,
  author  = {Kontsevich, M. and Manin, Yu.},
  title   = {{Gromov--Witten} classes, quantum cohomology, and enumerative geometry},
  journal = {Communications in Mathematical Physics},
  volume  = {164},
  number  = {3},
  pages   = {525--562},
  year    = {1994}
}

@misc{KRS26,
  author        = {Kupers, A. and Rudenko, D. and Sierra, I.},
  title         = {The {Goncharov} {Lie} coalgebra of a field},
  year          = {2026},
  eprint        = {2606.23863},
  archivePrefix = {arXiv},
  note          = {arXiv:2606.23863}
}

@article{MS,
  author  = {Manin, Yu. I. and Smirnov, M.},
  title   = {On the derived category of {$\overline{M}_{0,n}$}},
  journal = {Izvestiya: Mathematics},
  volume  = {77},
  number  = {3},
  pages   = {525--540},
  year    = {2013}
}

@article{MW07,
  author  = {Moerdijk, I. and Weiss, I.},
  title   = {Dendroidal sets},
  journal = {Algebraic and Geometric Topology},
  volume  = {7},
  pages   = {1441--1470},
  year    = {2007}
}

@article{OS80,
  author  = {Orlik, P. and Solomon, L.},
  title   = {Combinatorics and topology of complements of hyperplanes},
  journal = {Inventiones Mathematicae},
  volume  = {56},
  number  = {2},
  pages   = {167--189},
  year    = {1980}
}

@article{Orl92,
  author  = {Orlov, D. O.},
  title   = {Projective bundles, monoidal transformations, and derived categories of coherent sheaves},
  journal = {Izv. Ross. Akad. Nauk Ser. Mat.},
  volume  = {56},
  number  = {4},
  pages   = {852--862},
  year    = {1992},
  note    = {English translation in Russian Acad. Sci. Izv. Math. 41 (1993), no. 1, 133--141}
}

@article{SY97,
  author  = {Shelton, B. and Yuzvinsky, S.},
  title   = {Koszul algebras from graphs and hyperplane arrangements},
  journal = {Journal of the London Mathematical Society},
  volume  = {56},
  number  = {3},
  pages   = {477--490},
  year    = {1997}
}

@article{BGT14,
  author     = {Blumberg, A. J. and Gepner, D. and Tabuada, G.},
  title      = {Uniqueness of the multiplicative cyclotomic trace},
  journal    = {Advances in Mathematics},
  volume     = {260},
  pages      = {191--232},
  year       = {2014},
  issn       = {0001-8708},
  mrclass    = {19D55 (19D23 55N15)},
  mrreviewer = {Jeffrey Giansiracusa},
  doi        = {10.1016/j.aim.2014.02.004},
  url        = {https://doi.org/10.1016/j.aim.2014.02.004}
}

@article{HSS17,
  author     = {Hoyois, M. and Scherotzke, S. and Sibilla, N.},
  title      = {Higher traces, noncommutative motives, and the categorified {Chern} character},
  journal    = {Advances in Mathematics},
  volume     = {309},
  pages      = {97--154},
  year       = {2017},
  issn       = {0001-8708},
  mrclass    = {14F05 (14F42 18D05 19D55)},
  mrreviewer = {Satoshi Mochizuki},
  doi        = {10.1016/j.aim.2017.01.008},
  url        = {https://doi.org/10.1016/j.aim.2017.01.008}
}

@article{Knu83,
  author  = {Knudsen, F. F.},
  title   = {The projectivity of the moduli space of stable curves, {II}: The stacks {$M_{g,n}$}},
  journal = {Mathematica Scandinavica},
  volume  = {52},
  pages   = {161--199},
  year    = {1983}
}

@article{GHvdP88,
  author  = {Gerritzen, L. and Herrlich, F. and van der Put, M.},
  title   = {Stable {$n$}-pointed trees of projective lines},
  journal = {Nederl. Akad. Wetensch. Indag. Math.},
  volume  = {50},
  number  = {2},
  pages   = {131--163},
  year    = {1988}
}

@article{EHKR10,
  author  = {Etingof, P. and Henriques, A. and Kamnitzer, J. and Rains, E. M.},
  title   = {The cohomology ring of the real locus of the moduli space of stable curves of genus {$0$} with marked points},
  journal = {Annals of Mathematics (2)},
  volume  = {171},
  number  = {2},
  pages   = {731--777},
  year    = {2010}
}

@article{Gan03,
  author  = {Gangl, H.},
  title   = {Functional equations for higher logarithms},
  journal = {Selecta Mathematica (New Series)},
  volume  = {9},
  number  = {3},
  pages   = {361--377},
  year    = {2003}
}

@article{DGR12,
  author  = {Duhr, C. and Gangl, H. and Rhodes, J. R.},
  title   = {From polygons and symbols to polylogarithmic functions},
  journal = {Journal of High Energy Physics},
  volume  = {2012},
  number  = {10},
  pages   = {075},
  year    = {2012}
}

@misc{Gan16,
  author        = {Gangl, H.},
  title         = {Multiple polylogarithms in weight {$4$}},
  year          = {2016},
  eprint        = {1609.05557},
  archivePrefix = {arXiv},
  note          = {arXiv:1609.05557}
}

@article{CGR23,
  author  = {Charlton, S. and Gangl, H. and Radchenko, D.},
  title   = {Functional equations of polygonal type for multiple polylogarithms in weights {$5$}, {$6$} and {$7$}},
  journal = {Pure and Applied Mathematics Quarterly},
  volume  = {19},
  number  = {1},
  pages   = {85--93},
  year    = {2023}
}

@article{RW96,
  author  = {Robinson, A. and Whitehouse, S.},
  title   = {The tree representation of {$\Sigma_{n+1}$}},
  journal = {Journal of Pure and Applied Algebra},
  volume  = {111},
  number  = {1--3},
  pages   = {245--253},
  year    = {1996}
}

\end{document}